\documentclass{amsart}

\usepackage[margin=1.5in]{geometry}

\usepackage{amsthm, mathtools, thmtools}

\usepackage[english]{babel}
\usepackage[utf8]{inputenc}
\usepackage[T1]{fontenc}
\usepackage{anyfontsize}
\usepackage{exscale}
\usepackage[light]{plex-serif}
\usepackage[nosymbolsc]{newtxmath}
\SetSymbolFont{operators}{normal}{OT1}{plxSerif-TLF}{l}{n} 
\usepackage[cal=cm,frak=euler]{mathalpha} 
\DeclareMathSymbol{\ntxepsilon}{\mathalpha}{letters}{"0F} 
\DeclareMathSymbol{\ntxphi}{\mathalpha}{letters}{"1E} 
\usepackage[italic,basic,defaultmathsizes,LGRgreek,itgreek,upGreek]{mathastext} 
\AtBeginDocument{\let\varepsilon\epsilon\let\varphi\phi\let\epsilon\ntxepsilon\let\phi\ntxphi} 
\MTsetmathskips{f}{2mu}{0mu} 
\MTsetmathskips{j}{1mu}{0mu} 
\AtBeginDocument{\urlstyle{same}} 
\usepackage[light]{plex-mono} 
\begingroup\fontencoding{T1}\fontfamily{plxSerif-TLF}\fontseries{l}\fontshape{n}\selectfont\endgroup
\DeclareFontShape{T1}{plxSerif-TLF}{l}{sc}{<->ssub * plxSerif-TLF/medium/n}{} 
\usepackage{microtype}
\usepackage{bbm}

\usepackage{graphics}

\usepackage{xcolor}

\usepackage{hyperref}
\usepackage[shortlabels]{enumitem}

\theoremstyle{plain}
\newtheorem{theorem}{Theorem}[section]
\newtheorem{lemma}[theorem]{Lemma}
\newtheorem{proposition}[theorem]{Proposition}
\newtheorem{corollary}[theorem]{Corollary}

\theoremstyle{definition}
\newtheorem{definition}[theorem]{Definition}
\newtheorem{example}[theorem]{Example}
\newtheorem{remark}[theorem]{Remark}

\newcommand{\kk}{\Bbbk}
\newcommand{\CC}{\mathcal{C}}
\newcommand{\DD}{\mathbb{D}}

\newcommand{\id}{\mathop{}\!\mathord{\operatorname{id}}}
\newcommand{\op}{\text{op}}
\newcommand{\Hom}{\operatorname{Hom}}
\newcommand{\End}{\operatorname{End}}
\newcommand{\Rep}{\operatorname{Rep}}
\renewcommand{\Vec}{\operatorname{Vec}}
\newcommand{\unit}{\mathbbm{1}}
\newcommand{\ev}{\mathop{}\!\mathord{\operatorname{ev}}}
\newcommand{\coev}{\mathop{}\!\mathord{\operatorname{coev}}}
\newcommand{\diag}[1]{\vcenter{\hbox{\includegraphics{#1}}}}

\numberwithin{equation}{section}

\hypersetup{
  hypertexnames = false,
  colorlinks  = true,
  urlcolor    = blue,
  linkcolor   = blue,
  citecolor   = black
}

\makeatletter
\@namedef{subjclassname@2020}{%
  \textup{2020} Mathematics Subject Classification}
\makeatother

\begin{document}

\title{A Larson--Sweedler theorem for Hopf monads}

\author{Fabio Calder\'{o}n}
\author{Sebasti\'{a}n Higuera}
\author{Andr\'{e}s Rubiano}

\address{Calder\'{o}n: Escuela de Matem\'{a}ticas, Universidad Industrial de Santander, Bucaramanga, Colombia}
\email{facalmat@uis.edu.co}

\address{Higuera: Universidad Antonio Nari\~no, Bogot\'{a}, Colombia}
\email{shiguera442@uan.edu.co}

\address{Rubiano: Universidad Distrital Francisco Jos\'e de Caldas, Bogot\'{a}, Colombia}
\email{aarubianos@udistrital.edu.co}

\dedicatory{Dedicated to Mikhail Malakhaltsev. May he find peace.}

\begin{abstract}
We prove a theorem of Larson--Sweedler type for Hopf monads on rigid monoidal categories. The classical integral is replaced by a module map from the unit into a free module. We call the map nondegenerate if, at every object, the copairing that it forms with the left coevaluation is the coevaluation of a duality in the base. If the base has equalizers, a bimonad has a nondegenerate module map if and only if it is a Hopf monad and its free functor has a left adjoint, which over an abelian base means that this functor is exact. Without equalizers, a nondegenerate map still gives a left antipode, but the right one can be missing, as an example over every field shows. Over a finite tensor category, one triangle identity at a projective generator recognizes the Hopf monads among the linear right-exact bimonads. We recover the classical theorem over a principal ideal domain.
\end{abstract}


\maketitle	

\section{Introduction}\label{sec:intro}

Let $A$ be a finite-dimensional bialgebra over a field, with comultiplication $\Delta$ and counit $\varepsilon$. An element $\Lambda\in A$ is a \emph{left integral element} if $a\Lambda=\varepsilon(a)\Lambda$ for every $a\in A$. The Larson--Sweedler theorem says that $A$ has an antipode if and only if, for some left integral element $\Lambda$, the bilinear form $(p,q)\mapsto(p\otimes q)\Delta(\Lambda)$ on the dual space $A^*$ is nondegenerate~\cite[\S 2, Thm.]{LS69}. Over a field of any characteristic, the elements of a finite group add up to such a $\Lambda$ in its group algebra (Example~\ref{ex:GroupAlgebra}). We prove a theorem of this kind for monads on a rigid monoidal category.

Let $T$ be a monad on a rigid monoidal category $\CC$, with category of modules $\CC^T$, and let $F\colon\CC\to\CC^T$ be the free functor, the left adjoint of the forgetful functor $U$. A \emph{bimonad} structure on $T$ amounts to a monoidal structure on $\CC^T$ that $U$ preserves strictly, and it gives $T=UF$ comonoidal maps $T(X\otimes Y)\to T(X)\otimes T(Y)$. A bimonad is a \emph{left Hopf monad} if each of its modules has a left dual, and a \emph{Hopf monad} if each of its modules has a left and a right dual~\cite[Thm.~3.8]{BV07}. The left and the right duals come from a left and a right antipode, which are natural transformations, and yet a single morphism can guarantee that both exist. A bialgebra $A$ in a braided category gives the bimonad $A\otimes(-)$, whose modules are the $A$-modules. Hopf monads need no braiding, and the Drinfeld center of a finite tensor category is the category of modules of one of them~\cite[Cor.~5.14]{BV12} (Subsection~\ref{ssec:PrelCoend}).

For $T=A\otimes(-)$ on finite-dimensional vector spaces, the equation $a\Lambda=\varepsilon(a)\Lambda$ says that $\Lambda$ is a module map from the unit module to the regular module, which is the free module $F(\unit)$. Nondegeneracy says that $\Delta(\Lambda)$ is the coevaluation of a duality between two copies of the vector space $A$. A general Hopf monad, however, need not have a nonzero module map $\unit\to F(\unit)$. For the exterior algebra on one odd generator, in finite-dimensional super vector spaces over a field of characteristic different from $2$, every module map $\unit\to F(\unit)$ is zero, because the elements that the generator annihilates are odd. There is a nonzero one $\unit\to F(M)$ for the odd line $M$ (Example~\ref{ex:OddIntegralLine}). For a bimonad $T$ on $\CC$, we therefore consider module maps $\Lambda\colon\unit\to F(M)$, with the object $M$ as part of the data. For an object $X$ with left dual ${}^*X$, the \emph{left copairing} of $\Lambda$ at $X$ is the composite
\[
 \unit\xrightarrow{\ U(\Lambda)\ }T(M)\longrightarrow T(X\otimes{}^*X\otimes M)\longrightarrow T(X)\otimes T({}^*X\otimes M)
\]
in $\CC$, where the second arrow inserts the coevaluation $\unit\to X\otimes{}^*X$ and the third is a comonoidal map. The copairing is \emph{perfect} if it is the coevaluation of a duality in $\CC$, which makes $T({}^*X\otimes M)$ a left dual of $T(X)$. We call $\Lambda$ \emph{nondegenerate} if its left copairings are perfect at all objects.

Theorem~\ref{thm:TwistedCointegral} is our main result. Let $T$ be a bimonad on a rigid monoidal category $\CC$ with equalizers. A nondegenerate module map $\unit\to F(M)$ exists for some $M$ if and only if $T$ is a Hopf monad and $F$ has a left adjoint. When $\CC$ is abelian, the condition on $F$ means that $F$ is exact. The adjoint is part of what $\Lambda$ encodes, since $M\otimes U(-)$ is left adjoint to $F$ and $\Lambda$ is the unit of this adjunction at the unit module (Corollary~\ref{cor:PerfectData}). Moreover, $M$ is invertible, and $T$ determines it up to isomorphism (Proposition~\ref{prop:UniqueModuleMap}).

The classical theorem does not mention an adjoint, because the free functor of $A\otimes(-)$ has a left adjoint for every Hopf algebra $A$ in a braided rigid category with equalizers (Subsection~\ref{sec:criterion}). For other Hopf monads it can fail to exist. In characteristic $p>0$, an example is the monad of coinvariants, which takes a finite-dimensional representation of the cyclic group of order $p$ to its largest trivial quotient. Its free functor is not exact, so the monad has no nondegenerate module map, although some module map $\unit\to F(\unit)$ has a perfect left copairing at $\unit$. A perfect left copairing at $\unit$ does not give the Hopf property either (Subsection~\ref{sec:twistedcriterion}), and for this reason the definition asks for all objects.

The equalizers serve only to produce the right antipode. Over an arbitrary rigid monoidal category $\CC$, a nondegenerate module map $\unit\to F(M)$ exists for some $M$ if and only if $T$ is a left Hopf monad and $F$ has a left adjoint (Theorem~\ref{thm:RigidBase}). Perfect copairings give dualities only in $\CC$, and the proof lifts them to $\CC^T$.

A left Hopf monad whose free functor has a left adjoint is a Hopf monad if $\CC$ has equalizers, if the monad reflects isomorphisms, or if some positive iterate of the double dual functor ${}^{**}(-)$ is isomorphic to the identity, as over a braided or pivotal category (Theorem~\ref{thm:LeftHopfToHopf}). These three hypotheses cannot all be omitted. For every field $\kk$, Theorem~\ref{thm:Counterexample} gives a $\kk$-linear rigid monoidal category with finite direct sums and split idempotents, and on it a left Hopf monad that is not a Hopf monad, although its free functor has a left adjoint. The category is built from crossingless matchings in a strip (Appendix~\ref{sec:Counterexample}), and the modules come from a family of matchings that is closed under left duals but not under right duals. We do not know a reference for an earlier example on a rigid monoidal category.

Now let $\CC$ be a finite tensor category over a field $\kk$, whose unit need not be simple. Let $T$ be a $\kk$-linear right-exact bimonad on $\CC$, and let $P$ be a projective generator of $\CC$. A module map $\unit\to F(M)$ is then nondegenerate as soon as its left copairing at $P$ is perfect (Proposition~\ref{prop:OneGenerator}). A duality has two triangle identities, and one of them already recognizes Hopf monads. By Theorem~\ref{thm:PerfectCointegral}, $T$ is a Hopf monad if and only if, for some $M$ and some module map $\unit\to F(M)$, the left copairing at $P$ satisfies the triangle identity on $T(P)$ with some morphism $T({}^*P\otimes M)\otimes T(P)\to\unit$ of $\CC$. Here $F$ need not be exact, so the criterion also recognizes the monad of coinvariants, but $T$ no longer determines $M$ (Subsection~\ref{sec:onetriangle}).

For a bialgebra that is free of finite rank over a principal ideal domain, we recover both directions of the classical theorem without relying on it (Corollary~\ref{cor:ClassicalLS}). For a bialgebra $A$ in a braided rigid monoidal category, the left copairings at all objects come from the one at $\unit$. So a module map $\unit\to A\otimes M$ with a perfect left copairing at $\unit$ makes $M$ invertible and $A$ a Hopf algebra with invertible antipode (Corollary~\ref{cor:BraidedBialgebra}). For $M=\unit$ and finitely generated projective modules over a commutative ring, this is known in dual form~\cite[Thm.~2 and Prop.~4]{Par71}.

Integrals give antipodes in other settings too. A nondegenerate left integral suffices for finite-dimensional weak bialgebras~\cite[Thm.~4.1]{Vec03} and for right bialgebroids that are finitely generated and projective over the base on both sides~\cite[Def.~6.1 and Thm.~6.3]{Boh05}. Over a braided monoidal category, suitable pairs of integrals suffice for dualizable bialgebras~\cite[Prop.~4.13]{JFR25} and, if the category is closed, for categories enriched in comonoids whose morphism objects have duals~\cite[Thm.~4.16(i)]{BFVV21}. We do not know a reference for a criterion of Larson--Sweedler type for bimonads on an arbitrary rigid monoidal category.

The object $M$ also governs the integrals of~\cite{BV07}, which are certain natural transformations from $T$ to an endofunctor of $\CC$ and generalize the integral functionals on a Hopf algebra. Let $T$ be an integral Hopf monad on a rigid monoidal category $\CC$, that is, one that reflects isomorphisms and whose Hopf modules admit coinvariants preserved by $T$ (Definition~\ref{def:IntBimonad}). Its universal left and right integrals take values in autoequivalences of $\CC$~\cite[Thm.~5.3]{BV07}. These are $(-)\otimes W$ and $W\otimes(-)$, respectively, for one invertible object $W$ (Lemma~\ref{lem:RightIntLine}), and they need not be isomorphic (Example~\ref{ex:DistinctTargets}). If $\CC$ has equalizers, then $T$ has a nondegenerate module map $\unit\to F(M)$ by Theorems~\ref{thm:TwistedCointegral} and~\ref{thm:IntegralPairings}, and $W$ is the inverse of $M$ (Proposition~\ref{prop:UniqueModuleMap}). If $T$ is $\kk$-linear and both $\CC$ and $\CC^T$ are finite tensor categories, then $M$ is the relative modular object of $U$~\cite[Def.~4.4]{Shi17b} (Theorem~\ref{thm:RelativeIntegralTargets}).

For $M=\unit$ no equalizers are needed. A bimonad on any rigid monoidal category has a nondegenerate module map $\unit\to F(\unit)$ if and only if it is a Hopf monad and the left and right adjoints of $U$ are isomorphic (Corollary~\ref{cor:NondegenerateCointegral}). The last condition makes sense for any strong monoidal functor between rigid monoidal categories that has a left and a right adjoint, and there it holds if and only if the right adjoint admits a Frobenius monoidal structure (Corollary~\ref{cor:FrobeniusRightAdjoint}). Over an algebraically closed field, this was known for tensor functors whose right adjoint is exact and faithful~\cite[Prop.~3.7]{JY26}, and~\cite[Question~3.8]{JY26} asks whether faithfulness can be dropped. It can, for the structure induced by a suitable isomorphism between the two adjoints.

The paper is organized as follows. Section~\ref{sec:Prel} recalls the background on monoidal categories, Hopf monads and finite tensor categories, and fixes the notation. Section~\ref{sec:Integrals} treats Hopf modules and integrals, and determines the targets of the universal integrals. Section~\ref{sec:LarsonSweedler} proves the criteria, first over a rigid monoidal category and then over a finite tensor category, studies norms and Frobenius pairings, and ends with examples. Appendix~\ref{sec:Counterexample} constructs the example of Theorem~\ref{thm:Counterexample}.


\section{Preliminaries and notation}\label{sec:Prel}

In this section we fix the categorical and algebraic background, and we set the notation used throughout the paper. We assume familiarity with basic category theory, monoidal categories, and Hopf algebras. For a more detailed treatment of these topics, we refer to~\cite{BV07,EGNO15,Shi17a,Wal24}.

Unless otherwise specified, $\kk$ is an arbitrary field, categories are locally small, and the natural transformations between any two functors under consideration form a set, as when the source category is essentially small. We write $\Vec_{\kk}$ for the category of $\kk$-vector spaces and $\Vec^{\mathrm{fd}}_{\kk}$ for its full subcategory of finite-dimensional vector spaces.

\subsection{Monoidal categories}\label{ssec:PrelMonoidal}

By Mac Lane's strictness theorem~\cite[Thm.~2.8.5]{EGNO15}, every monoidal category $(\CC, \otimes, \unit)$ is monoidally equivalent to a \emph{strict} one, that is, one whose associativity and unit isomorphisms are identities. Unless otherwise specified, we take all monoidal categories to be strict.

A functor $F \colon \CC \to \mathcal{D}$ between monoidal categories is \emph{monoidal} if it is equipped with a natural transformation $F^{(2)}_{X,Y} \colon F(X) \otimes F(Y) \to F(X \otimes Y)$ and a morphism $F^{(0)} \colon \unit \to F(\unit)$, satisfying the usual associativity and unit coherence conditions. Further, $F$ is called \emph{strong monoidal} if $F^{(2)}$ and $F^{(0)}$ are isomorphisms, and \emph{strict monoidal} if both are identities. Dually, $F$ is \emph{comonoidal} (or \emph{opmonoidal}) if it is equipped with a natural transformation $F^{X,Y}_{(2)} \colon F(X \otimes Y) \to F(X) \otimes F(Y)$ and a morphism $F_{(0)} \colon F(\unit) \to \unit$, satisfying the dual coherence conditions. A natural transformation between two monoidal (resp.\ comonoidal) functors is \emph{monoidal} (resp.\ \emph{comonoidal}) if it is compatible with these structure morphisms.

A monoidal category $\CC$ is \emph{braided} if it is equipped with a natural isomorphism $c_{X,Y} \colon X \otimes Y \to Y \otimes X$ (the \emph{braiding}) satisfying the \emph{hexagon axioms}. These axioms make the braiding trivial on the unit, that is, $c_{X, \unit} = \id_X = c_{\unit, X}$ for every $X \in \CC$. The braided category $\CC$ is \emph{symmetric} if $c_{Y, X} \circ c_{X, Y} = \id_{X \otimes Y}$ for all $X, Y \in \CC$.

A \emph{left dual} of an object $X \in \CC$ is an object ${}^*X \in \CC$ with morphisms $\ev^l_X \colon {}^*X \otimes X \to \unit$ (the \emph{left evaluation}) and $\coev^l_X \colon \unit \to X \otimes {}^*X$ (the \emph{left coevaluation}) that satisfy the \emph{triangle identities}
\[
    (\id_X \otimes \ev^l_X) \circ (\coev^l_X \otimes \id_X) = \id_X, \qquad
    (\ev^l_X \otimes \id_{{}^*X}) \circ (\id_{{}^*X} \otimes \coev^l_X) = \id_{{}^*X}.
\]
Similarly, a \emph{right dual} of $X$ is an object $X^* \in \CC$ with morphisms $\ev^r_X \colon X \otimes X^* \to \unit$ and $\coev^r_X \colon \unit \to X^* \otimes X$ that satisfy the corresponding identities. Left and right duals, when they exist for an object, are unique up to unique isomorphism. The category $\CC$ is called \emph{left rigid} (respectively, \emph{right rigid}) if every object of $\CC$ admits a left (resp.\ right) dual, and \emph{rigid} if it is both left and right rigid.

In a left (resp.\ right) rigid category we fix a left (resp.\ right) dual of each object. Left duals define a strong monoidal functor ${}^*(-) \colon \CC^{\op} \to \CC$, the \emph{left duality functor}, where $\CC^{\op}$ has the opposite morphisms and the reversed monoidal product; it sends $f \colon X \to Y$ to its \emph{transpose}
\[
{}^*f := (\ev^l_Y \otimes \id_{{}^*X}) \circ (\id_{{}^*Y} \otimes f \otimes \id_{{}^*X}) \circ (\id_{{}^*Y} \otimes \coev^l_X) \colon {}^*Y \to {}^*X.
\]
Analogously, right duals define a strong monoidal functor $(-)^* \colon \CC^{\op} \to \CC$, the \emph{right duality functor}. By abuse of notation, we apply silently the canonical isomorphisms ${}^*Y \otimes {}^*X \cong {}^*(X \otimes Y)$ and $\unit \cong {}^*\unit$, their analogues for right duals and, if $\CC$ is rigid, the natural isomorphisms $({}^*X)^* \cong X \cong {}^*(X^*)$.

An object $L \in \CC$ is \emph{invertible} if $L \otimes L' \cong \unit_\CC \cong L' \otimes L$ for some $L' \in \CC$, which is then unique up to isomorphism and denoted by $L^{-1}$. If $\CC$ is left (resp.\ right) rigid, then $L^{-1} \cong {}^*L$ (resp.\ $L^{-1} \cong L^*$), because ${}^*L \otimes (-)$ (resp.\ $L^* \otimes (-)$) is an adjoint of the equivalence $L \otimes (-)$.

Our main example of a monoidal category is $\Vec^{\mathrm{fd}}_{\kk}$ under the tensor product $\otimes_{\kk}$ of vector spaces. It is symmetric via the flip $v \otimes w \mapsto w \otimes v$, and rigid, both duals of $V$ being the linear dual $V^* = \Hom_{\kk}(V, \kk)$.

For a group $G$ with identity element $e$, the category $\Vec^G_{\mathrm{fd}}$ consists of $G$-graded vector spaces $V = \bigoplus_{g \in G} V_g$ with each $V_g$ finite-dimensional and all but finitely many zero, together with degree-preserving $\kk$-linear maps as morphisms. It is monoidal under the graded tensor product $(V \otimes W)_g = \bigoplus_{h h' = g} V_h \otimes W_{h'}$, with unit $\kk$ placed in degree $e$, and rigid with duals graded by $(V^*)_g = (V_{g^{-1}})^*$. When $G$ is abelian, the flip makes $\Vec^G_{\mathrm{fd}}$ symmetric.

\subsection{Algebraic structures}\label{ssec:PrelAlgStr}

Let $\CC$ be a monoidal category. An \emph{algebra} in $\CC$ is a triple $(A, m, u)$, where $A \in \CC$, and $m \colon A \otimes A \to A$ (the \emph{multiplication}) and $u \colon \unit \to A$ (the \emph{unit}) are morphisms in $\CC$ satisfying the associativity and unit axioms. Dually, a \emph{coalgebra} in $\CC$ is a triple $(C, \Delta, \varepsilon)$, where $\Delta \colon C \to C \otimes C$ (the \emph{comultiplication}) and $\varepsilon \colon C \to \unit$ (the \emph{counit}) satisfy the coassociativity and counit axioms. Morphisms of algebras and of coalgebras preserve both structure morphisms.

Given an algebra $(A, m, u)$ in $\CC$, a \emph{left $A$-module} is a pair $(M, \mu)$, where $M \in \CC$ and $\mu \colon A \otimes M \to M$ (the \emph{left action}) is a morphism in $\CC$ satisfying $\mu \circ (\id_A \otimes \mu) = \mu \circ (m \otimes \id_M)$ and $\mu \circ (u \otimes \id_M) = \id_M$.

Dually, let $(C, \Delta, \varepsilon)$ be a coalgebra in $\CC$. A \emph{right $C$-comodule} is a pair $(M, \rho)$, where $M \in \CC$, and $\rho \colon M \to M \otimes C$ (the \emph{right coaction}) is a morphism in $\CC$ satisfying the coassociativity and counit axioms. A \emph{morphism of right $C$-comodules} is a morphism of $\CC$ commuting with the coactions. Left $C$-comodules, with coaction $\rho \colon M \to C \otimes M$, and their morphisms are defined analogously.

Comodules dualize along the rigid structure of $\CC$. By~\cite[Lem.~4.1]{BV07}, if $\CC$ is right rigid, the right dual $M^*$ of a left $C$-comodule inherits a right $C$-coaction; dually, if $\CC$ is left rigid, the left dual ${}^*M$ of a right $C$-comodule inherits a left $C$-coaction. Explicitly,
\begin{equation}\label{eq:DualCoact}
\begin{aligned}
    \rho^r &:= (\id_{M^* \otimes C} \otimes \ev^r_M) \circ (\id_{M^*} \otimes \rho \otimes \id_{M^*}) \circ (\coev^r_M \otimes \id_{M^*}) \colon M^* \to M^* \otimes C, \\
    \rho^{\ell} &:= (\ev^l_M \otimes \id_{C \otimes {}^*M}) \circ (\id_{{}^*M} \otimes \rho \otimes \id_{{}^*M}) \circ (\id_{{}^*M} \otimes \coev^l_M) \colon {}^*M \to C \otimes {}^*M,
\end{aligned}
\end{equation}
the first for a left $C$-comodule, the second for a right one.

Suppose now that $\CC$ is braided. A \emph{bialgebra} in $\CC$ is a tuple $(H, m, u, \Delta, \varepsilon)$ such that $(H, m, u)$ is an algebra, $(H, \Delta, \varepsilon)$ is a coalgebra, and $\Delta$ and $\varepsilon$ are morphisms of algebras, where $H \otimes H$ has the multiplication $(m \otimes m) \circ (\id_H \otimes c_{H, H} \otimes \id_H)$. It is a \emph{Hopf algebra} if the identity of $H$ has a two-sided convolution inverse $S \colon H \to H$ (the \emph{antipode}), that is, $m \circ (\id_H \otimes S) \circ \Delta = u \circ \varepsilon = m \circ (S \otimes \id_H) \circ \Delta$. Over $\CC = \Vec_{\kk}$, braided by the flip, these notions recover the classical ones, and we use the sumless Sweedler notation $\Delta(h) = h_{(1)} \otimes h_{(2)}$ for the comultiplication.

\subsection{Monads, bimonads and Hopf monads}\label{ssec:PrelMonad}

For a category $\CC$, the category $\End(\CC)$ of endofunctors on $\CC$ is strict monoidal, with composition of endofunctors as monoidal product and the identity functor $\id_{\CC}$ as unit object, so that the algebraic notions of Subsection~\ref{ssec:PrelAlgStr} apply to it. We write $T^2 := T \circ T$ for an endofunctor $T$ on $\CC$ and, for a natural transformation $\theta \colon F \Rightarrow F'$ and functors $G$ and $H$, we write $\theta G \colon F \circ G \Rightarrow F' \circ G$ and $H \theta \colon H \circ F \Rightarrow H \circ F'$ for the \emph{whiskerings} of $\theta$ by $G$ and by $H$, with components $(\theta G)_X := \theta_{G(X)}$ and $(H \theta)_X := H(\theta_X)$.

A \emph{monad} on $\CC$ is an algebra in $\End(\CC)$, that is, a triple $(T, m, u)$, where $T \colon \CC \to \CC$ is an endofunctor, and $m \colon T^2 \Rightarrow T$ (the \emph{multiplication}) and $u \colon \id_{\CC} \Rightarrow T$ (the \emph{unit}) are natural transformations satisfying, for all $X \in \CC$, the following axioms:
\begin{gather*}
    m_X \circ T(m_X) = m_X \circ m_{T(X)} \quad \text{(\emph{associativity})}, \\
    m_X \circ u_{T(X)} = \id_{T(X)} = m_X \circ T(u_X) \quad \text{(\emph{unit property})}.
\end{gather*}

Let $(T, m, u)$ be a monad on $\CC$. A \emph{$T$-module} is a pair $(M, r)$, where $M \in \CC$ and $r \colon T(M) \to M$ is a morphism in $\CC$, called the \emph{$T$-action}, satisfying $r \circ T(r) = r \circ m_M$ and $r \circ u_M = \id_M$. Given $T$-modules $(M, r)$ and $(N, s)$, a morphism $f \colon M \to N$ in $\CC$ is \emph{$T$-linear}, or a \emph{morphism of $T$-modules} (a \emph{module map}), if $f \circ r = s \circ T(f)$. The $T$-modules and their $T$-linear morphisms form the \emph{Eilenberg--Moore category} $\CC^T$ of $T$.

We denote by $U_T \colon \CC^T \to \CC$ the \emph{forgetful functor}, which maps a $T$-module $(M, r)$ to the object $M$, and acts as the identity on morphisms. There is an adjunction
\[
    F_T \dashv U_T \colon \CC^T \rightleftarrows \CC,
\]
where the \emph{free functor} $F_T$ sends an object $X \in \CC$ to the $T$-module $(T(X), m_X)$ and a morphism $f \colon X \to Y$ in $\CC$ to $T(f)$. Its unit is $u$ and its counit at $(M, r)$ is the action $r$; in particular
\begin{equation}\label{eq:FreeAdj}
    \Hom_{\CC^T}\bigl(F_T(X), (N, s)\bigr) \longrightarrow \Hom_{\CC}(X, N), \qquad g \longmapsto U_T(g) \circ u_X,
\end{equation}
is a bijection for all $X \in \CC$ and $(N, s) \in \CC^T$, with inverse $h \mapsto s \circ T(h)$.

Conversely, by~\cite[Ex.~1.1]{BV07}, any adjunction $F \dashv G \colon \mathcal{D} \rightleftarrows \CC$ with unit $\eta$ and counit $\varepsilon$ gives rise to a monad on $\CC$ whose endofunctor is $G \circ F$, whose multiplication is $G \varepsilon F$, and whose unit is $\eta$.

Let $(\CC, \otimes, \unit)$ be a monoidal category. Unless otherwise indicated, the rest of this subsection follows~\cite{BV07}. The notion of a bimonad was introduced by~\cite{Moe02} under the name \emph{Hopf monad} and recast as \emph{opmonoidal monad} in~\cite{McCR02}; neither name is used here for it.

A monad $(T, m, u)$ on $\CC$ is a \emph{bimonad} if the functor $T$ is comonoidal and $m$ and $u$ are comonoidal natural transformations, the latter conditions reading, for all $X, Y \in \CC$,
\begin{gather}
    T^{X,Y}_{(2)} \circ m_{X \otimes Y} = (m_X \otimes m_Y) \circ T^{T(X),T(Y)}_{(2)} \circ T(T^{X,Y}_{(2)}), \label{eq:bimon1} \\
    T_{(0)} \circ m_{\unit} = T_{(0)} \circ T(T_{(0)}), \label{eq:bimon2} \\
    T^{X,Y}_{(2)} \circ u_{X \otimes Y} = u_X \otimes u_Y, \label{eq:bimon3} \\
    T_{(0)} \circ u_{\unit} = \id_{\unit}. \label{eq:bimon4}
\end{gather}
If $T$ is a bimonad, then $\CC^T$ is a monoidal category with
\[
(M, r) \otimes (N, s) := (M \otimes N,\; (r \otimes s) \circ T^{M,N}_{(2)}), \qquad \unit_{\CC^T} := (\unit, T_{(0)}).
\]
This assignment is a bijection between the bimonad structures on the monad $T$ and the monoidal structures on $\CC^T$ for which the forgetful functor $U_T \colon \CC^T \to \CC$ is strict monoidal~\cite[Thm.~2.3]{BV07}.

We use the definition of a Hopf monad on a rigid monoidal category introduced in~\cite{BV07}. Extensions to non-rigid categories, including that of~\cite{BLV11}, lie outside our scope.

\begin{definition}[Hopf monad]\label{def:HopfMonad}
Let $\CC$ be a left rigid monoidal category. A bimonad $(T, m, u)$ on $\CC$ is a \emph{left Hopf monad} if there is a natural transformation
\[
    s^l = \{ s^l_X \colon T({}^*T(X)) \to {}^*X \}_{X \in \CC},
\]
the \emph{left antipode}, such that for all $X \in \CC$,
\begin{align*}
    T_{(0)} \circ T(\ev^l_X) \circ T({}^*u_X \otimes \id_X)
    &= \ev^l_{T(X)} \circ \left(s^l_{T(X)} \circ T({}^*m_X) \otimes \id_{T(X)}\right) \circ T^{{}^*T(X), X}_{(2)}, \\
    (u_X \otimes \id_{{}^*X}) \circ \coev^l_X \circ T_{(0)}
    &= (m_X \otimes s^l_X) \circ T^{T(X), {}^*T(X)}_{(2)} \circ T(\coev^l_{T(X)}).
\end{align*}

Dually, if $\CC$ is right rigid, a bimonad $T$ on $\CC$ is a \emph{right Hopf monad} if there is a natural transformation
\[
    s^r = \{ s^r_X \colon T(T(X)^*) \to X^* \}_{X \in \CC},
\]
the \emph{right antipode}, such that for all $X \in \CC$,
\begin{align*}
    T_{(0)} \circ T(\ev^r_X) \circ T(\id_X \otimes u_X^*)
    &= \ev^r_{T(X)} \circ \left(\id_{T(X)} \otimes \bigl(s^r_{T(X)} \circ T(m_X^*)\bigr)\right) \circ T^{X, T(X)^*}_{(2)}, \\
    (\id_{X^*} \otimes u_X) \circ \coev^r_X \circ T_{(0)}
    &= (s^r_X \otimes m_X) \circ T^{T(X)^*, T(X)}_{(2)} \circ T(\coev^r_{T(X)}).
\end{align*}

If $\CC$ is rigid, a \emph{Hopf monad} on $\CC$ is a bimonad that is both a left and a right Hopf monad.
\end{definition}

We record the following results on left and right Hopf monads, as they are used later.

\begin{lemma}[{\cite[Thm.~3.8]{BV07}}]\label{lem:EMRigid}
Let $T$ be a bimonad on a left (resp.\ right) rigid monoidal category $\CC$. Then the following hold.
\begin{enumerate}
    \item[\textup{(i)}] $T$ is a left (resp.\ right) Hopf monad if and only if the Eilenberg--Moore category $\CC^T$ is left (resp.\ right) rigid, and a left (resp.\ right) antipode, when it exists, is unique.
    \item[\textup{(ii)}] If $T$ is a left (resp.\ right) Hopf monad, then the left (resp.\ right) dual of a $T$-module $(M, r)$ is given by
    \begin{equation}\label{eq:EMDuals}
        {}^*(M, r) = \bigl({}^*M,\; s^l_M \circ T({}^*r)\bigr)
        \qquad
        \text{(resp. } (M, r)^* = \bigl(M^*,\; s^r_M \circ T(r^*)\bigr)\text{)},
    \end{equation}
    with evaluation and coevaluation morphisms those of $\CC$.
\end{enumerate}
In particular, $\CC^T$ is rigid whenever $\CC$ is rigid and $T$ is a Hopf monad.
\end{lemma}

Let $T$ be a bimonad on a monoidal category $\CC$. The free functor $F_T$ is comonoidal, with structure maps $T^{X,Y}_{(2)}\colon F_T(X\otimes Y)\to F_T(X)\otimes F_T(Y)$ and $T_{(0)}\colon F_T(\unit)\to\unit_{\CC^T}$, which are $T$-linear by~\eqref{eq:bimon1} and~\eqref{eq:bimon2}. The \emph{left} and \emph{right fusion operators} of $T$ are the natural transformations with components
\begin{equation}\label{eq:FusionOp}
H^\ell_{X,Y}:=(\id_{T(X)}\otimes m_Y)\circ T^{X,T(Y)}_{(2)},\qquad H^r_{X,Y}:=(m_X\otimes\id_{T(Y)})\circ T^{T(X),Y}_{(2)},
\end{equation}
from $T(X\otimes T(Y))$ and $T(T(X)\otimes Y)$, respectively, to $T(X)\otimes T(Y)$ \cite[\S 2.6]{BLV11}. For $X\in\CC$ and $(M,r)\in\CC^T$, the \emph{left} and \emph{right Hopf operators} of the free--forgetful adjunction are the $T$-linear maps
\begin{equation}\label{eq:HopfOp}
h^\ell_{X,(M,r)}:=(\id_{T(X)}\otimes r)\circ T^{X,M}_{(2)},\qquad h^r_{(M,r),X}:=(r\otimes\id_{T(X)})\circ T^{M,X}_{(2)},
\end{equation}
from $F_T(X\otimes M)$ and $F_T(M\otimes X)$ to $F_T(X)\otimes(M,r)$ and $(M,r)\otimes F_T(X)$, respectively~\cite[\S 2.8]{BLV11}. At free modules the Hopf operators are the fusion operators: substituting $(M,r)=F_T(Y)=(T(Y),m_Y)$ in the definition of $h^\ell$ gives $U_T(h^\ell_{X,F_T(Y)})=H^\ell_{X,Y}$, and likewise $U_T(h^r_{F_T(X),Y})=H^r_{X,Y}$, for all $X,Y\in\CC$. These operators characterize left and right Hopf monads, as follows.

\begin{lemma}[{\cite[Thms.~2.15 and~3.10]{BLV11}}]\label{lem:HopfFusion}
Let $T$ be a bimonad on a left (resp.\ right) rigid monoidal category $\CC$. The following conditions are equivalent.
\begin{enumerate}
    \item $T$ is a left (resp.\ right) Hopf monad.
    \item The left (resp.\ right) fusion operator $H^\ell$ (resp.\ $H^r$) of $T$ is invertible.
    \item The left (resp.\ right) Hopf operator $h^\ell$ (resp.\ $h^r$) of the free--forgetful adjunction of $T$ is invertible.
\end{enumerate}
\end{lemma}

In~\cite[\S 2.7]{BLV11}, condition~(b) is the definition of a left (resp.\ right) Hopf monad, and Theorem~3.10 there identifies that notion with condition~(a).

Tensoring with a bialgebra gives a bimonad on a braided monoidal category. We follow \cite[Exs.~2.2 and~3.10]{BV07}.

\begin{example}\label{ex:RepBimonad}
Let $(\mathcal{V}, \otimes, \unit, c)$ be a braided monoidal category and $A = (A, m_A, u_A, \Delta_A, \varepsilon_A)$ a bialgebra in $\mathcal{V}$. The endofunctor $T_A := A \otimes (-) \colon \mathcal{V} \to \mathcal{V}$ carries a canonical bimonad structure with multiplication $m_A \otimes \id_X$, unit $u_A \otimes \id_X$, comonoidal counit $\varepsilon_A$ (after the identification $T_A(\unit) = A$), and comonoidal structural map
\[
    (T_A)^{X,Y}_{(2)} := (\id_A \otimes c_{A, X} \otimes \id_Y) \circ (\Delta_A \otimes \id_X \otimes \id_Y) \colon A \otimes X \otimes Y \to A \otimes X \otimes A \otimes Y.
\]
Bimonads of this form are called \emph{representable}, since $T_A$ is determined by the single object $A \in \mathcal{V}$ via the monoidal product. If $\mathcal{V}$ is rigid and $A$ is a Hopf algebra in $\mathcal{V}$ with invertible antipode $S_A$, then $T_A$ is a Hopf monad.
\end{example}

\subsection{Finite tensor categories, coends and the central monad}\label{ssec:PrelCoend}

Recall that a \emph{finite abelian category} over $\kk$ is a $\kk$-linear abelian category equivalent to the category of finite-dimensional modules over a finite-dimensional $\kk$-algebra; equivalently, one with finite-dimensional morphism spaces, objects of finite length, enough projectives, and finitely many isomorphism classes of simple objects. A \emph{finite tensor category} over $\kk$ is a rigid monoidal category that is a non-zero finite abelian category over $\kk$ and whose monoidal product is $\kk$-linear in each variable. Over an algebraically closed field, this is what~\cite[Def.~1.8.6 and \S4.1]{EGNO15} calls a finite multitensor category; we use the term over any field, as~\cite[Def.~2.4]{Shi17b} does. We call $\unit$ \emph{absolutely simple} if $\End(\unit) = \kk$, which over an algebraically closed field agrees with $\unit$ being simple as an object of the underlying abelian category. Neither simplicity nor absolute simplicity of $\unit$ is part of the definition of a finite tensor category.

The central monad of a finite tensor category, one of our main examples, is presented by a coend. Following~\cite[\S IX.6]{MC98}, we write $\int^{X \in \CC} F(X, X)$ for the coend of a functor $F \colon \CC^{\op} \times \CC \to \mathcal{D}$, that is, for the target of its universal dinatural transformation~\cite[\S 3.5]{BV12}.

Let $\mathcal D$ be a finite tensor category. For every $X \in \mathcal D$ the functor $(-) \otimes X$ is exact, so the coend
\[
 Z(X)=\int^{Y\in\mathcal D}{}^* Y\otimes X\otimes Y
\]
exists by~\cite[Thm.~3.4]{Shi17a}. The functor $Z$ underlies a Hopf monad on $\mathcal D$, the \emph{central monad}, and, over an algebraically closed field and with a simple unit, it is also the underlying functor of the central Hopf monad $A_2$ of~\cite[\S 2.2, Prop.~2.3]{BGR21} (cf.~\cite[\S 7.13]{EGNO15}). Its modules form the Drinfeld center $\mathcal Z(\mathcal D)$, whose objects are pairs consisting of an object of $\mathcal D$ and a half-braiding on it. More precisely, there is a strict monoidal isomorphism $\mathcal D^{Z} \cong \mathcal Z(\mathcal D)$ that is compatible with the forgetful functors to $\mathcal D$~\cite[Cor.~5.14]{BV12}.

\section{Integrals and their targets}\label{sec:Integrals}

Integrals of a bimonad generalize the integral functionals of a Hopf algebra. We use the Hopf modules and integrals of~\cite{BV07} and identify the targets of the universal integrals of a Hopf monad, under hypotheses on coinvariants and conservativity.

Throughout this section $(\CC, \otimes, \unit)$ denotes a monoidal category and $(T, m, u)$ a bimonad on $\CC$; rigidity of $\CC$ and the Hopf condition on $T$ are assumed only where they are stated.

\subsection{Hopf modules}\label{ssec:HopfMod}

A Hopf module over a classical Hopf algebra $H$ is an object carrying compatible $H$-module and $H$-comodule structures, and the fundamental theorem of Hopf modules establishes that every such object is free on its coinvariant part. For a bimonad, $T(\unit)$ takes the place of the coalgebra $H$. The comonoidal structure of $T$ makes $T(\unit)$ into a coalgebra in $\CC$, with comultiplication $T^{\unit, \unit}_{(2)}$ and counit $T_{(0)}$, and $F_T(\unit) = (T(\unit), m_{\unit})$ into a coalgebra in the Eilenberg--Moore category $\CC^T$. By a \emph{left} (resp.\ \emph{right}) \emph{$T$-comodule} we mean a left (resp.\ right) $T(\unit)$-comodule.

\begin{definition}[Hopf modules]\label{def:HopfMod}
A \emph{right Hopf $T$-module} is a right $(T(\unit), m_{\unit})$-comodule in the Eilenberg--Moore category $\CC^T$. Explicitly, it is a triple $(M, r, \rho)$ such that $(M, r)$ is a $T$-module, $(M, \rho)$ is a right $T$-comodule, and the following compatibility condition holds:
\[
    \rho \circ r = (r \otimes m_{\unit}) \circ T^{M, T(\unit)}_{(2)} \circ T(\rho).
\]
A \emph{morphism of right Hopf $T$-modules} $f \colon (M, r, \rho) \to (M', r', \rho')$ is a morphism $f \colon M \to M'$ in $\CC$ that is at once a morphism of $T$-modules and of right $T$-comodules.
\end{definition}

We denote by $\mathrm{Hopf}_T$ the category of right Hopf $T$-modules. A \emph{left Hopf $T$-module} is defined dually, as a left $(T(\unit), m_{\unit})$-comodule in $\CC^T$.

The free right Hopf $T$-module on an object $X \in \CC$ is $\widetilde T(X) := (T(X), m_X, T^{X, \unit}_{(2)})$~\cite[Lem.~4.3]{BV07}, and $\widetilde T(f) := T(f)$ defines a functor $\widetilde T \colon \CC \to \mathrm{Hopf}_T$.

When $T$ is a Hopf monad and $\CC$ is rigid, the dual $T$-actions of~\eqref{eq:EMDuals} are compatible with the dual coactions of~\eqref{eq:DualCoact}, so duality lifts from modules to Hopf modules.

\begin{lemma}[{\cite[Lem.~4.4 and Rem.~3.6]{BV07}}]\label{lem:DualLift}
Let $T$ be a Hopf monad on a rigid monoidal category $\CC$. The right dual of a left Hopf $T$-module is a right Hopf $T$-module, and the left dual of a right Hopf $T$-module is a left Hopf $T$-module. Both assignments are functorial, defining contravariant functors between the category of left Hopf $T$-modules and the category of right Hopf $T$-modules.
\end{lemma}

An equalizer categorifies the space of coinvariant elements of a classical comodule.

\begin{definition}[Coinvariants]\label{def:Coinvar}
A right $T$-comodule $(M, \rho)$ is said to \emph{admit coinvariants} if the pair $(\rho,\; \id_M \otimes u_{\unit})$ has an equalizer $i \colon M^{\mathrm{co}T} \to M$. The object $M^{\mathrm{co}T}$ is the \emph{coinvariant part} of $M$, and $T$ \emph{preserves} it if $T(i)$ is an equalizer of the pair $(T(\rho),\; T(\id_M \otimes u_{\unit}))$. A right Hopf $T$-module \emph{admits coinvariants}, with the same coinvariant part, when its underlying right $T$-comodule does.
\end{definition}

If every right Hopf $T$-module admits coinvariants, the universal property of equalizers makes $(-)^{\mathrm{co}T}$ a functor $\mathrm{Hopf}_T \to \CC$. A functor is called \emph{conservative} if it reflects isomorphisms, and a monad is \emph{conservative} when its underlying endofunctor is.

\begin{lemma}[{\cite[Thms.~4.5 and~4.6]{BV07}}]\label{lem:HopfFund}
Let $T$ be a right Hopf monad on a right rigid monoidal category $\CC$. Then the following hold.
\begin{enumerate}
    \item[\textup{(i)}] If $(M, r, \rho)$ is a right Hopf $T$-module whose underlying right $T$-comodule $(M, \rho)$ admits a coinvariant part $i \colon M^{\mathrm{co}T} \to M$ preserved by $T$, then $r \circ T(i) \colon \widetilde T(M^{\mathrm{co}T}) \to (M, r, \rho)$ is an isomorphism of right Hopf $T$-modules.
    \item[\textup{(ii)}] If every right Hopf $T$-module admits a coinvariant part preserved by $T$, then the functor $\widetilde T \colon \CC \to \mathrm{Hopf}_T$ is an equivalence of categories if and only if $T$ is conservative.
\end{enumerate}
\end{lemma}

\begin{remark}\label{rem:HopfFund2Cons}
In Lemma~\ref{lem:HopfFund}(ii), part~(i) gives $\widetilde T \circ (-)^{\mathrm{co}T} \cong \id_{\mathrm{Hopf}_T}$, and conservativity is what the other composite needs. Let $i$ be the coinvariant inclusion of $\widetilde T(X)$. By~\eqref{eq:bimon3}, $u_X = i \circ j_X$ for a unique $j_X \colon X \to T(X)^{\mathrm{co}T}$. Both $T(i)$ and $T(u_X)$ are equalizers of the same pair, the first because $T$ preserves the coinvariant part and the second by~\cite[Lem.~4.12]{BV07}. Thus $T(j_X)$ is invertible. Conservativity makes $j_X$ invertible, giving $(-)^{\mathrm{co}T} \circ \widetilde T \cong \id_{\CC}$. Conversely, let $\widetilde T$ be an equivalence and let $T(f)$ be invertible. Its inverse is again a morphism of Hopf $T$-modules, so $\widetilde T(f)$ is an isomorphism, and hence so is $f$.
\end{remark}

Exchanging left and right duals, coactions, and antipodes gives the left-handed versions of this subsection's definitions and results. Formally, let $\CC^{\mathrm{rev}}$ be the category $\CC$ with the reversed tensor product $X\otimes^{\mathrm{rev}}Y=Y\otimes X$. A left dual in $\CC$ is a right dual in $\CC^{\mathrm{rev}}$, the monad $T$ is a bimonad on $\CC^{\mathrm{rev}}$ with the comonoidal structure $T^{Y,X}_{(2)}$ at $(X,Y)$, and the left-handed notions for $\CC$ are the right-handed ones for $\CC^{\mathrm{rev}}$. In Lemma~\ref{lem:HopfFund} this gives left Hopf monads on left rigid monoidal categories. In particular, part~(i) holds for left Hopf $T$-modules by~\cite[Rem.~4.7]{BV07}, with free left Hopf $T$-module $(T(Y), m_Y, T^{\unit, Y}_{(2)})$ on $Y \in \CC$. We use these versions without further comment.

\subsection{Integrals}\label{ssec:int}

An integral of a bimonad is a natural transformation from $T$ to an endofunctor of $\CC$ whose components are morphisms of $T$-comodules for the trivial coaction on the target, given by $u_\unit\otimes\id$ on the left and by $\id\otimes u_\unit$ on the right.

\begin{definition}[Integrals]\label{def:int}
Let $(T, m, u)$ be a bimonad on $\CC$. For an endofunctor $K \in \End(\CC)$, a \emph{$K$-valued left integral of $T$} is a natural transformation $\lambda \colon T \Rightarrow K$ such that, for all $X \in \CC$,
\begin{equation}\label{eq:int1}
    (\id_{T(\unit)} \otimes \lambda_X) \circ T^{\unit, X}_{(2)}
    \;=\; u_{\unit} \otimes \lambda_X.
\end{equation}
Dually, a \emph{$K$-valued right integral of $T$} satisfies the mirror condition
\begin{equation}\label{eq:int2}
    (\lambda_X \otimes \id_{T(\unit)}) \circ T^{X, \unit}_{(2)}
    \;=\; \lambda_X \otimes u_{\unit}.
\end{equation}

A left (resp.\ right) integral $\lambda \colon T \Rightarrow K$ is said to be \emph{universal} if for every left (resp.\ right) integral $\mu \colon T \Rightarrow L$, there exists a unique natural transformation $\alpha \colon K \Rightarrow L$ such that $\mu = \alpha \circ \lambda$.
\end{definition}

The representable case recovers the classical notion.

\begin{example}\label{ex:IntRep}
Let $A$ be a bialgebra in a braided monoidal category $\mathcal{V}$, and let $T_A = A \otimes (-)$ be the bimonad of Example~\ref{ex:RepBimonad}. A morphism $\ell \colon A \to \unit$ determines a natural transformation $\ell \otimes \id \colon T_A \Rightarrow \id_{\mathcal{V}}$. By~\cite[Ex.~5.1]{BV07}, it is a left (resp.\ right) integral of $T_A$ if and only if $\ell$ is a classical left (resp.\ right) integral of $A$, that is, $(\id_A \otimes \ell) \circ \Delta_A = u_A \otimes \ell$ (resp.\ $(\ell \otimes \id_A) \circ \Delta_A = \ell \otimes u_A$). Evaluation at $X = \unit$ gives necessity. Conversely, the left identity at $X$ is the classical one tensored with $X$, and the right identity at $X$ follows from the classical one by the naturality of the braiding at $u_A$.
\end{example}

Specialized to $\mathcal V = \Vec^{\mathrm{fd}}_\kk$, the integrals $\ell$ of Example~\ref{ex:IntRep} are exactly the classical integral functionals, for which we fix notation. For a finite-dimensional Hopf algebra $A$ over $\kk$ we write
\begin{gather*}
    \int^\ell\! A^* := \bigl\{\ell \in A^* : \phi * \ell = \phi(1)\,\ell \text{ for all } \phi \in A^*\bigr\}, \\
    \int^r\! A^* := \bigl\{\ell \in A^* : \ell * \phi = \phi(1)\,\ell \text{ for all } \phi \in A^*\bigr\},
\end{gather*}
for the spaces of left and right \emph{integral functionals} on $A$, where $*$ is the convolution product $\phi * \psi := (\phi \otimes \psi) \circ \Delta_A$ of the dual algebra $A^*$. Both spaces are one-dimensional by the classical Larson--Sweedler theorem~\cite[Thm.~2.1.3]{Mon93}. The superscripts record handedness, not a coend variable as in Subsection~\ref{ssec:PrelCoend}.

Universal integrals are constructed, on the dual side, as coinvariant parts of the duals of the $T$-comodules $T(X)$, so these coinvariants must exist. The fundamental theorem of Hopf modules also asks $T$ to preserve coinvariants, and its equivalence form (Lemma~\ref{lem:HopfFund}(ii)) asks $T$ to be conservative, for the reason isolated in Remark~\ref{rem:HopfFund2Cons}.

\begin{definition}[Integral bimonad]\label{def:IntBimonad}
A conservative bimonad $T$ on a rigid monoidal category $\CC$ is called \emph{integral} if all left and right Hopf $T$-modules, as well as the duals of the $T$-comodules $(T(X), T^{\unit, X}_{(2)})$ and $(T(X), T^{X, \unit}_{(2)})$ for $X \in \CC$, admit coinvariants preserved by $T$.
\end{definition}

\begin{remark}\label{rem:IntBimonadEx}
The coinvariant existence and preservation requirements hold in particular when $\CC$ has equalizers and $T$ preserves them, and for a Hopf monad the dual-comodule requirement is automatic, since those duals underlie the dual Hopf $T$-modules of Lemma~\ref{lem:DualLift}. Moreover, in the representable case $T = T_A = A \otimes (-)$ on $\Vec^{\mathrm{fd}}_\kk$, the bimonad $T_A$ is integral for every finite-dimensional bialgebra $A$.
\end{remark}

By~\cite[Prop.~5.2]{BV07}, an integral bimonad $T$ admits a universal left integral $\lambda^\ell \colon T \Rightarrow K^\ell$ and a universal right integral $\lambda^r \colon T \Rightarrow K^r$. These integrals are realized as coinvariant parts on the dual side, in the notation of Subsection~\ref{ssec:HopfMod}. Specifically, for each $X \in \CC$, the right dual $(\lambda^\ell_X)^* \colon K^\ell(X)^* \to T(X)^*$ is the coinvariant inclusion of the right $T$-comodule $(T(X)^*, \rho^r_X)$ obtained via~\eqref{eq:DualCoact} from the left $T$-comodule $(T(X), T^{\unit, X}_{(2)})$. Dually, the left dual ${}^*(\lambda^r_X) \colon {}^*K^r(X) \to {}^*T(X)$ is the coinvariant inclusion of the left $T$-comodule $({}^*T(X), \rho^\ell_X)$ obtained from $(T(X), T^{X, \unit}_{(2)})$, the right $T$-comodule underlying $\widetilde T(X)$. We refer to this as the \emph{dual-side realization} of the universal integrals.

The universal property of $\lambda^\ell$ in Definition~\ref{def:int} concerns natural transformations. The dual-side realization gives more: every component $\lambda^\ell_X$ is universal by itself, among the morphisms of left $T$-comodules from $(T(X),T^{\unit,X}_{(2)})$ to an object with the trivial coaction.

\begin{lemma}\label{lem:UniIntCoinv}
Let $T$ be an integral bimonad on a rigid monoidal category $\CC$, and let $X \in \CC$. Then the following hold.
\begin{enumerate}
    \item[\textup{(i)}] The morphism $\lambda^\ell_X \colon T(X) \to K^\ell(X)$ is an epimorphism.
    \item[\textup{(ii)}] Let $W \in \CC$. A morphism $c \colon T(X) \to W$ satisfies the left integral identity~\eqref{eq:int1} at $X$, that is,
\[
    (\id_{T(\unit)} \otimes c) \circ T^{\unit, X}_{(2)} = u_{\unit} \otimes c,
\]
if and only if $c = b \circ \lambda^\ell_X$ for a unique morphism $b \colon K^\ell(X) \to W$.
\end{enumerate}
\end{lemma}

\begin{proof}
\emph{Part~\textup{(i)}.} By the dual-side realization, $(\lambda^\ell_X)^*$ is an equalizer, hence a monomorphism. Right duality is a contravariant equivalence of $\CC$, so $\lambda^\ell_X$ is an epimorphism.

\emph{Part~\textup{(ii)}.} We transpose the integral identity along the coaction~\eqref{eq:DualCoact}, as in the proof of~\cite[Prop.~5.2]{BV07}. The morphism $c$ satisfies~\eqref{eq:int1} at $X$ if and only if
\[
    \rho^r_X \circ c^* = c^* \otimes u_{\unit}.
\]
This equality holds if and only if $c^*$ factors, uniquely, through the equalizer $(\lambda^\ell_X)^*$. The inverse of right duality transports this factorization to that of $c$ through $\lambda^\ell_X$.
\end{proof}

Applied to $\CC^{\mathrm{rev}}$, the lemma gives its right-handed version: every $\lambda^r_X$ is an epimorphism, and a morphism $c\colon T(X)\to W$ satisfies the right integral identity~\eqref{eq:int2} at $X$, that is, $(c\otimes\id_{T(\unit)})\circ T^{X,\unit}_{(2)}=c\otimes u_\unit$, if and only if $c=b\circ\lambda^r_X$ for a unique morphism $b\colon K^r(X)\to W$.

When $T$ is moreover an integral Hopf monad, the targets $K^\ell$ and $K^r$ are autoequivalences of $\CC$ by~\cite[Thm.~5.3]{BV07}, and the dual-side realization upgrades to a trivialization of the dual Hopf modules as free ones. The dual comodules above underlie the dual Hopf $T$-modules
\[
    \DD^r(X) := \bigl(T(X)^*,\; r^\flat_X := s^r_{T(X)} \circ T(m_X^*),\; \rho^r_X\bigr),
    \qquad
    \DD^\ell(X) := \bigl({}^*T(X),\; \ell^\flat_X := s^l_{T(X)} \circ T({}^*m_X),\; \rho^\ell_X\bigr),
\]
namely the right dual of the free left Hopf module $(T(X), m_X, T^{\unit,X}_{(2)})$ and the left dual of $\widetilde T(X)$, respectively.

\begin{lemma}\label{lem:UniIntTriv}
Let $T$ be an integral Hopf monad on a rigid monoidal category $\CC$. Then, for every $X \in \CC$, the morphisms
\begin{gather*}
    \Phi^\flat_X \colon T\bigl(K^\ell(X)^*\bigr)
      \xrightarrow{\; T((\lambda^\ell_X)^*) \;} T\bigl(T(X)^*\bigr)
      \xrightarrow{\; r^\flat_X \;} T(X)^*, \\
    \Psi^\flat_X \colon T\bigl({}^*K^r(X)\bigr)
      \xrightarrow{\; T({}^*(\lambda^r_X)) \;} T\bigl({}^*T(X)\bigr)
      \xrightarrow{\; \ell^\flat_X \;} {}^*T(X)
\end{gather*}
are isomorphisms of Hopf $T$-modules, contravariantly natural in $X$ in the sense that $T(f)^* \circ \Phi^\flat_Y = \Phi^\flat_X \circ T\bigl(K^\ell(f)^*\bigr)$ for every $f \colon X \to Y$, and likewise for $\Psi^\flat$ on the left-dual side.
\end{lemma}

\begin{proof}
Let $D_s$ be right duality and $a_X=r^\flat_X$ for $s=\ell$, and left duality and $a_X=\ell^\flat_X$ for $s=r$. By Lemma~\ref{lem:DualLift}, $\DD^r(X)$ and $\DD^\ell(X)$ are Hopf $T$-modules. Their coinvariant inclusions are the morphisms $i_X := D_s(\lambda^s_X)$, and $T$ preserves these coinvariant parts since $T$ is integral. Hence $a_X \circ T(i_X)$, which is $\Phi^\flat_X$ or $\Psi^\flat_X$, is an isomorphism of Hopf $T$-modules by Lemma~\ref{lem:HopfFund}(i) and its left-handed form. For the naturality, let $f \colon X \to Y$. By Lemma~\ref{lem:DualLift}, $D_s(T(f))$ is $T$-linear, and the naturality of $\lambda^s$ gives $D_s(T(f)) \circ i_Y = i_X \circ D_s(K^s(f))$. Therefore
\[
    D_s(T(f)) \circ a_Y \circ T(i_Y)
    \;=\; a_X \circ T\bigl(D_s(T(f)) \circ i_Y\bigr)
    \;=\; a_X \circ T(i_X) \circ T\bigl(D_s(K^s(f))\bigr). \qedhere
\]
\end{proof}

The isomorphisms of Lemma~\ref{lem:UniIntTriv}, and Lemma~\ref{lem:UniIntCoinv}(ii) for the components of an integral, are from the proofs of~\cite[Prop.~5.2 and Thm.~5.3]{BV07}, where the naturality of these isomorphisms in $X$ is implicit. We prove this naturality and the rest of Lemma~\ref{lem:UniIntCoinv}. Notice that the proofs of the two lemmas use neither conservativity of $T$ nor Lemma~\ref{lem:HopfFund}(ii), and Lemma~\ref{lem:UniIntCoinv} does not need $T$ to preserve the coinvariants of the dual comodules.

\subsection{Universal targets}\label{sec:relative}

Throughout this subsection $T$ is an integral Hopf monad on a rigid monoidal category $\CC$, with universal left and right integrals $\lambda^\ell\colon T\Rightarrow K^\ell$ and $\lambda^r\colon T\Rightarrow K^r$.

Write $F=F_T$, $U=U_T$ and $\mathcal B=\CC^T$. For either hand $s=\ell,r$, duality, Lemma~\ref{lem:UniIntTriv} and the free adjunction give a bijection
\begin{equation}\label{eq:UnivIntBij}
 \Hom_{\mathcal B}(Y,FX)\longrightarrow\Hom_\CC(UY,K^s X),
 \qquad f\longmapsto\lambda^s_X U(f).
\end{equation}
Indeed, let $D_s$ be right duality for $s=\ell$ and left duality for $s=r$. The bijection is the composite
\begin{align*}
 \Hom_{\mathcal B}(Y,FX)
 &\cong\Hom_{\mathcal B}(D_s(FX),D_sY)
 \cong\Hom_{\mathcal B}(F(D_sK^sX),D_sY)\\
 &\cong\Hom_\CC(D_sK^sX,D_s(UY))
 \cong\Hom_\CC(UY,K^sX).
\end{align*}
The outer bijections apply the duality functors of $\mathcal B$, rigid by Lemma~\ref{lem:EMRigid}, and of $\CC$. The second precomposes with the isomorphism $F(D_sK^sX)\to D_s(FX)$ of Lemma~\ref{lem:UniIntTriv}, and the third is the free adjunction~\eqref{eq:FreeAdj}. By naturality of $u$ and the unit law of the action, the free adjunct of that isomorphism is $D_s(\lambda^s_X)$. Since $U$ preserves the chosen duals, the first three bijections send $f$ to $D_s(U(f))D_s(\lambda^s_X)=D_s(\lambda^s_XU(f))$, and the last one returns $\lambda^s_XU(f)$.

We now show that both universal targets are given by tensoring with one invertible object, on opposite sides.

\begin{lemma}\label{lem:RightIntLine}
Let $T$ be an integral Hopf monad on a rigid monoidal category $\CC$, with universal right integral $\lambda\colon T\Rightarrow K$. Then $K(\unit)$ is invertible. More precisely, there are an invertible object $W$ and a natural isomorphism $t\colon K\Rightarrow W\otimes(-)$ such that $c=t\circ\lambda$ satisfies
\[
 c_{X\otimes M}=(c_X\otimes\id_M)(\id_{TX}\otimes r)T^{X,M}_{(2)}
\]
for every $X\in\CC$ and every $T$-module $(M,r)$. Dually, for a universal left integral $\lambda'\colon T\Rightarrow K'$ there is a natural isomorphism $K'\cong(-)\otimes W$. In particular $K'(\unit)\cong W\cong K(\unit)$.
\end{lemma}

\begin{proof}
Write $\mathcal B=\CC^T$, $F=F_T$, $U=U_T$ and $D={}^*(-)$. The functor $K$ is an autoequivalence by~\cite[Thm.~5.3]{BV07}. For a quasi-inverse $J$ of $K$, the right-integral bijection $f\mapsto\lambda_X U(f)$ of~\eqref{eq:UnivIntBij} gives $E=JU\dashv F$ and $U\dashv R=FJ$.

For $Y=(UY,r)\in\mathcal B$, the left Hopf operator $h^\ell_{X,Y}\colon F(X\otimes UY)\to FX\otimes Y$ of~\eqref{eq:HopfOp} has underlying map $(\id_{TX}\otimes r)T^{X,UY}_{(2)}$. It is an isomorphism by Lemma~\ref{lem:HopfFusion}. By coassociativity of $T_{(2)}$, the left Hopf operators are compatible with tensor products, that is, for all $Z,Y\in\mathcal B$,
\[
 h^\ell_{X,Z\otimes Y}=(h^\ell_{X,Z}\otimes\id_Y)\,h^\ell_{X\otimes UZ,Y} .
\]

Put $V=E(\unit_{\mathcal B})$ and let $d\colon\unit_{\mathcal B}\to F(V)$ be the unit of $E\dashv F$ there. Set $j_Y=(h^\ell_{V,Y})^{-1}(d\otimes\id_Y)$. For $b\colon V\otimes UY\to X$, the assignment $b\mapsto F(b)j_Y$ is a bijection onto $\Hom_{\mathcal B}(Y,FX)$. Indeed, transposing $UY$ gives a map $V\to X\otimes U(DY)$, whose adjunct, followed by $h^\ell_{X,DY}$, is a map $\unit_{\mathcal B}\to FX\otimes DY$. Transposing $DY$ back gives $F(b)j_Y$. Write $b_X\colon V\otimes TX\to X$ for the map corresponding to $\id_{FX}$. The compatibility with tensor products gives $j_{Z\otimes Y}=(h^\ell_{V\otimes UZ,Y})^{-1}(j_Z\otimes\id_Y)$. By this identity and naturality of $j$ and $h^\ell$, the map $(b_X\otimes\id_{UY})(\id_V\otimes U(h^\ell_{X,Y}))$ corresponds to
\[
 (h^\ell_{X,Y})^{-1}\bigl((F(b_X)j_{FX})\otimes\id_Y\bigr)h^\ell_{X,Y}=\id_{F(X\otimes UY)} .
\]
The map $b_{X\otimes UY}$ corresponds to the same identity, so
\[
 (b_X\otimes\id_{UY})(\id_V\otimes U(h^\ell_{X,Y}))=b_{X\otimes UY} .
\]

Let $W=V^*$ be the right dual and transpose $b_X$ to $c_X\colon TX\to W\otimes X$. The resulting adjunction bijection sends $f\colon Y\to FX$ to $c_X\circ U(f)$, and the identity for $b$ reads
\[
 c_{X\otimes UY}=(c_X\otimes\id_{UY})\circ U(h^\ell_{X,Y}).
\]
Set $Y=F(\unit)$ and precompose with $T(\id_X\otimes u_{\unit})$. Naturality of $c$ and the unit law $m_{\unit}\circ T(u_{\unit})=\id_{T(\unit)}$ give $(c_X\otimes\id_{T(\unit)})T^{X,\unit}_{(2)}=c_X\otimes u_{\unit}$. This is the right integral identity~\eqref{eq:int2}, so $c=t\circ\lambda$ for a natural transformation $t\colon K\Rightarrow W\otimes(-)$, because $\lambda$ is universal.

For every $Y\in\mathcal B$, postcomposition by $t_X$ identifies the two bijections $f\mapsto\lambda_X\circ U(f)$ and $f\mapsto c_X\circ U(f)$. By $U\dashv R$ and Yoneda, $R(t_X)$ is invertible. Since $UR=TJ$ is conservative, $t_X$ is invertible. Thus $W\otimes(-)$ is an equivalence. Choose $Q$ with $W\otimes Q\cong\unit$. Full faithfulness of $W\otimes(-)$ applied to $W\otimes Q\otimes W\cong W$ gives $Q\otimes W\cong\unit$. Consequently $K(\unit)\cong W$ is invertible.

Finally, let $\lambda'\colon T\Rightarrow K'$ be a universal left integral and let $J'$ be a quasi-inverse of $K'$. The left-integral bijection~\eqref{eq:UnivIntBij} gives a left adjoint $E'=J'U$ of $F$. We apply the preceding argument to the category $\CC^{\mathrm{rev}}$, on which $T$ is an integral Hopf monad with universal right integral $\lambda'$. The right dual of $V'=E'(\unit_{\mathcal B})$ in $\CC^{\mathrm{rev}}$ is the left dual ${}^*V'$ in $\CC$, so the argument gives $K'\cong(-)\otimes{}^*V'$. By uniqueness of the left adjoint of $F$, $V'\cong V$. Since $W=V^*$ is invertible, so is $V\cong{}^*W$, and both duals of $V$ are isomorphic to its inverse. Thus ${}^*V'\cong W$ and $K'\cong(-)\otimes W$.
\end{proof}

In the representable setting of~\cite[Ex.~5.4]{BV07}, both targets are given as left tensoring by the same invertible object. The base there is braided, so left and right tensoring by that object agree, consistently with the two forms in Lemma~\ref{lem:RightIntLine}.

Over finite tensor categories, the object $W$ can be computed from the modular objects of the two categories. In the rest of this subsection $\CC$ and $\mathcal B=\CC^T$ are finite tensor categories, as in \cite[\S4]{Shi17b}, and the monad $T$ and the functor $U\colon\mathcal B\to\CC$ are $\kk$-linear. For a finite tensor category $\mathcal X$ in this sense, the right exact \emph{Nakayama functor} of $\mathcal X$ is the endofunctor
\[
 \mathbb N^r_{\mathcal X}(M)=\int^{Y\in\mathcal X}\Hom_{\mathcal X}(M,Y)^*\otimes_\kk Y,
\]
where $\Hom_{\mathcal X}(M,Y)^*$ is the dual vector space~\cite[Eq.~(1.1)]{SS23}. If $\mathcal X$ is the category of finite-dimensional left modules over a finite-dimensional algebra $A$, then $\mathbb N^r_{\mathcal X}\cong A^*\otimes_A(-)$. The \emph{modular object} of $\mathcal X$ is $\alpha_{\mathcal X}=\mathbb N^r_{\mathcal X}(\unit_{\mathcal X})$~\cite[Def.~3.10 and Prop.~3.13]{Shi17b}. When $\unit_{\mathcal X}$ is absolutely simple, it is the object $\mathbf g_{\mathcal X}$ of~\cite[Eq.~(5.7) and Def.~5.8]{SS23}.

The relative modular object compares the two adjoints of $U$. For a Hopf monad on a rigid monoidal category, $U$ has the right adjoint $R(X)={}^*F(X^*)$, since rigidity of $\mathcal B$ and~\eqref{eq:EMDuals} give natural bijections
\[
 \Hom_{\mathcal B}(Y,{}^*F(X^*))
 \cong\Hom_{\mathcal B}(F(X^*),Y^*)
 \cong\Hom_\CC(X^*,(UY)^*)
 \cong\Hom_\CC(UY,X).
\]
If $F$ is exact, the \emph{relative modular object} $\chi_U$ is characterized by $R\cong F(-\otimes\chi_U)$~\cite[Lem.~4.3]{Shi17b}.

\begin{theorem}\label{thm:RelativeIntegralTargets}
Let $T$ be a $\kk$-linear integral Hopf monad on a finite tensor category $\CC$ over $\kk$ such that $\mathcal B=\CC^T$ is a finite tensor category. Then the free functor $F$ is exact, so the relative modular object $\chi_U$ exists, and for $W=\chi_U^{-1}$ there are natural isomorphisms
\[
 K^r(X)\cong W\otimes X,\qquad
 K^\ell(X)\cong X\otimes W .
\]
Moreover, $W\cong U(\alpha_{\mathcal B})^{-1}\otimes\alpha_{\CC}$.
\end{theorem}

\begin{proof}
The proof of Lemma~\ref{lem:RightIntLine} gives a left adjoint $E$ of $F$. Hence $F$ is exact and $\chi_U$ exists. Moreover, $E(\unit_{\mathcal B})$ is invertible, with $K^r\cong E(\unit_{\mathcal B})^*\otimes(-)$ and $K^\ell\cong(-)\otimes E(\unit_{\mathcal B})^*$. By~\cite[Eq.~(4.1) and Thm.~4.8]{Shi17b}, $\chi_U\cong E(\unit_{\mathcal B})$ and $\chi_U\cong\alpha_{\CC}^{-1}\otimes U(\alpha_{\mathcal B})$. Taking inverses gives $W\cong E(\unit_{\mathcal B})^*$ and the formula for $W$.
\end{proof}

For the center forgetful functor,~\cite[Prop.~3.11 and Ex.~4.5]{Shi17b} identifies $\chi_U$ with $\alpha_{\CC}^{-1}$ when the enveloping category $\CC\boxtimes\CC^{\mathrm{rev}}$ is rigid, hence a finite tensor category. This holds when $\kk$ is perfect or $\CC$ is the representation category of a finite-dimensional Hopf algebra~\cite[Rem.~3.7, Eq.~(4.1)]{Shi17a}. Thus, when the enveloping category is rigid and the central monad is integral, its universal targets take the unit to $W\cong\alpha_{\CC}\cong(D'_{\CC})^{-1}$, where $D'_{\CC}$, the socle of the projective cover of $\unit_{\CC}$, is the distinguished invertible object of~\cite[Def.~4.1 and Cor.~5.4]{Shi17a}. When $\unit_{\CC}$ is absolutely simple, $D'_{\CC}\cong\mathbf g_{\CC}^{-1}$~\cite[Cor.~5.10]{SS23}.

The functors $K^r$ and $K^\ell$ need not be isomorphic, even as ordinary functors, and we give an example with a central monad. For a finite-dimensional Hopf algebra $H$ over $\mathbb C$, the forgetful functor from the center of the category $\Rep(H)$ of finite-dimensional left $H$-modules is the restriction of modules from the Drinfeld double of $H$ to $H$~\cite[Prop.~7.14.6 and Prop.~7.14.8]{EGNO15}. The double is free of positive rank as a left $H$-module, and also as a right one, because its antipode is bijective and preserves $H$, so the central monad is exact and conservative. Since $\Rep(H)$ has equalizers and an exact monad preserves them, this Hopf monad is integral by Remark~\ref{rem:IntBimonadEx}.

\begin{example}\label{ex:DistinctTargets}
Let $q\in\mathbb C$ be a primitive cube root of unity and let $H$ be the $\mathbb C$-algebra with generators $g,x,y$ and relations
\[
 g^3=1,\qquad x^3=y^3=0,\qquad gx=qxg,\qquad gy=qyg,\qquad xy=qyx .
\]
The subalgebra generated by $x$ and $y$ is a truncated quantum plane, with basis $x^iy^j$ for $0\le i,j<3$, and $H$ is its smash product with the group algebra of $\langle g\rangle$, so $H$ has the basis $g^a x^iy^j$ for $0\le a,i,j<3$. We take $g$ grouplike and set $\Delta(x)=x\otimes1+g\otimes x$ and $\Delta(y)=y\otimes1+g^{-1}\otimes y$, with $\varepsilon(x)=\varepsilon(y)=0$. The comultiplication respects the relations. Indeed, the mixed terms of $\Delta(x)\Delta(y)-q\Delta(y)\Delta(x)$ cancel, because $xg^{-1}=qg^{-1}x$ and $gy=qyg$, and $\Delta(x)^3=\Delta(y)^3=0$ by the quantum binomial identity. The antipode sends $g$ to $g^{-1}$, $x$ to $-g^{-1}x$ and $y$ to $-gy$.

The element $t=(1+g+g^2)x^2y^2$ is a left integral of $H$, that is, $ht=\varepsilon(h)t$ for every $h\in H$, and it satisfies $tg=q^2t$. We claim that the modular object of $\Rep(H)$ is the one-dimensional module $\mathbb C_\psi$ of the character $\psi$ with $\psi(g)=q^2$ and $\psi(x)=\psi(y)=0$. The Nakayama functor takes the trivial module to $H^*\otimes_H\mathbb C$, where $h\in H$ acts on $f\in H^*$ by $(hf)(a)=f(ah)$, and the evaluation of functionals at $t$ identifies this module with $\mathbb C_\psi$. Since $W$ is the modular object of $\Rep(H)$ for the central monad, $W=\mathbb C_\psi$.

Let $X$ have basis $v,w$ with $gv=v$, $gw=qw$, $xv=yv=w$, and $xw=yw=0$. On $X\otimes W$ the operators $x$ and $y$ coincide. On $W\otimes X$ they act by the distinct multiples $q^2$ and $q$ of the same nonzero operator. Thus $X\otimes W$ and $W\otimes X$ are not isomorphic. Hence, for the central monad on $\Rep(H)$, the functors $K^r\cong W\otimes(-)$ and $K^\ell\cong(-)\otimes W$ are not isomorphic.
\end{example}

\section{A Larson--Sweedler theorem}\label{sec:LarsonSweedler}

This section recognizes Hopf monads among bimonads through module maps from the unit into free modules, in analogy with the classical Larson--Sweedler theorem. We begin over a rigid monoidal category, then assume that the base has equalizers, as every abelian category does, and in the criteria we use finiteness only to reduce the condition to one projective generator or to one triangle identity. The unit of the base need not be simple. Each subsection states its standing hypotheses.

\subsection{Perfect copairings}\label{sec:criterion}

In this subsection $\CC$ is a rigid monoidal category and $T$ is a bimonad on $\CC$. We write $F\colon\CC\to\CC^T$ for the free functor and $U$ for the forgetful functor, its right adjoint. Our criteria concern two families of module maps, built from the coevaluations $\coev^l_X\colon\unit\to X\otimes{}^* X$ and $\coev^r_X\colon\unit\to X^*\otimes X$ of the objects of $\CC$. For an object $M\in\CC$, a module map $\Lambda_M\colon\unit_{\CC^T}\to F(M)$ and each $X\in\CC$, they are
\begin{align*}
 c_{M,X}^\ell
 &= F^{X,{}^* X\otimes M}_{(2)}\,
       F(\coev^l_X\otimes\id_M)\,\Lambda_M,\\
 c_{M,X}^r
 &= F^{M\otimes X^*,X}_{(2)}\,
       F(\id_M\otimes \coev^r_X)\,\Lambda_M ,
\end{align*}
where $F_{(2)}$ denotes the comonoidal structure of the free functor. We call them the \emph{left} and \emph{right copairings} of $\Lambda_M$ at $X$. A \emph{cointegral} is a map $\Lambda\colon\unit\to T(\unit)$ with $m_\unit T(\Lambda)=\Lambda T_{(0)}$, equivalently a $T$-module map $\unit\to F(\unit)$ \cite[\S6.3, Eq.~(47)]{BV07}. For a cointegral, that is, for $M=\unit$, we write $c_X^\ell$ for the left copairing.

A copairing $\unit\to A\otimes B$ is \emph{perfect} if some evaluation $B\otimes A\to\unit$ gives both triangle identities. For module maps, we ask for perfectness in $\CC$, that is, after applying $U$. One of the two identities already gives sections of fusion operators. For an object $Y\in\CC$, a $T$-module $B$ and a module map $c\colon\unit\to F(Y)\otimes B$, the identity on $T(Y)$ reads
\begin{equation}\label{eq:OneTriangle}
 (\id_{T(Y)}\otimes e)(Uc\otimes\id_{T(Y)})=\id_{T(Y)}
\end{equation}
for a morphism $e\colon UB\otimes T(Y)\to\unit$ of $\CC$. The left copairing $c^\ell_{M,Y}$ is a module map of this kind, with $B=F({}^*Y\otimes M)$.

\begin{lemma}\label{lem:FusionSection}
Let $T$ be a bimonad on a monoidal category $\CC$, let $Y\in\CC$ and let $B$ be a $T$-module. If a module map $c\colon\unit_{\CC^T}\to F(Y)\otimes B$ satisfies~\eqref{eq:OneTriangle} for some morphism $e$, then the left fusion operator $H^\ell_{X,Y}$ has a section in $\CC$ for every $X\in\CC$.
\end{lemma}

\begin{proof}
Put $V=T(Y)$ and $Z=F(X\otimes V)$, and let $h=h^\ell_{X,F(Y)}\colon Z\to F(X)\otimes F(Y)$ be the left Hopf operator, so that $U(h)=H^\ell_{X,Y}$. The adjunct of $h$ is $u_X\otimes\id_V$. Let $t\colon F(X)\to Z\otimes B$ be the module map with adjunct $(u_{X\otimes V}\otimes\id_{UB})(\id_X\otimes Uc)$. Then $(h\otimes\id_B)t=\id_{F(X)}\otimes c$, because both sides have the adjunct $u_X\otimes Uc$. By~\eqref{eq:OneTriangle}, $(\id_{UZ}\otimes e)(U(t)\otimes\id_V)$ is a section of $H^\ell_{X,Y}$.
\end{proof}

Each dual of a module makes the corresponding Hopf operator invertible, whether or not $T$ is a Hopf monad.

\begin{lemma}\label{lem:DualHopfOperator}
Let $T$ be a bimonad on a rigid monoidal category $\CC$ and let $A$ be a $T$-module. If $A$ has a right dual in $\CC^T$, then $h^r_{A,Y}$ is invertible for every $Y\in\CC$. If $A$ has a left dual in $\CC^T$, then $h^\ell_{Y,A}$ is invertible for every $Y\in\CC$.
\end{lemma}

\begin{proof}
Let $A$ have a right dual. By the definition~\eqref{eq:HopfOp}, composition with $h^r_{A,Y}$ is the composite of the bijections
\begin{align*}
 \Hom_{\CC^T}(A\otimes F(Y),N)&\cong\Hom_{\CC^T}(F(Y),A^*\otimes N)\cong\Hom_\CC(Y,UA^*\otimes UN)\\
 &\cong\Hom_\CC(UA\otimes Y,UN)\cong\Hom_{\CC^T}(F(UA\otimes Y),N)
\end{align*}
for $N\in\CC^T$, so $h^r_{A,Y}$ is invertible by the Yoneda lemma. The second statement is the first one for $\CC^{\mathrm{rev}}$. Both are cases of~\cite[Cor.~3.19]{FLP26proj} for the opposite categories.
\end{proof}

We can now state the main result over a rigid base. We call a module map $\Lambda_M\colon\unit_{\CC^T}\to F(M)$ \emph{nondegenerate} if its left copairings $U(c^\ell_{M,X})$ are perfect at every $X\in\CC$. Such a map produces a left antipode.

\begin{theorem}\label{thm:RigidBase}
Let $T$ be a bimonad on a rigid monoidal category $\CC$ with free--forgetful adjunction $F\dashv U$. There is a nondegenerate module map $\Lambda_M\colon\unit_{\CC^T}\to F(M)$ for some $M\in\CC$ if and only if $T$ is a left Hopf monad and $F$ has a left adjoint.
\end{theorem}

Here $\CC$ need not be linear. In the remaining proofs of this subsection an object also stands for its identity morphism and we omit $U$. We write $\mathcal B=\CC^T$, $\Lambda=\Lambda_M$, $\ev_X=\ev^l_X$, $\coev_X=\coev^l_X$, $QX={}^*X\otimes M$ and $Qf={}^*f\otimes M$, so that
\[
 c_X:=c^\ell_{M,X}=T^{X,QX}_{(2)}\,T(\coev_X\otimes M)\,\Lambda\colon\unit\to F(X)\otimes F(QX).
\]
The underlying object of a $T$-module $N$ is denoted by $n$.

\begin{proof}
\emph{Step 1: the existence of a nondegenerate module map.} Let $T$ be a left Hopf monad and let $E$ be a left adjoint of $F$. Put $M=E(\unit)$ and let $\Lambda\colon\unit\to F(M)$ be the unit of the adjunction at the unit module. Then $f\mapsto F(f)\Lambda$ is a bijection $\Hom_\CC(M,W)\to\Hom_{\mathcal B}(\unit,F(W))$ for every $W\in\CC$. For $X\in\CC$ and $N\in\mathcal B$, the Hopf operator $h^\ell_{X,N}$ is invertible by Lemma~\ref{lem:HopfFusion}, and we obtain bijections
\begin{align*}
 \Hom_{\mathcal B}(F(QX),N)&\cong\Hom_\CC({}^*X\otimes M,n)\cong\Hom_\CC(M,X\otimes n)\\
 &\cong\Hom_{\mathcal B}(\unit,F(X\otimes n))\cong\Hom_{\mathcal B}(\unit,F(X)\otimes N),
\end{align*}
natural in $N$. By naturality of $T_{(2)}$, their composite sends $k$ to $(F(X)\otimes k)c_X$. The module $F(X)$ has a left dual ${}^*F(X)$ in $\mathcal B$ by Lemma~\ref{lem:EMRigid}, and $k\mapsto(F(X)\otimes k)\coev_{F(X)}$ is a bijection from $\Hom_{\mathcal B}({}^*F(X),N)$ to the same set. By the Yoneda lemma, $c_X=(F(X)\otimes\theta)\coev_{F(X)}$ for an isomorphism $\theta\colon{}^*F(X)\to F(QX)$. So $c_X$ is perfect in $\mathcal B$, and $U(c_X)$ is perfect in $\CC$.

In the remaining steps, $\Lambda$ is a nondegenerate module map. We show in Step~4 that $T$ is a left Hopf monad, and in Step~5 that $F$ has a left adjoint. By hypothesis, $T(QX)$ is a left dual of $T(X)$ in $\CC$ with coevaluation $c_X$, and we use this left dual of $T(X)$. The choice of the other left duals does not matter, because another choice composes $c_X$ with an isomorphism. By a triangle identity, a morphism $s\colon{}^*A\otimes V\to V'$ is determined by $(A\otimes s)(\coev_A\otimes V)$, and we refer to this as cancelling $\coev_A$. In particular, the transpose of $f\colon A\to B$ is the unique morphism ${}^*f\colon{}^*B\to{}^*A$ with
\begin{equation}\label{eq:TransposeCoev}
 (f\otimes{}^*A)\coev_A=(B\otimes{}^*f)\coev_B ,
\end{equation}
and ${}^*f$ determines $f$. For $f\colon X\to Y$, naturality of $T_{(2)}$ and~\eqref{eq:TransposeCoev} give $(T(f)\otimes T(QX))c_X=(T(Y)\otimes T(Qf))c_Y$, that is, ${}^*T(f)=T(Qf)$.

\emph{Step 2: the transposes of the unit of $T$.} Let $\ell_X={}^*(u_X)\colon T(QX)\to{}^*X$, so that $(T(X)\otimes\ell_X)c_X=(u_X\otimes{}^*X)\coev_X$. Transposing $T(f)u_X=u_Yf$ for $f\colon X\to Y$, we obtain
\begin{equation}\label{eq:UnitTransposeNat}
 \ell_X\,T(Qf)={}^*f\,\ell_Y .
\end{equation}
Since $c_\unit=T^{\unit,M}_{(2)}\Lambda$, we have $(T(\unit)\otimes\ell_\unit)\,T^{\unit,M}_{(2)}\Lambda=u_\unit$, and composition with $T_{(0)}$ gives, by~\eqref{eq:bimon4}, $\ell_\unit\Lambda=\id_\unit$. Now let $N$ be a $T$-module with action $r$ and underlying object $n={}^*X$. By coassociativity and naturality of $T_{(2)}$ and by~\eqref{eq:bimon3},
\[
 \bigl(T(X)\otimes(T(n)\otimes\ell_\unit)T^{n,M}_{(2)}\bigr)c_X
 =T^{X,n}_{(2)}T(\coev_X)\,(T(\unit)\otimes\ell_\unit)c_\unit
 =(u_X\otimes u_n)\coev_X
 =(T(X)\otimes u_n\ell_X)c_X .
\]
We cancel $c_X$ and compose with $r$. Since $ru_n=\id_n$, this gives
\begin{equation}\label{eq:UnitTransposeHopf}
 (n\otimes\ell_\unit)\,h^r_{N,M}=\ell_X\qquad\text{if }n={}^*X .
\end{equation}

\emph{Step 3: a reconstruction formula.} Let $\varphi\colon V\to T(Z)$ be a morphism of $\CC$ and let $g=m_ZT(\varphi)\colon F(V)\to F(Z)$ be the module map that extends it. We claim that
\begin{equation}\label{eq:Reconstruction}
 \ell_V\,m_{QV}\,T\bigl({}^*g\,u_{QZ}\bigr)={}^*\varphi ,
\end{equation}
so that ${}^*g\,u_{QZ}$ determines $\varphi$. Since the left dual of $T(Z)$ is $T(QZ)$, we have $Q(T(Z))=T(QZ)\otimes M$ and $c_{T(Z)}=T_{(2)}T(c_Z\otimes M)\Lambda$. Put $h=h^r_{F(QZ),M}\colon F(T(QZ)\otimes M)\to F(QZ)\otimes F(M)$. By~\eqref{eq:TransposeCoev} for $m_Z$, coassociativity and naturality of $T_{(2)}$, the $T$-linearity of $c_Z$ and a counit law,
\begin{align*}
 \bigl(T(Z)\otimes h\,{}^*(m_Z)\bigr)c_Z
 &=(m_Z\otimes h)\,c_{T(Z)}
 =\bigl((m_Z\otimes m_{QZ})\,T_{(2)}\,T(c_Z)\otimes T(M)\bigr)T^{\unit,M}_{(2)}\Lambda\\
 &=(c_ZT_{(0)}\otimes T(M))\,T^{\unit,M}_{(2)}\Lambda
 =c_Z\otimes\Lambda ,
\end{align*}
and cancelling $c_Z$ gives $h\,{}^*(m_Z)=T(QZ)\otimes\Lambda$. Let $j\colon F(QZ)\to F(Q(T(Z)))$ be the module map with $j\,u_{QZ}={}^*(m_Z)\,u_{QZ}$. The module maps $hj$ and $F(QZ)\otimes\Lambda$ agree after composition with $u_{QZ}$, so they are equal. By~\eqref{eq:UnitTransposeHopf} for $X=T(Z)$ and $N=F(QZ)$, it follows that $\ell_{T(Z)}\,j=(T(QZ)\otimes\ell_\unit)hj=T(QZ)\otimes\ell_\unit\Lambda=\id$. Since ${}^*g=T(Q\varphi)\,{}^*(m_Z)$, naturality of $m$ gives $m_{QV}T({}^*g\,u_{QZ})=T(Q\varphi)\,j$, and by~\eqref{eq:UnitTransposeNat} we conclude that $\ell_V\,T(Q\varphi)\,j={}^*\varphi\,\ell_{T(Z)}\,j={}^*\varphi$.

\emph{Step 4: the left fusion operators are invertible.} Let $X,Y\in\CC$, put $Z=X\otimes T(Y)$, and let $H=h^\ell_{X,F(Y)}\colon F(Z)\to F(X)\otimes F(Y)$, whose underlying morphism is $H^\ell_{X,Y}$. Since $c_Y$ satisfies~\eqref{eq:OneTriangle}, Lemma~\ref{lem:FusionSection} gives a morphism $G$ of $\CC$ with $HG=\id$. It remains to show that $H$ is monic in $\CC$, because then $HGH=H$ gives $GH=\id$.

The left dual of $Z$ is $T(QY)\otimes{}^*X$, with $\coev_Z=(X\otimes c_Y\otimes{}^*X)\coev_X$, so $QZ=T(QY)\otimes QX$. We claim that
\begin{equation}\label{eq:FusionTranspose}
 {}^*H\,(T(QY)\otimes u_{QX})=u_{QZ} .
\end{equation}
By coassociativity and naturality of $T_{(2)}$, $(H\otimes T(QZ))c_Z=(T(X)\otimes d)c_X$ for
\[
 d=(m_Y\otimes T(QZ))\,T^{T(Y),QZ}_{(2)}\,T(c_Y\otimes QX)\colon T(QX)\to T(Y)\otimes T(QZ).
\]
By~\eqref{eq:TransposeCoev} for $H$, the left side is also $\bigl(T(X)\otimes(T(Y)\otimes{}^*H)(c_Y\otimes T(QX))\bigr)c_X$. We cancel $c_X$ and compose with $u_{QX}$. By~\eqref{eq:bimon3} and the unit law of $m$, $d\,u_{QX}=(T(Y)\otimes u_{QZ})(c_Y\otimes QX)$, and cancelling $c_Y$ gives~\eqref{eq:FusionTranspose}.

Now let $\varphi,\varphi'\colon V\to T(Z)$ satisfy $H\varphi=H\varphi'$, and let $g,g'\colon F(V)\to F(Z)$ be the module maps that extend them. As $H$ is $T$-linear, $Hg=Hg'$. By~\eqref{eq:FusionTranspose},
\[
 {}^*g\,u_{QZ}={}^*(Hg)(T(QY)\otimes u_{QX})={}^*g'\,u_{QZ},
\]
and~\eqref{eq:Reconstruction} gives $\varphi=\varphi'$. So $H$ is monic, $H^\ell_{X,Y}$ is invertible, and $T$ is a left Hopf monad by Lemma~\ref{lem:HopfFusion}. By Lemma~\ref{lem:EMRigid}, every $T$-module $N$ has a left dual ${}^*N$ in $\mathcal B$, with the evaluation and the coevaluation of $\CC$.

\emph{Step 5: the left duals and the adjunction.} The morphism $(\ev_{T(X)}\otimes F(QX))({}^*F(X)\otimes c_X)\colon{}^*F(X)\to F(QX)$ is $T$-linear, and it is invertible because it compares two left duals of $T(X)$ in $\CC$. So $F(QX)$ is a left dual of $F(X)$ in $\mathcal B$ with coevaluation $c_X$. Hence, for every $W\in\CC$, there are bijections
\begin{equation}\label{eq:UnivCopairing}
 \Hom_\CC(M,W)\cong\Hom_\CC(QW,\unit)\cong\Hom_{\mathcal B}(F(QW),\unit)\cong\Hom_{\mathcal B}(\unit,F(W)).
\end{equation}
They send $f$ to $x=\ev_W({}^*W\otimes f)$, then to $T_{(0)}T(x)$, and then to
\[
 (T(W)\otimes T_{(0)}T(x))c_W=T\bigl((W\otimes x)(\coev_W\otimes M)\bigr)\Lambda=T(f)\Lambda,
\]
so the composite is $f\mapsto F(f)\Lambda$. For $N\in\mathcal B$ and $Z\in\CC$, duality in $\CC$, \eqref{eq:UnivCopairing}, the isomorphism $h^\ell_{Z,{}^*N}$ and duality in $\mathcal B$ give bijections
\begin{align*}
 \Hom_\CC(M\otimes n,Z)&\cong\Hom_\CC(M,Z\otimes{}^*n)\cong\Hom_{\mathcal B}(\unit,F(Z\otimes{}^*n))\\
 &\cong\Hom_{\mathcal B}(\unit,F(Z)\otimes{}^*N)\cong\Hom_{\mathcal B}(N,F(Z)),
\end{align*}
natural in $N$ and $Z$. So $M\otimes U(-)$ is left adjoint to $F$, and its unit at the unit module is $\Lambda$.
\end{proof}

The proof also describes the left adjoint of $F$ and the left duals of the free modules, and it follows that $M\otimes M^*\cong\unit$.

\begin{corollary}\label{cor:PerfectData}
Let $T$ be a bimonad on a rigid monoidal category $\CC$, and let $\Lambda_M\colon\unit_{\CC^T}\to F(M)$ be a nondegenerate module map. Then the following hold.
\begin{enumerate}
\item[\textup{(i)}] The functor $M\otimes U(-)$ is left adjoint to $F$, with unit $\Lambda_M$ at $\unit_{\CC^T}$.
\item[\textup{(ii)}] For every $X\in\CC$, the module $F({}^*X\otimes M)$ is a left dual of $F(X)$ in $\CC^T$, with coevaluation~$c^\ell_{M,X}$.
\item[\textup{(iii)}] The morphisms $\ev^r_M\colon M\otimes M^*\to\unit$ and $\coev^l_M\colon\unit\to M\otimes{}^*M$ are isomorphisms.
\end{enumerate}
\end{corollary}

\begin{proof}
\emph{Parts~\textup{(i)} and~\textup{(ii)}.} These are proved in Step~5 of the proof of Theorem~\ref{thm:RigidBase}.

\emph{Part~\textup{(iii)}.} Let $Z\in\CC$ and put $X=Z^*$, so that ${}^*X=Z$ and $QX=Z\otimes M$. By~(ii), $y\mapsto(y\otimes F(QX))c_X$ is a bijection from $\Hom_{\mathcal B}(F(X),\unit)$ to $\Hom_{\mathcal B}(\unit,F(Z\otimes M))$. For $x\colon X\to\unit$ and $z=(x\otimes Z)\coev_X\colon\unit\to Z$, it sends $T_{(0)}T(x)$ to $F(z\otimes M)\Lambda$, by naturality of $T_{(2)}$ and a counit law. Since $x\mapsto T_{(0)}T(x)$ and $x\mapsto z$ are bijective, so is $z\mapsto F(z\otimes M)\Lambda$. By~\eqref{eq:UnivCopairing} for $W=Z\otimes M$, the map $z\mapsto z\otimes M$ from $\Hom_\CC(\unit,Z)$ to $\Hom_\CC(M,Z\otimes M)$ is bijective. The duality bijection $\Hom_\CC(M,Z\otimes M)\cong\Hom_\CC(M\otimes M^*,Z)$ sends $z\otimes M$ to $z\,\ev^r_M$. So composition with $\ev^r_M$ is a bijection $\Hom_\CC(\unit,Z)\to\Hom_\CC(M\otimes M^*,Z)$ for every $Z$, and $\ev^r_M$ is an isomorphism by the Yoneda lemma. The left transpose of $\ev^r_M$ is $\coev^l_M$, by~\eqref{eq:TransposeCoev} and a triangle identity, so $\coev^l_M$ is an isomorphism too.
\end{proof}

The next three results use the morphisms that $T$ sends to isomorphisms. We say that $T$ \emph{inverts} a morphism $w$ of $\CC$ if $T(w)$ is an isomorphism.

\begin{lemma}\label{lem:InvertedMorphisms}
Let $T$ be a bimonad on a rigid monoidal category $\CC$ and let $w\colon A\to B$ be a morphism of $\CC$.
\begin{enumerate}
\item[\textup{(i)}] $T$ inverts $w$ if and only if composition with $w$ is a bijection from $\Hom_\CC(B,UN)$ to $\Hom_\CC(A,UN)$ for every $T$-module $N$.
\item[\textup{(ii)}] Suppose that $T$ inverts $w$. If $T$ is a left Hopf monad, then $T$ inverts $w^{**}$. If $T$ is a Hopf monad, then $T$ also inverts ${}^{**}w$.
\end{enumerate}
\end{lemma}

\begin{proof}
\emph{Part~\textup{(i)}.} This follows from the free adjunction and the Yoneda lemma.

\emph{Part~\textup{(ii)}.} Let $T$ be a left Hopf monad and let $N$ be a $T$-module with underlying object $n$. Since ${}^{**}(-)$ is an equivalence with quasi-inverse $(-)^{**}$, composition with $w^{**}$ is bijective on morphisms into $n$ if and only if composition with $w$ is bijective on morphisms into ${}^{**}n$, which underlies the module ${}^{**}N$. So $T$ inverts $w^{**}$ by~(i). If $T$ is a Hopf monad, the same argument with the module $N^{**}$ shows that $T$ inverts ${}^{**}w$.
\end{proof}

By Theorem~\ref{thm:RigidBase}, a nondegenerate module map gives a left antipode. The next result says when there is also a right one.

\begin{proposition}\label{prop:HopfCriteria}
Let $T$ be a bimonad on a rigid monoidal category $\CC$, and let $\Lambda_M\colon\unit_{\CC^T}\to F(M)$ be a nondegenerate module map. The following conditions are equivalent.
\begin{enumerate}
\item The bimonad $T$ is a Hopf monad.
\item The object $M$ is invertible.
\item $M\cong{}^{**}M$.
\item Whenever $T$ inverts a morphism $w$ of $\CC$, it also inverts ${}^{**}w$.
\end{enumerate}
If they hold, then the right copairings of $\Lambda_M$ are also perfect at every object of $\CC$.
\end{proposition}

\begin{proof}
Suppose that $M$ is invertible. Then ${}^*M\cong M^{-1}\cong M^*$, so ${}^{**}M\cong{}^*(M^*)\cong M$. For $Y\in\CC$ put $X=(Y\otimes{}^*M)^*$. Then $QX\cong Y\otimes{}^*M\otimes M\cong Y$, so $F(Y)$ is a left dual of $F(X)$ by Corollary~\ref{cor:PerfectData}(ii), and $F(Y)$ has the right dual $F(X)$. By Lemma~\ref{lem:DualHopfOperator}, the operators $h^r_{F(Y),Y'}$, that is, the right fusion operators $H^r_{Y,Y'}$, are invertible, and $T$ is a Hopf monad by Lemma~\ref{lem:HopfFusion} and Theorem~\ref{thm:RigidBase}.

Suppose that $T$ is a Hopf monad. By Corollary~\ref{cor:PerfectData}(i), $F$ has the left adjoint $M\otimes U(-)$, with unit $\Lambda$ at the unit module. We apply Step~1 of the proof of Theorem~\ref{thm:RigidBase} to the category $\CC^{\mathrm{rev}}$, on which $T$ is a Hopf monad with the same functors $F$ and $U$, the same left adjoint of $F$ and the same map $\Lambda$. It shows that the right copairings of $\Lambda$ are perfect at every object. By Corollary~\ref{cor:PerfectData}(iii) for $\CC^{\mathrm{rev}}$, the evaluation $\ev^l_M\colon{}^*M\otimes M\to\unit$ is an isomorphism. As $\ev^r_M$ is an isomorphism too, $M$ is invertible.

For the other two conditions, write $e=\ev^l_M$ and $I={}^*M\otimes M$, so that $e\colon I\to\unit$. Since $\coev^l_M$ is invertible by Corollary~\ref{cor:PerfectData}(iii), the triangle identities show that the morphisms
\begin{equation}\label{eq:TriangleInv}
 M\otimes e\colon M\otimes I\to M,\qquad
 e\otimes{}^*M\colon I\otimes{}^*M\to{}^*M
\end{equation}
are invertible. Let $N$ be a $T$-module. By Theorem~\ref{thm:RigidBase}, $T$ is a left Hopf monad, so every $T$-module has a left dual in $\mathcal B$ by Lemma~\ref{lem:EMRigid}. The module $A={}^*N$ has the right dual $N$, so $h^r_{A,Y}$ is invertible for every $Y\in\CC$ by Lemma~\ref{lem:DualHopfOperator}. With the adjunction of Corollary~\ref{cor:PerfectData}(i) for $\unit$ and for ${}^*A={}^{**}N$, we obtain bijections, natural in $Y$,
\begin{align*}
 \Hom_\CC({}^{**}n\otimes M,Y)&\cong\Hom_\CC(M,{}^*n\otimes Y)\cong\Hom_{\mathcal B}(\unit,F({}^*n\otimes Y))\\
 &\cong\Hom_{\mathcal B}(\unit,A\otimes F(Y))\cong\Hom_{\mathcal B}({}^*A,F(Y))\cong\Hom_\CC(M\otimes{}^{**}n,Y).
\end{align*}
Hence ${}^{**}n\otimes M\cong M\otimes{}^{**}n$. Since ${}^{**}n\otimes M\otimes e$ is invertible by~\eqref{eq:TriangleInv}, so is $M\otimes{}^{**}n\otimes e$.

We claim that $M$ is invertible if $M\otimes n\otimes e$ is invertible for every $T$-module $N$. In that case there are bijections, natural in $Z\in\CC$,
\[
 \Hom_{\mathcal B}(N,F(Z))\cong\Hom_\CC(M\otimes n,Z)\cong\Hom_\CC(M\otimes n\otimes I,Z)\cong\Hom_\CC(M\otimes n\otimes{}^*M,Z\otimes{}^*M).
\]
For $X\in\CC$, they turn composition with $F(X\otimes e)$ into composition with $X\otimes e\otimes{}^*M$, which is invertible by~\eqref{eq:TriangleInv}. So $F(X\otimes e)$ is invertible by the Yoneda lemma. By the free adjunction~\eqref{eq:FreeAdj} for maps into the unit module, composition with $X\otimes e$ is a bijection $\Hom_\CC(X,\unit)\to\Hom_\CC(X\otimes I,\unit)$. By duality, composition with ${}^*e$ is then a bijection from $\Hom_\CC(X,\unit)$ to $\Hom_\CC(X,{}^*I)$ for every $X$. So ${}^*e$ is invertible, and so is $e$. As $\ev^r_M$ is an isomorphism too, $M$ is invertible.

If $M\cong{}^{**}M$, then ${}^{**}(n\otimes M)\cong{}^{**}n\otimes M\cong M\otimes{}^{**}n\cong{}^{**}(M\otimes n)$, so $n\otimes M\cong M\otimes n$, because ${}^{**}(-)$ is an equivalence. Hence $M\otimes n\otimes e$ is invertible, because $n\otimes M\otimes e$ is, and $M$ is invertible by the claim.

It remains to treat~(d). It holds for a Hopf monad by Lemma~\ref{lem:InvertedMorphisms}(ii). Conversely, suppose that $T$ inverts ${}^{**}w$ whenever it inverts $w$. For $Y\in\CC$ put $g_Y={}^*M\otimes Y\otimes e^*\colon{}^*M\otimes Y\to{}^*M\otimes Y\otimes I^*$. For $V\in\CC$, duality turns composition with $M\otimes V\otimes e$, as a map $\Hom_\CC(Y,M\otimes V\otimes I)\to\Hom_\CC(Y,M\otimes V)$, into composition with $g_Y$, as a map $\Hom_\CC({}^*M\otimes Y\otimes I^*,V)\to\Hom_\CC({}^*M\otimes Y,V)$. For $V={}^{**}n$ these maps are bijective. Hence composition with $g_Y^{**}$ is bijective on morphisms into $n$ for every $N$, and $T$ inverts $g_Y^{**}$ by Lemma~\ref{lem:InvertedMorphisms}(i). By hypothesis, $T$ inverts $g_Y={}^{**}(g_Y^{**})$. So the maps are also bijective for $V=n$, for every $Y$, and $M\otimes n\otimes e$ is invertible. By the claim, $M$ is invertible.
\end{proof}

By Theorem~\ref{thm:RigidBase}, a left Hopf monad whose free functor has a left adjoint has a nondegenerate module map. So it is a Hopf monad as soon as one of the conditions of the proposition holds, and this happens in the following cases.

\begin{theorem}\label{thm:LeftHopfToHopf}
Let $T$ be a left Hopf monad on a rigid monoidal category $\CC$, and suppose that its free functor has a left adjoint. Then $T$ is a Hopf monad in each of the following cases.
\begin{enumerate}
\item[\textup{(i)}] The category $\CC$ has equalizers (for instance, when $\CC$ is abelian).
\item[\textup{(ii)}] The monad $T$ is conservative.
\item[\textup{(iii)}] For some $k\ge1$, the $k$-th iterate of the functor ${}^{**}(-)$ is isomorphic to the identity functor of $\CC$ (for instance, when $\CC$ is braided or pivotal).
\end{enumerate}
\end{theorem}

In~(i) we assume neither finite length nor exactness of $T$.

\begin{proof}
By Theorem~\ref{thm:RigidBase}, there is a nondegenerate module map $\Lambda\colon\unit\to F(M)$, and it suffices to verify condition~(d) of Proposition~\ref{prop:HopfCriteria}.

\emph{Part~\textup{(ii)}.} If $T$ is conservative, then it inverts only isomorphisms, and~(d) holds.

\emph{Part~\textup{(iii)}.} Suppose that the $k$-th iterate of ${}^{**}(-)$ is isomorphic to the identity functor, where $k\ge1$. Then ${}^{**}(-)$ is isomorphic to the $(k-1)$-st iterate of its quasi-inverse $(-)^{**}$. If $T$ inverts $w$, then it inverts the morphisms obtained from $w$ by iterating $(-)^{**}$, by Lemma~\ref{lem:InvertedMorphisms}(ii), so it inverts ${}^{**}w$. If $\CC$ is braided, then the braiding makes ${}^*X$ a right dual of $X$, so ${}^{**}X\cong{}^*(X^*)\cong X$ naturally in $X$. A pivotal structure is a monoidal isomorphism between the identity functor and ${}^{**}(-)$.

\emph{Part~\textup{(i)}.} Suppose that $\CC$ has equalizers. Since ${}^*(-)$ is an anti-equivalence, $\CC$ also has coequalizers. By duality, tensoring with an object on either side has a left and a right adjoint, so it preserves equalizers and coequalizers. The functor $F$ preserves equalizers, because it has a left adjoint. We use that a monic coequalizer is an isomorphism, and so is an epic equalizer.

\emph{Step 1: every equalizer $i\colon I\to\unit$ has a retraction.} The transpose $p={}^*i\colon\unit\to{}^*I$ is a coequalizer. By the definition of the transpose, $\ev_I(p\otimes I)=i$ and $(i\otimes{}^*I)\coev_I=p$, so $p\otimes I$ is monic and $i\otimes{}^*I$ is epic. As $i\otimes{}^*I$ is an equalizer, it is an isomorphism. Hence $pi=({}^*I\otimes i)(p\otimes I)$ is monic, and $pi=(i\otimes{}^*I)(I\otimes p)$ is a coequalizer. So $pi\colon I\to{}^*I$ is an isomorphism, and $(pi)^{-1}p$ is a retraction of $i$.

\emph{Step 2: local objects.} We call an object $D$ of $\CC$ \emph{local} if composition with $w$ is a bijection $\Hom_\CC(B,D)\to\Hom_\CC(A,D)$ for every morphism $w\colon A\to B$ that $T$ inverts. The underlying objects of the $T$-modules are local by Lemma~\ref{lem:InvertedMorphisms}(i), and an equalizer of two morphisms between local objects is local. For $X\in\CC$ let $j_X\colon L(X)\to T(X)$ be the equalizer of $T(u_X)$ and $u_{T(X)}$. The object $L(X)$ is local, and $u_X=j_Xv_X$ for a unique morphism $v_X\colon X\to L(X)$, by naturality of $u$. The equalities
\[
 m_X\,T(u_X)=\id,\qquad m_{T(X)}\,T(u_{T(X)})=\id,\qquad m_{T(X)}\,T(T(u_X))=T(u_X)\,m_X
\]
show that $F(u_X)$ is an equalizer of $F(T(u_X))$ and $F(u_{T(X)})$. So is $F(j_X)$, and therefore $F(v_X)$ is an isomorphism. Since $T$ inverts $v_X$, every morphism from $X$ to a local object factors uniquely through $v_X$, and $v_X$ is an isomorphism if $X$ is local. So $L$ is an idempotent monad on $\CC$ with unit $v$, and its modules are the local objects. We write $\mathcal L$ for the full subcategory of the local objects. If $T$ inverts $w\colon A\to B$, then $L(w)$ is an isomorphism by the Yoneda lemma in $\mathcal L$. Conversely, if $L(w)$ is an isomorphism, then so is $T(w)$, because $L(w)v_A=v_Bw$ and $T$ inverts $v_A$ and $v_B$. Thus $L$ and $T$ invert the same morphisms.

\emph{Step 3: $L$ is a left Hopf monad.} Let $T$ invert $w\colon A\to B$. For a $T$-module $N$, the Hopf operator $h^\ell_{A,N}\colon F(A\otimes n)\to F(A)\otimes N$ is invertible and natural in $A$, so $T$ inverts $w\otimes n$. Let $D$ be a local object. Then $v_D$ is an isomorphism, so $u_D$ is an equalizer of two morphisms $T(D)\to T^2(D)$. As $T$ inverts $w\otimes T(D)$ and $w\otimes T^2(D)$, and as $F(A\otimes-)$ and $F(B\otimes-)$ preserve equalizers, $T$ inverts $w\otimes D$. The unit of $\CC$ is local and $\Hom_\CC(-,{}^*D)\cong\Hom_\CC(-\otimes D,\unit)$, so ${}^*D$ is local. If $D'$ is another local object and $N$ is a $T$-module, then $D'\otimes n$ is an equalizer of two morphisms from $T(D')\otimes n$ to $T^2(D')\otimes n$. These objects underlie $T$-modules, so $D'\otimes n$ is local. Hence $D'\otimes D$ is local, as an equalizer of two morphisms from $D'\otimes T(D)$ to $D'\otimes T^2(D)$. Thus $\mathcal L$ is a full monoidal subcategory of $\CC$ that is closed under left duals. By~\cite[Thm.~2.3]{BV07}, $L$ is a bimonad, and by Lemma~\ref{lem:EMRigid} it is a left Hopf monad.

\emph{Step 4: the free functor of $L$ has a left adjoint.} This functor is $L$, as a functor from $\CC$ to $\mathcal L$. Let $D\in\mathcal L$. Since $F$ and $U$ have left adjoints, so does $T=UF$, so the functors $\Hom_\CC(D,T(-))$ and $\Hom_\CC(D,T^2(-))$ are representable. The functor $\Hom_\CC(D,L(-))$ is the equalizer of the two natural transformations between them given by $T(u)$ and $u_T$. By the Yoneda lemma, these are composition with two morphisms of $\CC$, and the coequalizer of these morphisms represents $\Hom_\CC(D,L(-))$. This proves the claim. By Theorem~\ref{thm:RigidBase} and Corollary~\ref{cor:PerfectData} for $L$, there is an object $V\in\CC$ such that $V\otimes(-)\colon\mathcal L\to\CC$ is left adjoint to $L$ and $b=\coev_V\colon\unit\to V\otimes{}^*V$ is an isomorphism. The bijections $\Hom_\CC(\unit,D)\cong\Hom_\CC(\unit,L(D))\cong\Hom_\CC(V,D)$ are natural in $D\in\mathcal L$, so they are composition with a morphism $\theta\colon V\to\unit$, by the Yoneda lemma. Since the $T$-modules are local, $T$ inverts $\theta$.

\emph{Step 5: $\theta$ is epic.} Let $f,g\colon\unit\to Z$ satisfy $f\theta=g\theta$. Let $i\colon I\to\unit$ be the equalizer of $f$ and $g$, and let $r$ be a retraction of $i$ as in Step~1. Since $\theta$ factors through $i$, we have $ir\theta=\theta$. As the unit is local and $T$ inverts $\theta$, it follows that $ir=\id_\unit$, and $f=fir=gir=g$.

\emph{Step 6: $V\cong{}^{**}V$.} By~\eqref{eq:TransposeCoev} for $\theta$ and for ${}^*\theta$, we have ${}^*\theta=(\theta\otimes{}^*V)b$ and ${}^*\theta=({}^*V\otimes{}^{**}\theta)\coev_{{}^*V}$. Since $\theta$ is epic, ${}^*\theta$ is monic, and the first equality shows that ${}^*\theta$ is also epic. So $\theta$ and ${}^{**}\theta$ are monic. Put $\alpha=(b^{-1}\otimes{}^{**}V)(V\otimes\coev_{{}^*V})\colon V\to{}^{**}V$. The second equality gives ${}^{**}\theta\,\alpha=b^{-1}(V\otimes{}^*\theta)$, and the first one gives
\[
 {}^*\theta\,{}^{**}\theta\,\alpha=(\theta\otimes{}^*V)\,b\,b^{-1}(V\otimes{}^*\theta)=\theta\otimes{}^*\theta={}^*\theta\,\theta .
\]
Hence ${}^{**}\theta\,\alpha=\theta$. By Lemma~\ref{lem:InvertedMorphisms}(ii), $T$ inverts $\theta^{**}$, so $L(\theta^{**})$ is an isomorphism, and composition with $\theta^{**}$ is bijective on morphisms from $V$, by the adjunction $V\otimes(-)\dashv L$ at the unit. Since $\Hom_\CC({}^{**}V,-)\cong\Hom_\CC(V,(-)^{**})$, there is a morphism $k\colon{}^{**}V\to V$ with $\theta k={}^{**}\theta$. Then $\theta k\alpha=\theta$ and ${}^{**}\theta\,\alpha k={}^{**}\theta$, so $k$ is inverse to $\alpha$.

\emph{Step 7: conclusion.} By Step~6, condition~(c) of Proposition~\ref{prop:HopfCriteria} holds for $L$ and $V$, so~(d) holds for $L$, that is, $L$ inverts ${}^{**}w$ whenever it inverts $w$. By Step~2, $T$ has the same property, that is,~(d) holds.
\end{proof}

Parts of the preceding results are known when more is assumed. In the symmetric setting of tensor triangulated categories, and under Grothendieck--Neeman duality, the relative dualizing object $\omega$ satisfies $\unit\cong\operatorname{hom}(\omega,\omega)$, and it is invertible if it is rigid~\cite[(3.18) and Prop.~4.1]{BDS16}. The isomorphism $\ev^r_M$ is the analogue of the first statement, but the proof of the second one uses the symmetry of the tensor product. The left adjoint of $F$ in Corollary~\ref{cor:PerfectData}(i) has the form found in~\cite[Eqs.~(4.5) and~(4.6)]{Shi17b}, and~\cite[Thm.~4.1]{Bal17} gives, under further hypotheses, the companion right adjoint of $U$, up to the side of $M$. There the rigidity of both categories or the left Hopf property is assumed, whereas here the left antipode is a conclusion. For a locally finite abelian category with simple unit, a tensor product that is $\kk$-linear and exact in each variable, and a nonzero projective or injective object, left rigidity implies rigidity~\cite[Thm.~5.2]{SS23}; Theorem~\ref{thm:LeftHopfToHopf}(i) requires neither finiteness nor such an object. In a braided monoidal category with equalizers, the antipode of a Hopf algebra $A$ is invertible if the underlying object of $A$ has a dual~\cite[Thm.~4.1]{Tak99}. Over a rigid base, this is Theorem~\ref{thm:LeftHopfToHopf}(i) for $T=A\otimes(-)$, whose free functor has a left adjoint because $\CC$ has coequalizers.

A rigid monoidal category with equalizers need not be abelian. If $R$ is a Dedekind domain, then the kernel of a linear map between finitely generated projective $R$-modules is finitely generated and projective. So these modules form a rigid monoidal category with equalizers, and so do the representations on such modules of a Hopf algebra over $R$ with invertible antipode. The theorem of Larson and Sweedler was proved over a principal ideal domain.

The following theorem shows that the additional hypotheses of Theorem~\ref{thm:LeftHopfToHopf} cannot all be omitted.

\begin{theorem}\label{thm:Counterexample}
For every field $\kk$ there are a $\kk$-linear rigid monoidal category $\CC$ with finite direct sums, split idempotents, finite-dimensional morphism spaces and $\End_\CC(\unit)=\kk$, and an idempotent left Hopf monad $T$ on $\CC$, such that the free functor $F$ of $T$ has a left adjoint and $T$ is not a Hopf monad. In particular, for some $M\in\CC$, there is a nondegenerate module map $\unit_{\CC^T}\to F(M)$, although $T$ has no right antipode.
\end{theorem}

The second sentence follows from the first one by Theorem~\ref{thm:RigidBase}. We prove the first one in Appendix~\ref{sec:Counterexample}, where we construct $\CC$ from crossingless matchings in a strip. The proof uses only Section~\ref{sec:Prel}. By Theorem~\ref{thm:LeftHopfToHopf}, the category $\CC$ lacks some equalizer, $T$ is not conservative, and no positive iterate of ${}^{**}(-)$ on $\CC$ is isomorphic to the identity functor. By Corollary~\ref{cor:PerfectData}(iii) and Proposition~\ref{prop:HopfCriteria}, the object $M$ satisfies $M\otimes M^*\cong\unit$, but it is not invertible.

Over a braided base, a module map $\unit\to F(M)$ for a representable bimonad is nondegenerate as soon as its left copairing at the unit object is perfect.

\begin{corollary}\label{cor:BraidedBialgebra}
Let $A$ be a bialgebra in a braided rigid monoidal category $\CC$, let $M\in\CC$, and let $t\colon\unit\to A\otimes M$ be a morphism with $(m_A\otimes\id_M)(\id_A\otimes t)=t\,\varepsilon_A$. If the copairing $(\Delta_A\otimes\id_M)\,t\colon\unit\to A\otimes(A\otimes M)$ is perfect, then $M$ is invertible and $A$ is a Hopf algebra with invertible antipode.
\end{corollary}

\begin{proof}
For the bimonad $T=A\otimes(-)$ of Example~\ref{ex:RepBimonad}, the first hypothesis says that $t$ is a module map $\unit\to F(M)$, and $c^\ell_{M,\unit}=(\Delta_A\otimes\id_M)\,t$. Write $\sigma$ for the braiding of $\CC$. For $X\in\CC$, naturality of $\sigma$ and a hexagon axiom give
\[
 (\sigma_{A,X}\otimes\id_{{}^*X})(\id_A\otimes\coev^l_X)=(\id_X\otimes\sigma_{A,{}^*X}^{-1})(\coev^l_X\otimes\id_A),
\]
and hence
\[
 c^\ell_{M,X}=\bigl(\id_{A\otimes X}\otimes\sigma_{A,{}^*X}^{-1}\otimes\id_M\bigr)\bigl(\id_A\otimes\coev^l_X\otimes\id_{A\otimes M}\bigr)\,c^\ell_{M,\unit} .
\]
Since $\coev^l_X$ and $c^\ell_{M,\unit}$ are perfect, so is the composite of the last two morphisms, as a copairing of $A\otimes X$ and ${}^*X\otimes A\otimes M$. The first morphism is an isomorphism of the second factor, so $c^\ell_{M,X}$ is perfect. Hence $t$ is nondegenerate. Since $\CC$ is braided, Theorems~\ref{thm:RigidBase} and~\ref{thm:LeftHopfToHopf}(iii) show that $T$ is a Hopf monad, and $M$ is invertible by Proposition~\ref{prop:HopfCriteria}. In other words, $A$ is a Hopf algebra with invertible antipode~\cite[Ex.~3.10]{BV07}.
\end{proof}

For $M=\unit$ and finitely generated projective modules over a commutative ring, this is, in dual form, a known theorem~\cite[Thm.~2 and Prop.~4]{Par71}, whose proof uses that a surjective endomorphism of such a module is an isomorphism. For locally rigid semi-Hopf categories, that is, categories enriched in comonoids whose morphism objects have duals, a right non-singular left integral family gives a right antipode, and the Hopf property follows if there is also a left non-singular right integral family~\cite[Thm.~4.16(i)]{BFVV21}. For one object, the corollary shows that one perfect copairing is enough.

\subsection{Perfect copairings and exact adjoints}\label{sec:twistedcriterion}

In this subsection $T$ is a bimonad on a rigid monoidal category $\CC$ with equalizers. For a Hopf monad $T$ on any rigid monoidal category, the functor $U$ has the right adjoint $R(X)={}^*F(X^*)$ of Subsection~\ref{sec:relative}, and we call $U$ Frobenius if $F\cong R$. If the category $\CC$ is abelian, then its tensor product is exact in each variable, because tensoring with an object on either side has a left and a right adjoint by duality. In this case we first express the existence of a left adjoint of $F$ as an exactness condition.

\begin{lemma}\label{lem:ExactAdjoint}
Let $T$ be a Hopf monad on a rigid monoidal category $\CC$ whose underlying category is abelian. Then $\CC^T$ is abelian, and the free functor $F$ is exact if and only if it has a left adjoint.
\end{lemma}

\begin{proof}
The functor $T=UF$ has the right adjoint $UR$, so it is additive and right exact. Hence $U$ creates kernels and cokernels, $\CC^T$ is abelian, and $U$ is exact and faithful. In particular, $F$ is exact if and only if $T$ is. If $F$ has a left adjoint, then it has adjoints on both sides and is exact. Conversely, let $T$ be exact.

Suppose first that $T$ is conservative. Then $T$ is integral by Remark~\ref{rem:IntBimonadEx}. By~\eqref{eq:UnivIntBij}, $JU$ is left adjoint to $F$ for a quasi-inverse $J$ of the autoequivalence $K^r$.

In general, we split off the objects that $T$ kills. We call an object $X$ \emph{null} if $T(X)=0$, and \emph{supported} if it is a subquotient of $UN$ for some $T$-module $N$. Null objects are closed under subquotients, because $T$ is exact, and $X\otimes UN$ is null if $X$ is, because $F(X\otimes UN)\cong F(X)\otimes N$ by Lemma~\ref{lem:HopfFusion}. Supported objects are closed under subquotients, finite direct sums, tensor products and duals, because $U$ is strict monoidal and preserves duals.

A null and supported object $X$ is zero. Indeed, if $X$ is a subquotient of $UN$, then $X\otimes X^*$ is a subquotient of $X\otimes U(N^*)$, so it is null, and so is the image $i\colon I\to\unit$ of $\ev^r_X$. Since $i=T_{(0)}u_\unit i=T_{(0)}T(i)u_I$ and $T(I)=0$, we have $i=0$. So $\ev^r_X=0$, and $X=0$ by a triangle identity. Consequently, there are no nonzero morphisms between a null object and a supported one, in either direction, because the image of such a morphism is null and supported.

Every object $Z$ is the direct sum of a null object and a supported one. Let $Z_0$ be the kernel of $u_Z$. It is null, because $T(u_Z)$ is a split monomorphism, and $Z/Z_0$ is supported, because it is a subobject of $UF(Z)$. If $X$ is null and $Y=X^*/(X^*)_0$, then ${}^*Y$ is supported, and it is null as a subobject of ${}^*(X^*)\cong X$, so $Y=0$ and $X^*$ is null. In the same way, ${}^*X$ is null. Now put $Y=Z^*/(Z^*)_0$ and dualize. The subobject $Z_1={}^*Y$ of $Z$ is supported, and $Z/Z_1\cong{}^*((Z^*)_0)$ is null. Then $Z_0\cap Z_1$ is null and supported, and so is $Z/(Z_0+Z_1)$, as a quotient of $Z/Z_1$ and of $Z/Z_0$. Hence $Z=Z_0\oplus Z_1$.

Let $\CC_1$ be the full subcategory of the supported objects. It is a rigid monoidal category, it is abelian with exact inclusion into $\CC$, and it contains $U(\CC^T)$. So $T$ restricts to an exact Hopf monad on $\CC_1$ with the same module category $\CC^T$. This restriction is conservative: if $T(f)$ is invertible, then the kernel and the cokernel of $f$ are null and supported, hence zero. By the conservative case, the restriction of $F$ to $\CC_1$ has a left adjoint $E$. For $N\in\CC^T$ and $Z=Z_0\oplus Z_1$ as above, $F(Z_0)=0$ and there are no nonzero morphisms $E(N)\to Z_0$, so
\[
 \Hom_\CC(E(N),Z)\cong\Hom_\CC(E(N),Z_1)\cong\Hom_{\CC^T}(N,F(Z_1))\cong\Hom_{\CC^T}(N,F(Z)).
\]
These bijections are natural in $Z$, because every morphism preserves the two summands. So $E$, as a functor to $\CC$, is left adjoint to $F$.
\end{proof}

We now combine the results of Subsection~\ref{sec:criterion} for a base with equalizers. Here a nondegenerate module map recognizes Hopf monads, and not only left Hopf monads.

\begin{theorem}\label{thm:TwistedCointegral}
Let $T$ be a bimonad on a rigid monoidal category $\CC$ with equalizers. The following conditions are equivalent.
\begin{enumerate}
\item There is a nondegenerate module map $\Lambda_M\colon\unit_{\CC^T}\to F(M)$ for some $M\in\CC$.
\item The bimonad $T$ is a Hopf monad and the free functor $F$ has a left adjoint.
\end{enumerate}
If the category $\CC$ is abelian, then the condition on $F$ in~\textup{(b)} means that $F$ is exact.
\end{theorem}

\begin{proof}
The equivalence follows from Theorems~\ref{thm:RigidBase} and~\ref{thm:LeftHopfToHopf}(i). For an abelian base, Lemma~\ref{lem:ExactAdjoint} shows that the free functor of a Hopf monad has a left adjoint if and only if it is exact.
\end{proof}

By Theorem~\ref{thm:Counterexample}, the hypothesis that $\CC$ has equalizers cannot be omitted. If $T$ is a conservative Hopf monad and $F$ preserves equalizers, then $T$ is integral by Remark~\ref{rem:IntBimonadEx}, and~\eqref{eq:UnivIntBij} gives a left adjoint of $F$. The next result says that the object $M$ and the module map are essentially unique.

\begin{proposition}\label{prop:UniqueModuleMap}
Let $T$ be a bimonad on a rigid monoidal category $\CC$ with equalizers, and let $\Lambda\colon\unit_{\CC^T}\to F(M)$ be a nondegenerate module map. Then the following hold.
\begin{enumerate}
\item[\textup{(i)}] The object $M$ is invertible. Up to isomorphism, it is the only object with a natural isomorphism $R\cong F(-\otimes M)$, where $R$ is the right adjoint of $U$.
\item[\textup{(ii)}] The right copairings of $\Lambda$ are also perfect at all objects. Moreover, every module map $\Lambda_M\colon\unit_{\CC^T}\to F(M)$ has the form $\Lambda_M=F(s\otimes\id_M)\Lambda$ for a unique $s\in\End_\CC(\unit)$, and it is nondegenerate if and only if $s$ is invertible.
\item[\textup{(iii)}] If $\CC$ is abelian and its unit is simple, then every nonzero module map $\unit_{\CC^T}\to F(M)$ is nondegenerate, and any two of them differ by composition with $F(s\otimes\id_M)$ for some automorphism $s$ of the unit of $\CC$.
\item[\textup{(iv)}] If $T$ is integral, then $M\cong K^r(\unit)^{-1}\cong K^\ell(\unit)^{-1}$.
\end{enumerate}
\end{proposition}

\begin{proof}
By Theorem~\ref{thm:TwistedCointegral}, $T$ is a Hopf monad. By Proposition~\ref{prop:HopfCriteria}, the object $M$ is invertible and the right copairings of $\Lambda$ are perfect.

\emph{Part~\textup{(i)}.} By Corollary~\ref{cor:PerfectData}(ii), $F(X\otimes M)$ is a left dual of $F(X^*)$, naturally in $X$, so $R(X)={}^*F(X^*)\cong F(X\otimes M)$. Conversely, let $M'$ be an object with $R\cong F(-\otimes M')$. The computation of $R$ with the other duals gives $R(X)\cong F({}^*X)^*$. Hence, naturally in $Y\in\CC$,
\[
 F(Y)\cong R({}^*Y)^*\cong F({}^*Y\otimes M')^*\cong R(M'^*\otimes Y),
\]
and $\Hom_{\CC^T}(N,F(Y))\cong\Hom_\CC(UN,M'^*\otimes Y)\cong\Hom_\CC(M'\otimes UN,Y)$ for every $T$-module $N$. So $M'\otimes U(-)$ is a left adjoint of $F$, as $M\otimes U(-)$ is, and the two functors take isomorphic values $M'$ and $M$ at the unit module.

\emph{Part~\textup{(ii)}.} By Corollary~\ref{cor:PerfectData}(i), there is a bijection from $\Hom_\CC(M,W)$ to $\Hom_{\CC^T}(\unit,F(W))$, $f\mapsto F(f)\Lambda$, for every $W\in\CC$. So every $\Lambda_M$ is $F(g)\Lambda$ for a unique $g\in\End_\CC(M)$, and $g=s\otimes\id_M$ for a unique $s\in\End_\CC(\unit)$ because $M$ is invertible. If $s$ is invertible, then the copairings of $\Lambda_M$ and $\Lambda$ differ by isomorphisms, by naturality of $F_{(2)}$, so $\Lambda_M$ is nondegenerate. Conversely, suppose that $\Lambda_M$ is nondegenerate. Then $f\mapsto F(f)\Lambda_M=F(fg)\Lambda$ is also a bijection from $\Hom_\CC(M,W)$ for every $W$. So $f\mapsto fg$ is bijective for every $W$, and $g$ is invertible by the Yoneda lemma. Hence $s$ is invertible.

\emph{Part~\textup{(iii)}.} If the unit is simple, then every nonzero $s\in\End_\CC(\unit)$ is invertible, and~(iii) follows from~(ii).

\emph{Part~\textup{(iv)}.} The proof of Lemma~\ref{lem:RightIntLine} gives a left adjoint $E$ of $F$ with $E(\unit)$ invertible and $K^r(\unit)\cong E(\unit)^{-1}\cong K^\ell(\unit)$, and $E(\unit)\cong M$ by Corollary~\ref{cor:PerfectData}(i).
\end{proof}

The object $M$ of the proposition is the relative modular object of Subsection~\ref{sec:relative} when $\CC$ and $\CC^T$ are finite tensor categories and $U$ is $\kk$-linear, and we denote it by $\chi_U$ and call it the \emph{relative modular object} in general. In the finite $\kk$-linear case its invertibility is also proved in~\cite[Prop.~4.7(2)]{Shi17b}. By Corollary~\ref{cor:PerfectData}(i), $\Hom_{\CC^T}(\unit,F(W))\cong\Hom_\CC(\chi_U,W)$ for every $W\in\CC$.

The simple unit cannot be omitted in part~(iii) of the proposition. Take the finite tensor category $\Vec^{\mathrm{fd}}_\kk\times\Vec^{\mathrm{fd}}_\kk$ with componentwise tensor product and the Hopf monad $T=\id$, for which $F=U=R=\id$ and $\chi_U\cong\unit$, and let $M=\unit$. The endomorphism $(1,0)$ of $\unit$ is a nonzero module map $\unit\to F(\unit)$, but it is not invertible, so its copairing at $\unit$ is not perfect.

For $M=\unit$ we obtain the case of cointegrals. Here the base can be any rigid monoidal category.

\begin{corollary}\label{cor:NondegenerateCointegral}
Let $T$ be a bimonad on a rigid monoidal category $\CC$. There is a nondegenerate cointegral of $T$ if and only if $T$ is a Hopf monad and $U$ is Frobenius.
\end{corollary}

\begin{proof}
Suppose that there is a nondegenerate cointegral. Then $T$ is a Hopf monad by Proposition~\ref{prop:HopfCriteria}, because $\unit$ is invertible, and $U=\unit\otimes U(-)$ is left adjoint to $F$ by Corollary~\ref{cor:PerfectData}(i), that is, $U$ is Frobenius. Conversely, let $T$ be a Hopf monad and let $U$ be Frobenius. Then $U$ is left adjoint to $F$, and Step~1 of the proof of Theorem~\ref{thm:RigidBase} with $E=U$ and $M=\unit$ gives the required cointegral.
\end{proof}

The condition of the corollary does not make $T$ integral. On an abelian base it implies that $F$ is exact, because $U$ is then a left and a right adjoint of $F$. Let $T$ be a Hopf monad with exact free functor on such a base. Then $T=UF$ is exact, so it preserves equalizers, and by Remark~\ref{rem:IntBimonadEx} it is integral exactly when it is conservative. Since an exact functor takes the kernel, the cokernel and the image of a morphism $f$ to those of $T(f)$, this holds exactly when $T$ is faithful, and exactly when it kills no nonzero object. Over a finite tensor category this means that $T(S)\ne0$ for every simple object $S$, because every nonzero object has a simple subobject. On $\Vec^{C_2}_{\mathrm{fd}}$ with $C_2=\{e,g\}$, the projections $X\to X_e$ and $(X\otimes Y)_e\to X_e\otimes Y_e$, with identity multiplication and counit, make $T(X)=X_e$ a Hopf monad with identity fusion operators. Both $F$ and $R$ send $X$ to $X_e$, so $U$ is Frobenius, but $T$ kills the line $\kk$ in degree $g$, so it is not integral.

Over a finite tensor category, one perfect copairing at a suitable object is enough. A \emph{projective generator} of a finite abelian category is a projective object $P$ such that every object is a quotient of a finite direct sum of copies of $P$. The direct sum of one projective cover of each simple object is an example, and every projective object is a direct summand of a finite direct sum of copies of $P$. We use projective objects both as covers and as hulls.

\begin{lemma}\label{lem:ProjInj}
In a finite tensor category over $\kk$, an object is projective if and only if it is injective.
\end{lemma}

\begin{proof}
This is a case of~\cite[Lem.~5.4]{SS23}, which holds over any field for a $\kk$-linear abelian category with a left rigid monoidal structure whose tensor product is $\kk$-linear and exact in each variable.
\end{proof}

By this lemma, every object is both a quotient and a subobject of a finite direct sum of copies of $P$, and this extends perfectness from $P$ to every object.

\begin{proposition}\label{prop:OneGenerator}
Let $T$ be a $\kk$-linear right-exact bimonad on a finite tensor category $\CC$ over $\kk$ and let $P$ be a projective generator of $\CC$. If the copairing $U(c^\ell_{M,P})$ of a module map $\Lambda_M\colon\unit_{\CC^T}\to F(M)$ is perfect, then $\Lambda_M$ is nondegenerate.
\end{proposition}

\begin{proof}
For $X\in\CC$ put $k_X=(\ev^l_{T(X)}\otimes\id)(\id\otimes U(c^\ell_{M,X}))\colon{}^*T(X)\to T({}^*X\otimes M)$. By uniqueness of duals, $U(c^\ell_{M,X})$ is perfect if and only if $k_X$ is invertible. By naturality of $T_{(2)}$, the morphisms $k_X$ form a natural transformation between contravariant additive functors of $X$. So $k_Q$ is invertible for every finite direct sum $Q$ of copies of $P$. Let $q\colon Q\to X$ be an epimorphism from such a sum. Then $T(q)$ is epic and ${}^*T(q)$ is monic, and $T({}^*q\otimes\id_M)\,k_X=k_Q\,{}^*T(q)$ shows that $k_X$ is monic. By Lemma~\ref{lem:ProjInj} and since $\CC$ has enough injectives, there is also a monomorphism $j\colon X\to Q$ into such a sum. Then ${}^*j\otimes\id_M$ is epic, and so is its image under $T$, and $k_X\,{}^*T(j)=T({}^*j\otimes\id_M)\,k_Q$ shows that $k_X$ is epic. Hence $k_X$ is invertible.
\end{proof}

Thus, under the hypotheses of the proposition, perfectness of the left copairing at $P$ may replace nondegeneracy in Theorem~\ref{thm:TwistedCointegral}, Proposition~\ref{prop:UniqueModuleMap} and Corollary~\ref{cor:NondegenerateCointegral}. For the central monad, $\chi_U\cong D'_{\CC}$~\cite[Lem.~4.7 and Cor.~5.4]{Shi17a} under the condition on the enveloping category recalled in Subsection~\ref{sec:relative}. Over an algebraically closed field and for a simple unit, a nonzero module map from the unit into the free module on $D'_{\CC}$ is then the right monadic cointegral of~\cite[Def.~2.7 and Prop.~2.10]{BGR21}, up to a scalar.

The free functor of a Hopf monad need not be exact, and the unit cannot replace the generator $P$ in the proposition. Let $\kk$ have characteristic $p>0$, let $C_p$ be the cyclic group of order $p$, and let $\CC=\Rep(C_p)$ be the category of its finite-dimensional representations. The inclusion of $\Vec^{\mathrm{fd}}_\kk$ in $\CC$ as the trivial representations is a strict monoidal functor, and its left adjoint takes a representation to its space of coinvariants. The bimonad $T$ on $\CC$ that this adjunction induces is idempotent, and its module category is $\Vec^{\mathrm{fd}}_\kk$, which is rigid, so $T$ is a Hopf monad by Lemma~\ref{lem:EMRigid}\textup{(i)}. The functor $F$ is not exact, because the monomorphism from $\unit$ to the regular module $P=\kk C_p$ sends $1$ to $\sum_{g\in C_p}g$, whose class in the coinvariants of $P$ is $p$ times the class of $1$, that is, zero. By Theorem~\ref{thm:TwistedCointegral}, no module map $\unit\to F(M)$ is nondegenerate. However, $T(\unit)=\unit$, and the copairing of the cointegral $T_{(0)}^{-1}$ at $\unit$ is the isomorphism $T^{\unit,\unit}_{(2)}T_{(0)}^{-1}\colon\unit\to T(\unit)\otimes T(\unit)$, which is perfect. A perfect copairing at the unit does not give the Hopf property either. The bimonad on finite-dimensional $\mathbb Z$-graded vector spaces that takes the nonnegative part is not a Hopf monad~\cite[Ex.~2.8]{BLV11}, and it has a perfect copairing at $\unit$ for the same reason.

Over a principal ideal domain, we obtain both directions of the theorem of Larson and Sweedler~\cite[\S 2, Thm.]{LS69}.

\begin{corollary}\label{cor:ClassicalLS}
Let $S$ be a principal ideal domain and let $A$ be a bialgebra over $S$ that is free of finite rank as an $S$-module. Then $A$ is a Hopf algebra if and only if some left integral element $\Lambda\in A$, that is, an element with $a\Lambda=\varepsilon_A(a)\Lambda$ for every $a\in A$, makes the map $A^*\to A$, $p\mapsto(p\otimes\id_A)\Delta_A(\Lambda)$, bijective. If $S$ is a field, the last condition means that the form $(p,q)\mapsto(p*q)(\Lambda)$ on $A^*$ is nondegenerate.
\end{corollary}

\begin{proof}
Let $\CC$ be the category of free $S$-modules of finite rank, which is symmetric and rigid, and take $T=T_A=A\otimes(-)$. The cointegrals of $T_A$ are the left integral elements $\Lambda$, and the copairing $c^\ell_S=\Delta_A(\Lambda)$ is perfect exactly when the map of the statement is bijective. If such a $\Lambda$ exists, then $A$ is a Hopf algebra by Corollary~\ref{cor:BraidedBialgebra} with $M=S$.

Conversely, suppose that $A$ has an antipode. It gives a left antipode of $T_A$~\cite[Ex.~3.10]{BV07}, so $T_A$ is a left Hopf monad. Its free functor has a left adjoint. Indeed, let $N$ be a $T_A$-module. Then $H=\Hom_A(N,A)$ is a submodule of the free module $\Hom_S(N,A)$, so $H\in\CC$, and $\Hom_A(N,A\otimes X)\cong H\otimes X\cong\Hom_S(H^*,X)$ naturally in $N$ and $X$, since $X$ is finite free. By Theorem~\ref{thm:RigidBase}, some module map $\Lambda_M$ is nondegenerate, and $M$ is invertible by Theorem~\ref{thm:LeftHopfToHopf}(iii) and Proposition~\ref{prop:HopfCriteria}, because $\CC$ is symmetric. So $M$ has rank one, and an isomorphism $M\cong S$ turns $\Lambda_M$ into the required cointegral.
\end{proof}

The category of free $S$-modules of finite rank has equalizers, so Proposition~\ref{prop:UniqueModuleMap}(ii) applies to it. It shows moreover that the left integral elements of such a Hopf algebra form a free $S$-module of rank one, and that the ones that make the map bijective are its generators. The argument does not use the theorem of Larson and Sweedler, and it proves, rather than assumes, that the antipode of $A$ is bijective.

\subsection{One triangle identity}\label{sec:onetriangle}

In this subsection $\CC$ is a finite tensor category over $\kk$ and $T$ is a $\kk$-linear right-exact bimonad on $\CC$. Here the triangle identity~\eqref{eq:OneTriangle} at a projective generator $Y=P$ is enough to recognize a Hopf monad. We first show that rigidity of the module category reduces to the existence of left duals.

\begin{lemma}\label{lem:LeftDualsRigid}
Let $\CC$ be a finite tensor category over $\kk$ and let $T$ be a $\kk$-linear right-exact bimonad on $\CC$. Then $\CC^T$ is a finite abelian category over $\kk$. Moreover, if every object of $\CC^T$ has a left dual, then every object of $\CC^T$ has a right dual, so $\CC^T$ is rigid and $T$ is a Hopf monad.
\end{lemma}

\begin{proof}
Write $F\dashv U$ for the free--forgetful adjunction and $P$ for a projective generator of $\CC$. Since $T$ is right exact, $U$ creates kernels and cokernels, so $\CC^T$ is abelian and $U$ is exact and faithful. Then $\Hom_{\CC^T}(F(P),-)\cong\Hom_{\CC}(P,U(-))$ is exact and faithful, so $F(P)$ is projective and every module is a quotient of a direct sum of copies of $F(P)$. The morphism spaces of $\CC^T$ are finite-dimensional, because $U$ is faithful, so finitely many copies suffice. Hence $F(P)$ is a projective generator with a finite-dimensional endomorphism algebra, and $\CC^T$ is a finite abelian category.

Now, suppose that every module has a left dual. The left duality functor $D$ of $\CC^T$ is fully faithful, and it is exact and preserves the length of underlying objects, since $U$ is strict monoidal, exact and faithful and the left duality functor of $\CC$ is an exact anti-equivalence. We follow the proof of~\cite[Prop.~4.2.10 and Lem.~4.2.11]{EGNO15}, which is written for ring categories over an algebraically closed field. These hypotheses serve there to define the Frobenius--Perron dimension, a function that is positive on nonzero objects, additive on short exact sequences and invariant under duality, and the underlying length has the same properties. With this change, the induction of the cited lemma shows that $D$ permutes the finitely many isomorphism classes of simple modules. So some even power $E$ of $D$ fixes all of them. Let $Q$ be the projective cover of a simple module $S$. Since $E$ is fully faithful and fixes the simple classes, $E(Q)$ has the simple top $S$, so $Q$ maps onto $E(Q)$, and this map is invertible because the underlying lengths agree. Every module is the cokernel of a map between projective modules and $E$ is exact and fully faithful, so every module lies in the essential image of $E$, and hence in that of $D$. Every module is then a left dual, so it has a right dual. The module category is rigid, and $T$ is a Hopf monad by Lemma~\ref{lem:EMRigid}\textup{(i)}.
\end{proof}

Thus, to show that $T$ is a Hopf monad, it suffices to construct left duals of $T$-modules, and for this it suffices to invert the left fusion operators.

\begin{theorem}\label{thm:PerfectCointegral}
Let $P$ be a projective generator of $\CC$. The following conditions are equivalent.
\begin{enumerate}
\item The bimonad $T$ is a Hopf monad.
\item For some $M\in\CC$ and some module map $\Lambda_M\colon\unit_{\CC^T}\to F(M)$, the copairing $c=c^\ell_{M,P}$ satisfies~\eqref{eq:OneTriangle} at $Y=P$ for some morphism $e\colon T({}^*P\otimes M)\otimes T(P)\to\unit$ of $\CC$.
\item For some $T$-module $B$, some module map $c\colon\unit_{\CC^T}\to F(P)\otimes B$ satisfies~\eqref{eq:OneTriangle} at $Y=P$ for some morphism $e\colon UB\otimes T(P)\to\unit$ of $\CC$.
\end{enumerate}
\end{theorem}

The main implication is the one from~(c) to~(a). By Lemma~\ref{lem:FusionSection}, each left fusion operator $H^\ell_{X,P}$ has a section, so $T(X)\otimes T(P)$ is a direct summand of $T(X\otimes T(P))$ in $\CC$, and it remains to show that the two objects have the same size. The unit can decompose, so there need not be a positive multiplicative dimension on $\CC$, and we count composition factors instead. The functors $T(P\otimes-)$ and $(-)\otimes T(P)$ act on the Grothendieck group by matrices with nonnegative entries, and the sections show that the commutator of these two matrices also has nonnegative entries. A trace identity, together with a symmetry of the components of $T(P)$, then forces it to be zero.

\begin{proof}
Throughout the proof we write $V=T(P)$.

\emph{Step 1: a Hopf monad satisfies~\textup{(b)}, and \textup{(b)} implies~\textup{(c)}.} Let $T$ be a Hopf monad. By Lemma~\ref{lem:EMRigid}, the module $F(P)$ has a left dual $D=({}^*V,r)$, whose evaluation and coevaluation are those of $V$ in $\CC$. Put $M=P\otimes{}^*V$. The left Hopf operator $h^\ell_{P,D}\colon F(P\otimes{}^*V)\to F(P)\otimes D$ is invertible by Lemma~\ref{lem:HopfFusion}, so $\Lambda_M=(h^\ell_{P,D})^{-1}\coev^l_{F(P)}$ is a module map $\unit\to F(M)$. Put $q=r\circ T(\ev^l_P\otimes\id_{{}^*V})\colon T({}^*P\otimes M)\to{}^*V$. By naturality of $T_{(2)}$ and a triangle identity for $P$,
\begin{align*}
 (\id_V\otimes q)\,U(c^\ell_{M,P})
 &=(\id_V\otimes r)\,T^{P,{}^*V}_{(2)}\,T\bigl((\id_P\otimes\ev^l_P)(\coev^l_P\otimes\id_P)\otimes\id_{{}^*V}\bigr)\Lambda_M\\
 &=U(h^\ell_{P,D}\Lambda_M)=\coev^l_V .
\end{align*}
Hence $e=\ev^l_V(q\otimes\id_V)$ satisfies~\eqref{eq:OneTriangle} for $c=c^\ell_{M,P}$, by a triangle identity for $V$. This proves~(b), and~(b) implies~(c) with $B=F({}^*P\otimes M)$. The remaining steps prove that~(c) implies~(a), so we fix $B$, $c$ and $e$ as in~(c).

\emph{Step 2: epimorphisms.} By Lemma~\ref{lem:FusionSection}, the left fusion operator $H^\ell_{X,P}$ is a split epimorphism for every $X\in\CC$. Moreover, the left Hopf operator $h^\ell_{X,N}\colon F(X\otimes UN)\to F(X)\otimes N$ is epic for every $T$-module $N$. Indeed, choose an epimorphism onto $UN$ from a finite direct sum $Q$ of copies of $P$. Its adjunct $\pi\colon F(Q)\to N$ is epic, because $T$ preserves epimorphisms and the action of $N$ is a split epimorphism in $\CC$. By naturality, $h^\ell_{X,N}\,F(\id_X\otimes U(\pi))=(\id_{F(X)}\otimes\pi)\,h^\ell_{X,F(Q)}$, and the right side is epic, because $U(h^\ell_{X,F(Q)})=H^\ell_{X,Q}$ is a direct sum of copies of $H^\ell_{X,P}$.

\emph{Step 3: the decomposition of the unit.} We show that $\unit=\bigoplus_{a=1}^n\unit_a$ for simple objects $\unit_a$ with ${}^*\unit_a\cong\unit_a$, $\unit_a\otimes\unit_a\cong\unit_a$ and $\unit_a\otimes\unit_b=0$ for $a\ne b$, which are therefore pairwise nonisomorphic. This is recalled in~\cite[\S 2.6]{Shi17a}, with a reference to~\cite[\S 4.3]{EGNO15}, where the field is algebraically closed. Over any field, a subobject $i\colon I\to\unit$ is an equalizer, and Step~1 of the proof of Theorem~\ref{thm:LeftHopfToHopf} shows that ${}^*i\,i$ is an isomorphism. So $i$ splits and ${}^*I\cong I$, and since $\unit$ has finite length, it is a direct sum of simple objects $\unit_a$ with ${}^*\unit_a\cong\unit_a$. The evaluation of $\unit_a$ is not zero, so $\unit_a\otimes\unit_a\ne0$. Since $\unit_a=\bigoplus_b\unit_a\otimes\unit_b$ is simple, the other claims follow.

Every object $X$ is therefore the direct sum of its components $X_{ab}=\unit_a\otimes X\otimes\unit_b$, every morphism preserves the components, and ${}^*(X_{ab})\cong({}^*X)_{ba}$. We say that $X$ \emph{ends at} $b$ if $X\otimes\unit_d=0$ for every $d\ne b$. Every simple object ends at exactly one index. If $Z\ne0$ ends at $b$, then the evaluation of $Z$ is a nonzero map with values in $\unit_b$, so it is an epimorphism ${}^*Z\otimes Z\to\unit_b$. For every object $Y$ we obtain an epimorphism $Y\otimes{}^*Z\otimes Z\to Y\otimes\unit_b$, and $Y\otimes{}^*Z$ is a quotient of a finite direct sum of copies of $P$. Hence, if $Z\ne0$ and $Y$ end at the same index, then $Y$ is a quotient of a finite direct sum of copies of $P\otimes Z$. We call this the \emph{quotient property}. Moreover, if $Z\ne0$ ends at $b$ and $V_{bd}\neq0$, then $Z\otimes V_{bd}\ne0$, because ${}^*Z\otimes Z\otimes V_{bd}\to V_{bd}$ is epic.

\emph{Step 4: $V_{bd}\ne0$ implies $V_{db}\ne0$.} By~\eqref{eq:OneTriangle} and a triangle identity for $V$, the morphism $(e\otimes\id_{{}^*V})(\id_{UB}\otimes\coev^l_V)\colon UB\to{}^*V$ has the section $(\ev^l_V\otimes\id_{UB})(\id_{{}^*V}\otimes Uc)$, so it is epic. By the end of Step~2, $B$ is a quotient of $F(Q)$ for a finite direct sum $Q$ of copies of $P$. Hence $UB$, and with it ${}^*V$, is a quotient of a finite direct sum of copies of $V$. If $V_{bd}\ne0$, then $({}^*V)_{db}\ne0$, and therefore $V_{db}\neq0$.

\emph{Step 5: a trace identity.} Let $G$ be the real vector space with basis the isomorphism classes of simple objects of $\CC$, and write $[Y]\in G$ for the sum of the classes of the composition factors of an object $Y$. A function from objects to $G$ that is additive on short exact sequences extends to a linear endomorphism of $G$. The object $P\otimes Y$ is projective for every $Y$, because $\Hom_\CC(P\otimes Y,-)\cong\Hom_\CC(P,-\otimes{}^*Y)$ is exact. So $P\otimes(-)$ takes short exact sequences to split ones, and the additive functor $T$ preserves these. Therefore the assignments
\[
 \tau[Y]=[T(P\otimes Y)],\qquad \nu[Y]=[Y\otimes V],\qquad \phi[Y]=[P\otimes Y\otimes V]
\]
define linear endomorphisms of $G$, and $\phi\nu=\nu\phi$. By Step~2, the fusion operator $H^\ell_{P\otimes Y,P}\colon T(P\otimes Y\otimes V)\to T(P\otimes Y)\otimes V$ is a split epimorphism. Let $K_Y$ be its kernel. Then $[K_Y]=\delta[Y]$ for $\delta=\tau\nu-\nu\tau$, and all of $\tau$, $\nu$, $\phi$ and $\delta$ have matrices with nonnegative entries. Since $\phi$ and $\nu$ commute and the trace is invariant under cyclic permutations, $\operatorname{tr}(\phi\tau\tau\nu)=\operatorname{tr}(\tau\phi\nu\tau)$ and $\operatorname{tr}(\phi\tau\nu\tau)=\operatorname{tr}(\tau\phi\tau\nu)$, so $\operatorname{tr}(\phi\tau\delta)+\operatorname{tr}(\tau\phi\delta)=0$. Both traces are sums of nonnegative terms, so all these terms are zero. Thus, if a simple object $X$ is a composition factor of $K_Y$ for a simple object $Y$, then $Y$ is not a composition factor of $P\otimes T(P\otimes X)\otimes V$.

\emph{Step 6: the fusion operators are isomorphisms.} We show that $\delta=0$. Otherwise some simple objects $X$ and $Y$ are as in the last sentence of Step~5. Let $X$ end at $a$ and $Y$ at $b$. As $X$ is a composition factor of $T(P\otimes Y\otimes V)$, there is an index $d$ such that $T(X')\otimes\unit_a\ne0$ for $X'=P\otimes Y\otimes V\otimes\unit_d$. In particular $V_{bd}\ne0$, and $V_{db}\ne0$ by Step~4.

We first show that $T(\unit_a)\otimes\unit_d\ne0$. Let $N$ be the image of the module map $F(\unit_a)\to\unit_{\CC^T}$ whose adjunct is the inclusion $\unit_a\to\unit$. We also write $N$ for its underlying object. It contains $\unit_a$, so $T(X')\otimes N\ne0$. By Step~2, $h^\ell_{X',N}$ is an epimorphism from $T(X'\otimes N)$ onto this object, so $X'\otimes N\ne0$. As a subobject of $\unit$, the object $N$ is the direct sum of some of the $\unit_{a'}$, and since $X'$ ends at $d$, one of them is $\unit_d$. As $N$ is a quotient of $T(\unit_a)$, the claim follows.

By the quotient property of Step~3, $\unit_a$ is a quotient of a finite direct sum of copies of $P\otimes X$. Since $T$ preserves epimorphisms, $T(P\otimes X)\otimes\unit_d\ne0$. By the last sentence of Step~3, the object $Z=T(P\otimes X)\otimes V_{db}$ is then not zero, and it ends at $b$. So $Y$ is a quotient of a finite direct sum of copies of $P\otimes Z$, again by the quotient property, and $Z$ is a direct summand of $T(P\otimes X)\otimes V$. Hence $Y$ is a composition factor of $P\otimes T(P\otimes X)\otimes V$, a contradiction. Therefore $\delta=0$, and $K_{\unit}=0$, that is, $H^\ell_{P,P}$ is an isomorphism.

The functors $T(X\otimes T(Y))$ and $T(X)\otimes T(Y)$ are right exact in $X$ and in $Y$, and every object of $\CC$ is the cokernel of a map between finite direct sums of copies of $P$. Presentations of this kind of $X$ and then of $Y$ show that $H^\ell_{X,Y}$ is an isomorphism for all $X,Y\in\CC$. Hence $T$ is a left Hopf monad by Lemma~\ref{lem:HopfFusion}, and every $T$-module has a left dual by Lemma~\ref{lem:EMRigid}\textup{(i)}. By Lemma~\ref{lem:LeftDualsRigid}, $T$ is a Hopf monad.
\end{proof}

For a finite-dimensional weak bialgebra, whose unit representation need not be simple either, a nondegenerate left integral gives an antipode~\cite[Thm.~4.1]{Vec03}.

One triangle identity neither determines the object $M$ nor makes the free functor exact. Indeed, if~\eqref{eq:OneTriangle} holds for the left copairing of $\Lambda_M$ at $P$, then it also holds for the composite of $\Lambda_M$ with the inclusion $F(M)\to F(M\oplus N)$, for every $N\in\CC$. By Theorem~\ref{thm:PerfectCointegral}, it holds for some $\Lambda_M$ when $T$ is the monad of coinvariants on $\Rep(C_p)$ of Subsection~\ref{sec:twistedcriterion}, whose free functor is not exact. If a Hopf monad $T$ is as in this subsection, then $\CC^T$ is a finite tensor category by Lemmas~\ref{lem:LeftDualsRigid} and~\ref{lem:EMRigid}, and conditions~(4) and~(6) of~\cite[Lem.~4.3]{Shi17b}, applied to $U$, show that $F$ is exact if and only if $T(P)$ is projective, because every projective module is a direct summand of a finite direct sum of copies of $F(P)$.

\subsection{Norms over a field}\label{sec:norms}

The nondegenerate form in the theorem of Larson and Sweedler comes from an integral element of a Hopf algebra $A$, and the universal integrals of the monad $A\otimes(-)$ come from integral functionals on $A$. In this subsection we compose the two and show that the composite is invertible. Let $A$ be a finite-dimensional Hopf algebra over a field $\kk$. On finite-dimensional vector spaces a natural transformation $\nu\colon\id\Rightarrow A\otimes(-)$ has the form $\nu_X(x)=N\otimes x$ for a unique $N\in A$, by naturality at the linear maps $\kk\to X$. We call $\nu$ a \emph{norm} if $N$ is a left integral element, as in Corollary~\ref{cor:ClassicalLS}, with $\varepsilon_A(N)\ne0$.

\begin{proposition}\label{prop:NormNonSing}
Let $\lambda^\ell\colon A\otimes(-)\Rightarrow K^\ell$ be a universal left integral. Let $\nu\colon\id\Rightarrow A\otimes(-)$ be given by $\nu_X(x)=N\otimes x$ for a nonzero left integral element $N\in A$. Then $\lambda^\ell\nu\colon\id\Rightarrow K^\ell$ is a natural isomorphism. In particular, so is $\lambda^\ell\nu$ for every norm $\nu$.
\end{proposition}

\begin{proof}
The proof of Corollary~\ref{cor:ClassicalLS} shows that $T_A=A\otimes(-)$ is a Hopf monad, so the antipode of $A$ is invertible. Universal left integrals are unique up to a unique natural isomorphism of their targets, so by~\cite[Exs.~3.10 and~5.4]{BV07} we may assume that $\lambda^\ell=\ell\otimes\id$ for a morphism $\ell$ from $A$ to an invertible object, that is, to a line. We identify this line with $\kk$. Then $\ell\in\int^\ell\!A^*$, and $\ell\ne0$ because $\lambda^\ell_\kk$ is an epimorphism by Lemma~\ref{lem:UniIntCoinv}(i). Since $\int^\ell\!A^*$ is a line, the theorem of Larson and Sweedler applied to $A^*$ shows that the form $(a,b)\mapsto\ell(ab)$ on $A$ is nondegenerate. If $\ell(N)=0$, then $\ell(aN)=\varepsilon_A(a)\ell(N)=0$ for every $a\in A$, which contradicts $N\ne0$. Hence $\ell(N)\ne0$, and $\lambda^\ell\nu$, which is multiplication by $\ell(N)$, is a natural isomorphism.
\end{proof}

For the unit of the monad, the same computation gives a reformulation of the dual of Maschke's theorem.

\begin{corollary}\label{cor:DualMaschke}
Let $A$ be a finite-dimensional Hopf algebra over $\kk$, let $\lambda^\ell\colon A\otimes(-)\Rightarrow K^\ell$ be a universal left integral, and let $u$ be the unit of $T_A=A\otimes(-)$. Then $\lambda^\ell u\colon\id\Rightarrow K^\ell$ is a natural isomorphism if and only if $A$ is cosemisimple.
\end{corollary}

\begin{proof}
As in the proof of Proposition~\ref{prop:NormNonSing}, we identify $\lambda^\ell$ with $\ell\otimes\id$ for a nonzero $\ell\in\int^\ell\!A^*$. Then $\lambda^\ell u$ is multiplication by $\ell(1)$. Since $\int^\ell\!A^*$ is a line, $\ell(1)\ne0$ if and only if some left integral functional has value $1$ at $1$, that is, if and only if $A$ is cosemisimple~\cite[Thm.~2.4.6]{Mon93}.
\end{proof}

For group algebras both composites can be computed directly.

\begin{example}\label{ex:GroupAlgebra}
Let $A=\kk G$ for a finite group $G$, and let $\ell\colon A\to\kk$ be the coefficient of the identity. Since $\Delta(h)=h\otimes h$ for $h\in G$, the integral identities on either side hold for $\ell\otimes\id$ and force every integral to vanish on $h\otimes X$ for $h\ne1$. An integral is then determined by its restriction to $1\otimes X$, through which it factors along $\ell\otimes\id$, and we may take $\lambda^\ell=\lambda^r=\ell\otimes\id$. The targets are the identity functor, although $\ell$ has a nonzero kernel whenever $|G|>1$.

The left integral elements are the multiples of $N=\sum_{h\in G}h$, by invariance under translation. The form of Corollary~\ref{cor:ClassicalLS} for $N$ has the identity matrix in the basis of point masses, so it is nondegenerate in every characteristic. Since $\ell(N)=\ell(1)=1$, both $\lambda^\ell\nu$ for the element $N$ and $\lambda^\ell u$ are the identity. The second agrees with Corollary~\ref{cor:DualMaschke}, because $\kk G$ is a direct sum of one-dimensional subcoalgebras. If $\operatorname{char}(\kk)$ divides $|G|$, then $\varepsilon_A(N)=0$ and there is no norm, although both composites are still the identity.
\end{example}

\subsection{Frobenius pairings and a twisted adjunction}\label{sec:relativeFrobenius}

In this subsection each result states its hypotheses on $\CC$ and $T$. Write $\mathcal B=\CC^T$ and $F\dashv U$ for the free--forgetful adjunction.

We use Street's characterization of a Frobenius monad \cite[Thm.~1.6]{Str04}. For a monad $T$ and a natural transformation $\varepsilon\colon T\Rightarrow\id$, a Frobenius structure on $T$ with counit $\varepsilon$, that is, a compatible comonad structure, is equivalent to an adjunction $T\dashv T$ with counit $\varepsilon m$, and also to an adjunction $U\dashv F$ with counit $\varepsilon$. We say that a Hopf monad $T$ is \emph{of Frobenius type} if it has a Frobenius structure whose counit $\varepsilon$ is a left integral. As before, $U$ is Frobenius when $F$ is also a right adjoint of $U$. A \emph{Frobenius monoidal functor} carries monoidal and comonoidal structures that satisfy the compatibilities of~\cite[\S 2.1]{FLP25}.

\begin{proposition}\label{prop:RelativeStreet}
Let $T$ be a monad on $\CC$ with free and forgetful functors $F\dashv U$. Let $K$ be an autoequivalence of $\CC$ with quasi-inverse $J$, and let $\lambda\colon T\Rightarrow K$. Identify $JK$ and $KJ$ with $\id$ by the equivalence. Then $JU\dashv F$ with counit $J\lambda$ if and only if $JT\dashv T$ with counit $J(\lambda m)$. Both are also equivalent to $U\dashv FJ$ with counit $\lambda J$ and to $T\dashv TJ$ with counit $(\lambda m)J$.
\end{proposition}

\begin{proof}
If $JU\dashv F$, compose it with $F\dashv U$. In the resulting adjunction $JT\dashv T$, the counit at $X$ is the image under $J$ of $m_X$ followed by $J\lambda_X$.

Conversely, let $d=J(\lambda m)$ be the counit of $JT\dashv T$. For a $T$-module $(Y,a)$ and a map $f\colon JY\to X$, let $g\colon Y\to T(X)$ be the adjunct of $f\,J(a)$. The adjuncts of $m_X T(g)$ and $g a$ are $f\,J(a m_Y)$ and $f\,J(a T(a))$, respectively. The first formula holds because associativity of $m$ and its naturality at $g$ give $d_X JT(m_X T(g))=d_X JT(g)J(m_Y)$, and the second is naturality of the bijection in $JT\dashv T$. By the module axiom $a m_Y=a T(a)$ the two adjuncts are equal, so $g$ is a $T$-linear map to $F(X)$. Precomposing $d_X JT(g)=f J(a)$ with $J(u_Y)$ gives $J\lambda_X J(g)=f$. Conversely, a $T$-linear map $g$ with this equality has adjunct $fJ(a)$ by its $T$-linearity. This gives a natural bijection and the stated counit. Moving the equivalence across either adjunction gives the other two forms.
\end{proof}

Such an adjunction $U\dashv FJ$ makes $(F,U)$ a \emph{Frobenius pair of the second kind}~\cite[Def.~1.1]{CDGM02}. For a Hopf algebra $H$ over a commutative ring $S$, with $F=H\otimes_S(-)$ and $J=I\otimes_S(-)$ for a projective $S$-module $I$ of rank one, such an adjunction exists if and only if $H$ is finitely generated and projective over $S$ and the module of left integrals in $H^*$ is isomorphic to $I$, or equivalently the module of left integral elements of $H$ is isomorphic to the dual of $I$~\cite[Thm.~3.4, as corrected in the errata]{CDGM02}.

By Lemma~\ref{lem:RightIntLine}, the targets of both universal integrals of an integral Hopf monad are autoequivalences. For such an integral $\lambda$, we call $\lambda m$ its \emph{Frobenius pairing}.

\begin{theorem}\label{thm:IntegralPairings}
Let $T$ be an integral Hopf monad on a rigid monoidal category. For either universal integral $\lambda\colon T\Rightarrow K$, let $J$ be a quasi-inverse to $K$. Then $JU$ is left adjoint to $F$ with counit $J\lambda$. In particular $JT$ is left adjoint to $T$ with counit $J(\lambda m)$, given by the pairing $\lambda m$.
\end{theorem}

\begin{proof}
Composing the bijection~\eqref{eq:UnivIntBij} for the given integral with the equivalence $J$, we obtain a natural bijection $\Hom_{\mathcal B}(Y,FX)\to\Hom_{\CC}(JUY,X)$, $f\mapsto J(\lambda_X U(f))$, where $JKX$ is identified with $X$. It sends the identity of $FX$ to $J\lambda_X$, so $JU\dashv F$ with counit $J\lambda$. Proposition~\ref{prop:RelativeStreet} then gives the adjunction $JT\dashv T$ and its counit $J(\lambda m)$.
\end{proof}

An integral and a module map from the unit into a free module together also recognize Hopf monads over a finite tensor category, and they give the inverse of the right fusion operator, and hence the right antipode, by an explicit formula. Instead of a universal integral, we only need a natural transformation $\kappa\colon T(M\otimes-)\Rightarrow\id_\CC$, for some object $M$ of $\CC$, that satisfies an identity in two objects $X$ and $Y$, which for $Y=\unit$ is the right integral identity~\eqref{eq:int2} at $M\otimes X$. Such a criterion is known for a dualizable bialgebra in a braided monoidal category, with a left integral and a left cointegral, valued and covalued in invertible objects of the Karoubi completion, whose composite is the identity~\cite[Prop.~4.13]{JFR25}, where it is attributed to~\cite{Tak99,BKLT00}. Ours holds over a finite tensor category, which need not be braided, and $M$ need not be invertible.

\begin{theorem}\label{thm:IntegralCointegral}
Let $T$ be a bimonad on a rigid monoidal category $\CC$, let $M\in\CC$, and let $\kappa\colon{T(M\otimes-)}\Rightarrow\id_{\CC}$ be a natural transformation with
\begin{equation}\label{eq:RightIntData}
 (\kappa_X\otimes\id_{T(Y)})\,T^{M\otimes X,Y}_{(2)}=(\id_X\otimes u_Y)\,\kappa_{X\otimes Y}\qquad\text{for all }X,Y\in\CC,
\end{equation}
and let $\Lambda\colon\unit_{\mathcal B}\to F(M)$ be a module map with $\kappa_\unit\Lambda=\id_\unit$. For $X,Y\in\CC$, put $Z=T(X)$, $V=M\otimes Z^*$ and $\gamma=T^{V,Z}_{(2)}\,T(\id_M\otimes\coev^r_Z)\,\Lambda\colon\unit\to T(V)\otimes T(Z)$, and let $G_{X,Y}\colon T(X)\otimes T(Y)\to T(T(X)\otimes Y)$ be the morphism
\begin{align*}
 G_{X,Y}={}&T(m_X\otimes\id_Y)\bigl(\ev^r_Z\otimes\id_{T(T(Z)\otimes Y)}\bigr)\bigl(\id_Z\otimes\kappa_{Z^*}\otimes\id_{T(T(Z)\otimes Y)}\bigr)\\
 &\bigl(\id_Z\otimes H^r_{V,T(Z)\otimes Y}\,T(\gamma\otimes\id_Y)\bigr).
\end{align*}
Then the following hold.
\begin{enumerate}
    \item[\textup{(i)}] For all $X,Y\in\CC$, we have $H^r_{X,Y}\,G_{X,Y}=\id_{T(X)\otimes T(Y)}$. In particular, if $T$ is a Hopf monad, then $G_{X,Y}$ is the inverse of the right fusion operator $H^r_{X,Y}$.
    \item[\textup{(ii)}] If $\CC$ is a finite tensor category over $\kk$ and $T$ is $\kk$-linear and right exact, then $T$ is a Hopf monad and the free functor $F$ is exact.
\end{enumerate}
\end{theorem}

\begin{proof}
\emph{Part~\textup{(i)}.} We use three identities. First, $\kappa$ takes $\gamma$ to the coevaluation of $Z$: by~\eqref{eq:RightIntData} at the pair $(Z^*,Z)$, naturality of $\kappa$ at $\coev^r_Z$, and $\kappa_\unit\Lambda=\id_\unit$,
\begin{equation}\label{eq:KappaGamma}
 (\kappa_{Z^*}\otimes\id_{T(Z)})\,\gamma=(\id_{Z^*}\otimes u_Z)\,\kappa_{Z^*\otimes Z}\,T(\id_M\otimes\coev^r_Z)\,\Lambda=(\id_{Z^*}\otimes u_Z)\coev^r_Z .
\end{equation}

Second, we compute a composite of two fusion operators on $\gamma$. The maps $\Lambda$, $F(\id_M\otimes\coev^r_Z)$ and $T^{V,Z}_{(2)}$ are $T$-linear, so $\gamma$ is a module map $\unit_{\mathcal B}\to F(V)\otimes F(Z)$, that is, $(m_V\otimes m_Z)\,T^{T(V),T(Z)}_{(2)}\,T(\gamma)=\gamma\,T_{(0)}$. By the definition~\eqref{eq:FusionOp}, coassociativity of $T_{(2)}$ and its naturality at $\gamma$, then by the $T$-linearity of $\gamma$, and finally by a counit law of the comonoidal functor $T$,
\begin{align*}
 (\id_{T(V)}\otimes H^r_{Z,Y})\,H^r_{V,T(Z)\otimes Y}\,T(\gamma\otimes\id_Y)
 &=\bigl((m_V\otimes m_Z)\,T^{T(V),T(Z)}_{(2)}\,T(\gamma)\otimes\id_{T(Y)}\bigr)\,T^{\unit,Y}_{(2)}\\
 &=(\gamma\,T_{(0)}\otimes\id_{T(Y)})\,T^{\unit,Y}_{(2)}=\gamma\otimes\id_{T(Y)} .
\end{align*}

Third, $H^r_{X,Y}\,T(m_X\otimes\id_Y)=(m_X\otimes\id_{T(Y)})\,H^r_{Z,Y}$ by naturality of $T_{(2)}$ at $m_X$ and associativity of $m$. We apply to $H^r_{X,Y}\,G_{X,Y}$ the third identity, then the second, and then~\eqref{eq:KappaGamma}. The unit law $m_Xu_Z=\id_Z$ and a triangle identity for $Z$ give
\begin{align*}
 H^r_{X,Y}\,G_{X,Y}
 &=(\ev^r_Z\otimes m_X\otimes\id_{T(Y)})\bigl(\id_Z\otimes(\kappa_{Z^*}\otimes\id_{T(Z)})\gamma\otimes\id_{T(Y)}\bigr)\\
 &=(\ev^r_Z\otimes m_Xu_Z\otimes\id_{T(Y)})(\id_Z\otimes\coev^r_Z\otimes\id_{T(Y)})=\id_{Z\otimes T(Y)} .
\end{align*}
If $T$ is a Hopf monad, then $H^r_{X,Y}$ is invertible by Lemma~\ref{lem:HopfFusion}, and its section $G_{X,Y}$ is its inverse.

\emph{Part~\textup{(ii)}.} We first show that $T$, as a bimonad on $\CC^{\mathrm{rev}}$, satisfies condition~(c) of Theorem~\ref{thm:PerfectCointegral}. The category $\CC^{\mathrm{rev}}$ is a finite tensor category, $T$ is a $\kk$-linear right-exact bimonad on it, and its module category is $\mathcal B$ with the reversed product. Let $P$ be a projective generator of $\CC$, take $X=P$, so that $Z=T(P)$, and put
\[
 c=(\id_{T(V)}\otimes m_P)\,\gamma\colon\unit\to T(V)\otimes T(P),
 \qquad
 e=\ev^r_Z(\id_Z\otimes\kappa_{Z^*})\colon T(P)\otimes T(V)\to\unit .
\]
Since $\gamma$ and $m_P\colon F(T(P))\to F(P)$ are $T$-linear, $c$ is a module map from the unit to $F(V)\otimes F(P)=F(P)\otimes^{\mathrm{rev}}F(V)$. By~\eqref{eq:KappaGamma} and the unit law $m_Pu_Z=\id_Z$, $(\kappa_{Z^*}\otimes\id_Z)\,c=\coev^r_Z$. Hence a triangle identity for $Z$ gives $(e\otimes\id_{T(P)})(\id_{T(P)}\otimes c)=\id_{T(P)}$, which is the identity~\eqref{eq:OneTriangle} for the reversed product and the module $F(V)$. By Theorem~\ref{thm:PerfectCointegral}, $T$ is a Hopf monad on $\CC^{\mathrm{rev}}$. Reversing the product exchanges left and right duals, and hence left and right antipodes, so $T$ is a Hopf monad on $\CC$.

It remains to show that $F$ is exact. Let $R(Y)={}^*F(Y^*)$ be the right adjoint of $U$, and let $\varepsilon$ be the counit of $U\dashv R$. For a $T$-module $N=(UN,r)$, we compose~\eqref{eq:RightIntData} at the pair $(\unit,UN)$ with the action $r$ and obtain $(\kappa_\unit\otimes\id_{UN})\,U(h^\ell_{M,N})=\kappa_{UN}$. The left Hopf operators are invertible by Lemma~\ref{lem:HopfFusion}, so we can put
\[
 a_Y=F(\id_M\otimes\varepsilon_Y)\,(h^\ell_{M,R(Y)})^{-1}\,(\Lambda\otimes\id_{R(Y)})\colon R(Y)\to F(M\otimes Y),
\]
which is natural in $Y$. By naturality of $\kappa$ at $\varepsilon_Y$, the last identity for $N=R(Y)$ and $\kappa_\unit\Lambda=\id_\unit$, we get $\kappa_Y\,U(a_Y)=\varepsilon_Y$. This says that the composite of $a_Y$ with the adjunct $F(M\otimes Y)\to R(Y)$ of $\kappa_Y$ is the identity of $R(Y)$. Hence $R$ is a direct summand of the right exact functor $F(M\otimes-)$, so $R$ is right exact, and it is left exact because it is a right adjoint. Since $F(Y)\cong R({}^*Y)^*$ and the duality functors are exact, $F$ is exact.
\end{proof}

Every integral Hopf monad $T$ on a rigid monoidal category $\CC$ has such a pair $(\kappa,\Lambda)$, so part~(i) computes the inverse of its right fusion operator. Let $c\colon T\Rightarrow W\otimes(-)$ and $t$ be as in Lemma~\ref{lem:RightIntLine}, and choose an object $M$ with an isomorphism $\varpi\colon W\otimes M\to\unit$. The identity of that lemma at the free module on $Y$, precomposed with $T(\id_X\otimes u_Y)$, gives $(c_X\otimes\id_{T(Y)})\,T^{X,Y}_{(2)}=(\id_{W\otimes X}\otimes u_Y)\,c_{X\otimes Y}$ for all $X,Y\in\CC$. Hence $\kappa_X=(\varpi\otimes\id_X)\,c_{M\otimes X}$ satisfies~\eqref{eq:RightIntData}. By~\eqref{eq:UnivIntBij} with $s=r$, and since $t_M$ and $\varpi$ are invertible, $f\mapsto\varpi\,c_M\,U(f)$ is a bijection from $\Hom_{\mathcal B}(\unit_{\mathcal B},F(M))$ to $\End(\unit)$. So there is a unique module map $\Lambda\colon\unit_{\mathcal B}\to F(M)$ with $\kappa_\unit\Lambda=\id_\unit$.

The inverse of the right fusion operator determines the right antipode of $T$. By~\cite[Prop.~3.9 and Rem.~3.11]{BLV11}, for $X\in\CC$ and $Z=T(X)$,
\[
 s^r_X=\bigl(\id_{X^*}\otimes T_{(0)}\,T(\ev^r_Z)\,(H^r_{X,Z^*})^{-1}(u_X\otimes\id_{T(Z^*)})\bigr)(\coev^r_X\otimes\id_{T(Z^*)}).
\]
The universal left integral gives $(H^\ell)^{-1}$ and $s^l$ by the same formulas on the category $\CC^{\mathrm{rev}}$, where it is a universal right integral of $T$.

Consider finally $T=A\otimes(-)$ on finite-dimensional vector spaces, for a finite-dimensional bialgebra $A$, and let $M=\kk$. By naturality, $\kappa=\phi\otimes\id$ for a functional $\phi$, and~\eqref{eq:RightIntData} says that $(\phi\otimes\id_A)\Delta_A=u_A\,\phi$, while $\Lambda$ is a left integral element with $\phi(\Lambda)=1$. By part~(ii) of the theorem, a finite-dimensional bialgebra with such a pair $(\phi,\Lambda)$ is a Hopf algebra. Conversely, every finite-dimensional Hopf algebra $A$ has such a pair, by the construction above with $M=\kk$: the monad $T$ is a Hopf monad by the proof of Corollary~\ref{cor:ClassicalLS} and integral by Remark~\ref{rem:IntBimonadEx}, and $W$ is a line. The inverse of $H^r_{\kk,\kk}$ sends $1\otimes a$ to $a_{(2)}\otimes S^{-1}(a_{(1)})$, where $S$ is the antipode of $A$, and $G_{\kk,\kk}$ sends it to $a_{(2)}\otimes\phi(a_{(1)}\Lambda_{(1)})\Lambda_{(2)}$. Applying $\varepsilon_A$ to the first factor, we obtain $S^{-1}(a)=\phi(a\Lambda_{(1)})\Lambda_{(2)}$. Similar antipode formulas appear in~\cite[Eq.~(57)]{JFR25}, for bialgebras in a braided monoidal category, and in the proof of~\cite[Thm.~4.16]{BFVV21}, for enriched Hopf categories.

The universal left integral detects the Frobenius property of $U$ at the unit.

\begin{corollary}\label{cor:RelativeFrobenius}
Let $T$ be an integral Hopf monad on a rigid monoidal category $\CC$. The following conditions are equivalent.
\begin{enumerate}
\item The monad $T$ is of Frobenius type.
\item The functor $U$ is Frobenius.
\item $K^\ell(\unit)\cong\unit$.
\end{enumerate}
\end{corollary}

\begin{proof}
If $T$ is of Frobenius type, then $U\dashv F$ by Street's characterization, so $U$ is Frobenius. Suppose next that $U$ is Frobenius, that is, $U\dashv F$, and let $J$ be a quasi-inverse of $K^\ell$. By Theorem~\ref{thm:IntegralPairings}, $JU$ is also a left adjoint of $F$, so $JU\cong U$. At the unit this gives $J(\unit)\cong\unit$, and hence $K^\ell(\unit)\cong\unit$. Suppose finally that $K^\ell(\unit)\cong\unit$. Then $W\cong\unit$ in Lemma~\ref{lem:RightIntLine}, so there is a natural isomorphism $t\colon K^\ell\Rightarrow\id$, and $t\lambda^\ell\colon T\Rightarrow\id$ is again a universal left integral. By Theorem~\ref{thm:IntegralPairings} with $J=\id$, this left integral is the counit of an adjunction $U\dashv F$ and hence, by Street's characterization, of a Frobenius structure on $T$.
\end{proof}

The monoidal structure of the free functor also detects when $U$ is Frobenius. One half of the proof does not involve a monad, and we give it first. Let $G\colon\mathcal D\to\CC$ be a strong monoidal functor from a rigid monoidal category, and let $L$ be a left adjoint of $G$ that is also a right adjoint of $G$. We claim that $L$ is a Frobenius monoidal functor for the comonoidal structure induced by $L\dashv G$ and the monoidal structure induced by some adjunction $G\dashv L$. Let $\mathcal D$ act on $\CC$ on the left through $G$, so that $G$ is a left $\mathcal D$-module functor with the structure $(G^{(2)})^{-1}$. Since $\mathcal D$ is rigid, the left projection formula holds for right adjoints of $G$ by~\cite[Cor.~3.20]{FLP26proj}, and for left adjoints by the right projection formula for the opposite categories, whose tensor product is reversed. In particular, the left projection formula morphism $\pi_{A,X}\colon L(G(A)\otimes X)\to A\otimes L(X)$ of $L\dashv G$ is invertible, and with this structure on $L$ the adjunction $L\dashv G$ is one of module functors~\cite[Eq.~(3.3) and Lem.~3.15(2)]{FLP25}. An adjoint of a $\mathcal D$-module functor is again a $\mathcal D$-module functor~\cite[\S 2.2]{Shi17b}, so there is an adjunction $G\dashv L$ of module functors for the structure $\pi$ on $L$ and some structure $\tau_{A,B}\colon G(A\otimes B)\to G(A)\otimes G(B)$ on $G$. By the associativity axiom of $\tau$ at $(A,B,\unit)$, the maps $(\id_{G(A)}\otimes(G^{(0)})^{-1})\tau_{A,\unit}$ form an isomorphism of module functors from $(G,\tau)$ to $(G,(G^{(2)})^{-1})$, and we transport the adjunction along it.

Now $L\dashv G$ and $G\dashv L$ are adjunctions of module functors for the same structures $\pi$ and $(G^{(2)})^{-1}$. By the left-sided version of~\cite[Thm.~3.16]{FLP25}, the left projection formula morphisms of the two adjunctions are mutually inverse, and by~\cite[Cor.~3.26]{FLP25}, $L$ is a Frobenius monoidal functor, as claimed.

\begin{proposition}\label{prop:FreeFrobeniusMonoidal}
Let $T$ be a bimonad on a rigid monoidal category. The free functor $F$ admits a Frobenius monoidal structure if and only if $T$ is a Hopf monad and $U$ is Frobenius.
\end{proposition}

\begin{proof}
Suppose first that $F$ admits a Frobenius monoidal structure. Frobenius monoidal functors preserve duals~\cite[Thm.~2]{DP08}, so every free module $A$ has a left and a right dual in $\mathcal B$. By Lemma~\ref{lem:DualHopfOperator}, the Hopf operators $h^r_{A,X}$ and $h^\ell_{X,A}$ are invertible for these $A$. For $A=F(Y)$ they are the fusion operators $H^r_{Y,X}$ and $H^\ell_{X,Y}$. Hence $T$ is a Hopf monad by Lemma~\ref{lem:HopfFusion}, and $\mathcal B$ is rigid by Lemma~\ref{lem:EMRigid}\textup{(i)}. The right adjoint of $U$ is $R(X)={}^*F(X^*)$, which is naturally isomorphic to $F(X)$ because $F$ preserves duals. So $U$ is Frobenius.

Conversely, suppose that $T$ is a Hopf monad and that $U$ is Frobenius. Then $\mathcal B$ is rigid, and $F$ is a left and a right adjoint of the strict monoidal functor $U$. By the claim above for $G=U$ and $L=F$, the functor $F$ admits a Frobenius monoidal structure.
\end{proof}

The same claim answers a question in the literature. For a tensor functor between tensor categories that has a right adjoint, the left and right adjoints are isomorphic if the right one admits a Frobenius monoidal structure, and the converse holds if the right adjoint is exact and faithful~\cite[Prop.~3.7]{JY26}. Proposition~3.18 of the same paper records the case of adjoints isomorphic as bimodule functors, which follows from~\cite[Thms.~3.17 and~3.18]{FLP25}. The question is whether faithfulness can be dropped in the converse~\cite[Question~3.8]{JY26}. The answer is affirmative for a suitable isomorphism between the two adjoints, and it gives an equivalence for all rigid monoidal categories.

\begin{corollary}\label{cor:FrobeniusRightAdjoint}
Let $G\colon\mathcal D\to\CC$ be a strong monoidal functor between rigid monoidal categories, with a left adjoint $L_G$ and a right adjoint $R_G$. Then $R_G$ admits a Frobenius monoidal structure if and only if $L_G\cong R_G$. In this case, there is an isomorphism $\varphi\colon L_G\Rightarrow R_G$ such that the monoidal structure of $R_G$ induced by $G\dashv R_G$, together with the comonoidal structure transported along $\varphi$ from the one of $L_G$ induced by $L_G\dashv G$, makes $R_G$ a Frobenius monoidal functor. In particular, this equivalence holds for every $\kk$-linear exact strong monoidal functor between finite tensor categories over $\kk$, with no faithfulness assumption on $R_G$.
\end{corollary}

\begin{proof}
Suppose first that $R_G$ admits a Frobenius monoidal structure. As in the proof of~\cite[Prop.~3.7(i)]{JY26}, we compare the two adjoints by duality. Since $G$ preserves duals, the computation of the right adjoint of $U$ in Subsection~\ref{sec:relative} applies to $G$ and gives $R_G(X)\cong{}^*L_G(X^*)$, that is, $L_G(X^*)\cong R_G(X)^*$, naturally in $X$. Frobenius monoidal functors preserve duals~\cite[Thm.~2]{DP08}, so $R_G(X)^*\cong R_G(X^*)$, and this isomorphism is natural in $X$ because the structure morphisms of $R_G$ are natural. Since right duality is an equivalence, $L_G\cong R_G$.

Conversely, suppose that $L_G\cong R_G$, so that $L_G$ is also a right adjoint of $G$. By the claim before Proposition~\ref{prop:FreeFrobeniusMonoidal}, $L_G$ is a Frobenius monoidal functor for the comonoidal structure induced by $L_G\dashv G$ and the monoidal structure induced by some adjunction $G\dashv L_G$. By the uniqueness of right adjoints, there is an isomorphism $\varphi\colon L_G\Rightarrow R_G$ that takes this adjunction to the given adjunction $G\dashv R_G$, and hence the monoidal structure of $L_G$ to the one of $R_G$ induced by $G\dashv R_G$. Transporting the comonoidal structure along $\varphi$ as well, we obtain the Frobenius monoidal structure on $R_G$ of the statement. For the last assertion, finite tensor categories are rigid, and a $\kk$-linear exact functor between them has both adjoints.
\end{proof}

An arbitrary isomorphism $L_G\cong R_G$ need not suffice. For the identity functor of $\Vec^{C_2}_{\mathrm{fd}}$ with $C_2=\{e,g\}$, take the isomorphism that is the identity in degree $e$ and multiplication by a scalar $a\ne0$ in degree $g$. The transported comonoidal structure is multiplication by $a^2$ on the product of two lines of degree $g$ and the identity if one of the two lines has degree $e$, so the Frobenius compatibility at three lines of degree $g$ holds only if $a^2=1$, which fails for $a=2$ over $\mathbb{Q}$. For symmetric monoidal functors between rigid symmetric monoidal enriched categories, a Frobenius monoidal structure on the right adjoint, twisted by an invertible object $d$, is constructed from a $d$-orientation, which determines a natural isomorphism of degree $-d$ between the two adjoints~\cite[Def.~4.4 and Thm.~4.6]{MP26}; at trivial twist, its existence is a symmetric case of the equivalence above.

We now give an integral Hopf monad for which $K^\ell(\unit)\not\cong\unit$.

\begin{example}\label{ex:OddIntegralLine}
Over a field of characteristic different from $2$, take finite-dimensional super vector spaces with even maps and the Hopf algebra object $H=\bigwedge(x)$ on an odd primitive generator. The Hopf monad $T=H\otimes(-)$ is exact and conservative, so it is integral, and its module category is a finite tensor category. Put $L=\kk x$ and let $p_X$ be the projection of $T(X)$ onto $L\otimes X$. On $1\otimes X$ the two integral identities hold for every map. On $x\otimes X$ they say that an integral vanishes on $1\otimes X$, because $x$ is primitive. Thus $p$ is a universal integral on both sides, in agreement with~\cite[Ex.~3.1]{BKLT00}. The value of its target at the unit is the odd line, so $T$, which is the monad of~\cite[Ex.~5.6]{Bal17}, is not of Frobenius type by Corollary~\ref{cor:RelativeFrobenius}.

The target is not trivial, although $T$ has a natural transformation with the formal properties of a norm. Let $\nu\colon\id\Rightarrow T$ send an even vector $v$ to $1\otimes v$ and an odd one to zero. Then $T_{(0)}\nu_{\unit}=1$ and $m(fT)\nu=(T_{(0)} f_{\unit})\nu$ for every natural transformation $f\colon\id\Rightarrow T$, a categorical form of the two conditions that define a norm in Subsection~\ref{sec:norms}. Indeed, every object is a sum of even and odd lines, which $L\otimes(-)$ interchanges, so the component of $f$ in the summand $L\otimes(-)$ of $T$ vanishes. The component in $\kk1\otimes(-)\cong\id$ is a scalar on each parity, equal to $T_{(0)}f_{\unit}$ on the even part, which contains the image of $\nu$. However, $p\nu=0$, in contrast with the norms over a field.

The criterion of Theorem~\ref{thm:TwistedCointegral} holds here, but only with a nontrivial object $M$. There is no nonzero cointegral, because the even part of $T(\unit)=H$ is $\kk1$ and $x\cdot1=x\ne0$. Now let $M=\kk m$ be the odd line. The element $x\otimes m$ of $T(M)$ is even, and $x$ acts on it by zero, so $1\mapsto x\otimes m$ defines a module map $\Lambda_M\colon\unit\to F(M)$. Let $P$ be the sum of the even and the odd simple lines, with homogeneous basis $(p_i)$, and let $(p^i)$ be the dual basis of ${}^*P$. Since $x$ is primitive, the left copairing of $\Lambda_M$ at $P$ is the sum over $i$ of $(x\otimes p_i)\otimes(1\otimes p^i\otimes m)$ and $(-1)^{|p_i|}(1\otimes p_i)\otimes(x\otimes p^i\otimes m)$, where the sign comes from moving $x$ past $p_i$. It pairs homogeneous bases of $T(P)$ and $T({}^*P\otimes M)$ up to signs, so it is perfect, and $\Lambda_M$ is nondegenerate by Proposition~\ref{prop:OneGenerator}.
\end{example}

\subsection{Examples and limits}\label{sec:examples}

In this subsection $\CC$ is a finite tensor category over $\kk$. Actions of finite monoids give a family of bimonads for which the universal integrals, the fusion operators and the copairings can be computed, and the Hopf monads in this family are the ones that come from groups. Let a finite monoid $M$ act on $\CC$ by exact $\kk$-linear strong monoidal endofunctors $E_m$, with coherent monoidal isomorphisms $E_m E_n\cong E_{mn}$ and $E_1\cong\id$. The sum $T=\bigoplus_{m\in M} E_m$ is then a bimonad. Its multiplication and its unit are given by the isomorphisms of the action. Its comonoidal structure maps $E_m(X\otimes Y)$ to the summand $E_m(X)\otimes E_m(Y)$ of $T(X)\otimes T(Y)$ by the inverse of the monoidal constraint of $E_m$, and its counit is the sum of the inverses of the unit constraints $\unit\to E_m(\unit)$. The axioms of a bimonad follow from the coherence of the action and the monoidality of its isomorphisms.

The projection $\lambda\colon T\Rightarrow\id$ onto $E_1\cong\id$ is a universal left integral and a universal right integral. It satisfies both integral identities, by the description of the comonoidal structure. Let $\mu\colon T\Rightarrow K$ be a left integral and let $m\ne1$. On $E_m(X)$, the two sides of~\eqref{eq:int1} take values in the different summands $E_m(\unit)\otimes K(X)$ and $E_1(\unit)\otimes K(X)$ of $T(\unit)\otimes K(X)$, so both are zero. Since $E_m(\unit)\cong\unit$, the component $\mu_X$ vanishes on $E_m(X)$. Hence $\mu$ factors uniquely through $\lambda$. For right integrals we use~\eqref{eq:int2} and the summands $K(X)\otimes E_m(\unit)$ and $K(X)\otimes E_1(\unit)$ in the same way. Under the identifications $E_m(\unit)\cong\unit$, the pairing $\lambda_\unit m_\unit\colon T(T(\unit))\to\unit$ has the matrix $(\delta_{mn,1})_{m,n\in M}$. In a finite monoid a right inverse is a two-sided inverse, so the rank of this matrix is the number of invertible elements of $M$.

The fusion operators $H^\ell_{X,Y}$ and $H^r_{X,Y}$ map the summand with index $(m,n)$ isomorphically onto the summand of $T(X)\otimes T(Y)$ with index $(m,mn)$ and $(mn,m)$, respectively. If $M$ is a group, then $(m,n)\mapsto(m,mn)$ and $(m,n)\mapsto(mn,m)$ are bijections, so both operators are invertible. If some $m\in M$ is not invertible, then the indices $(m,1)$ and $(1,m)$ are not in the images of these maps, so neither operator is invertible, even at $(\unit,\unit)$. Thus $T$ is a Hopf monad if and only if $M$ is a group, or equivalently if and only if the matrix of $\lambda_\unit m_\unit$ is invertible. When $M$ is a group, the sum of the isomorphisms $\unit\cong E_m(\unit)$ is a cointegral $\unit\to T(\unit)$. Its left and right copairings at an object $X$ are the direct sums over $m\in M$ of the left and right coevaluations of $E_m(X)$, so they are perfect.

\begin{example}\label{ex:NonrepresentableAction}
Let $C_2$ act on finite-dimensional $C_3$-graded vector spaces by inversion of the grading. Here $T(\unit)\cong\unit^{\oplus2}$, and $T$ takes a line of degree $1$ to a sum of two lines, of degrees $1$ and $2$. If $T$ were representable, then $T$ would be isomorphic to $A\otimes(-)$ with $A\cong T(\unit)$, and both lines would have degree $1$. Thus $T$ is a nonrepresentable Hopf monad, and it meets condition~(a) of Theorem~\ref{thm:TwistedCointegral} through a cointegral.

Now let $M=C_2\times\{1,z\}$ with $z^2=z$, acting through its first factor. The bimonad $T$ is again nonrepresentable, by the same comparison of degrees. It is not a Hopf monad, because $M$ is not a group; the matrix of $\lambda_\unit m_\unit$ has size four and rank two. By Corollary~\ref{cor:NondegenerateCointegral}, $T$ has no nondegenerate cointegral, as one can also see directly. Since a cointegral is a module map, it is invariant under the action of $(1,z)$, so its components in the summands $E_m(\unit)$ with $m$ invertible in $M$ are zero. Hence its copairing at a projective generator $P$ has no component in $E_m(P)\otimes T({}^*P)$ for these $m$, and it is not perfect.
\end{example}

Trivial universal targets do not imply the existence of an antipode.

\begin{example}\label{ex:IdempotentMonoid}
Let $A=\kk\{1,z\}$ be the bialgebra with $z^2=z$, $\Delta(z)=z\otimes z$ and $\varepsilon_A(z)=1$. It is the bialgebra of~\cite[Ex.~4.5.4]{AMS25} built on the one-dimensional algebra, that is, $\kk\times\kk$ with $z=(0,1)$. Take the bimonad $T=A\otimes(-)$ on finite-dimensional vector spaces. Tensoring with $A$ reflects isomorphisms and preserves all equalizers, so $T$ is integral. It is the bimonad of the monoid $\{1,z\}$ acting by identity functors. Hence $\ell\otimes\id$, for the coefficient $\ell$ of $1$, is a universal integral on both sides, and we can take both integral targets to be the identity. The one-dimensional $A$-module on which $z$ acts by zero has neither dual. Indeed, $z$ acts by zero on both tensor products with it and by the identity on the unit module, so every $A$-linear evaluation into the unit vanishes. By Lemma~\ref{lem:EMRigid}\textup{(i)}, $T$ has neither antipode.

The algebra $A$ is nevertheless Frobenius. The functional with value $1$ on the orthogonal idempotents $z$ and $1-z$ has a nondegenerate multiplication pairing, so the underlying monad is Frobenius by Street's characterization. Every integral functional on $A$ vanishes at $z$, so its multiplication pairing is degenerate on the ideal $\kk z$. The element $N=z$ is a left integral element with $\varepsilon_A(N)=1$ and $\ell(N)=0$. Its form $(p,q)\mapsto p(z)q(z)$ on $A^*$ is degenerate, so the nondegeneracy condition in Corollary~\ref{cor:ClassicalLS} cannot be omitted.
\end{example}

Trivial universal targets thus do not detect the missing antipodes, whereas the criterion for bialgebras of~\cite[Prop.~2.4.1]{AMS25} does. Let $A^+=\ker\varepsilon_A=\kk(z-1)$ and let $A\oslash A$ be the quotient of $A\otimes A$ by $(A\otimes A)A^+$, for the diagonal right action of $A$~\cite[Notation~2.3.8]{AMS25}. Since $\Delta(z)=z\otimes z$ and $\varepsilon_A(z)=1$, one has $x\oslash y=xz\oslash yz$ for all $x,y\in A$, so $1\oslash 1=z\oslash 1$ and the map $i_A\colon A\to A\oslash A$, $a\mapsto a\oslash 1$, is not injective. By this criterion, $A$ has no anti-multiplicative and anti-comultiplicative right antipode, and its coinvariant functor on right Hopf modules is not Frobenius.

\appendix
\section{A left Hopf monad that is not a Hopf monad}\label{sec:Counterexample}

In this appendix we prove Theorem~\ref{thm:Counterexample}. We first construct a category $\CC$ without direct sums, and at the end we complete it under finite direct sums and split idempotents. The nonzero objects of $\CC$ are crossingless matchings in a strip, each with an integer weight. The left and the right dual of a diagram differ by a translation, so the diagrams that are trivial to the left of a fixed point are closed under left duals, but not under right duals. These diagrams, with weight zero, form the category $\CC^T$, so $T$ is not a Hopf monad. Every object of $\CC$ has a universal morphism to an object of $\CC^T$, and this gives $F$. To obtain a left adjoint of $F$, we add morphisms that raise the weight by one. Then some object $M$ of weight $-1$ satisfies $F(M)=\unit$, and $M\otimes(-)$ is left adjoint to $F$. In this appendix we write $xy$ for $x\otimes y$, also for morphisms, and we write composites of morphisms with $\circ$.

\subsection{Matchings of a disk}\label{ssec:Matchings}

Let $n\ge1$. A \emph{matching} on a disk with $2n$ marked boundary points, numbered clockwise modulo $2n$, consists of disjoint arcs that join the marked points in pairs, and possibly of disjoint circles, up to isotopy. It is \emph{reduced} if it has no circle. For matchings $X$ and $Y$ on the same points, we glue the disk of $X$ along its boundary to a second disk that carries $Y$, so that the point $p$ of $Y$ meets the point $p+1$ of $X$. We put $\mu(X,Y)=1$ if the resulting curve on the sphere is connected, and $\mu(X,Y)=0$ otherwise. If $\mu(X,Y)=1$, then $X$ and $Y$ are reduced.

Let $i$ be an integer. The following operations change the number of points, and we read the number of a point modulo the number of points of its own disk. For a matching $X$ on $2n\ge4$ points, let $\cap_iX$ be the matching that we obtain if we join the points $i$ and $i+1$ outside the disk and forget them; the points $i+2,\dots,i+2n-1$ of $X$ become the points $i,\dots,i+2n-3$ of $\cap_iX$. For a matching $Y$ on $2n$ points, let $\cup_iY$ be the matching that we obtain if we add an arc next to the boundary, with the ends $i-1$ and $i$; the points $i-1,\dots,i+2n-2$ of $Y$ become the points $i+1,\dots,i+2n$ of $\cup_iY$. When we glue $\cup_iY$ to $X$, the new arc joins the points $i$ and $i+1$ of $X$, and the other points still meet with a shift by one. This proves the first of the equalities
\begin{equation}\label{eq:CapCup}
 \mu(X,\cup_iY)=\mu(\cap_iX,Y),\qquad \mu(\cup_iX,Y)=\mu(X,\cap_{i-2}Y),\qquad \mu(\cup_iX,\cup_iY)=\mu(X,Y).
\end{equation}
The second one is proved in the same way, and the third one follows from the first and from $\cap_i\cup_iX=X$. A reduced matching with $n\ge2$ has an arc that joins two neighboring points, so it is of the form $\cup_iY$. By induction, $\mu(X,X)=1$ if $X$ is reduced.

Let $h$ be a hexagon in the interior of the disk that meets $X$ in three disjoint arcs, and let $0,\dots,5$ be its vertices in clockwise order. If these arcs join $0$ with $5$, $1$ with $4$ and $2$ with $3$, then the \emph{move} at $h$ replaces them by arcs that join $0$ with $1$, $2$ with $5$ and $3$ with $4$:
\[
 \diag{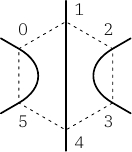}\quad\longrightarrow\quad\diag{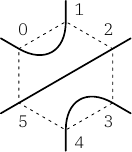}
\]
So a move turns the inside of $h$ by one step clockwise. It may create circles, and its result may again be $X$. A \emph{path} $X_0\to X_1\to\cdots\to X_m$ is a sequence of $m\ge0$ moves. It is \emph{good} if $\mu(X_0,X_j)=1$ for all $j$.

\begin{lemma}\label{lem:Hexagons}
Let $X$ and $Y$ be matchings on the same points.
\begin{enumerate}
\item[\textup{(i)}] Let $Y'$ and $Y''$ be the results of moves of $Y$ at two disjoint hexagons, and let $Y'''$ be the result of both moves. If $\mu(X,Y)=\mu(X,Y')=\mu(X,Y''')=1$, then $\mu(X,Y'')=1$.
\item[\textup{(ii)}] Let $X\to X'$ and $Y\to Y'$ be moves such that $\mu(X',Y)=\mu(X,Y')=1$. Then $\mu(X,Y)=1$ if and only if $\mu(X',Y')=1$.
\end{enumerate}
\end{lemma}

\begin{proof}
In both parts the four curves that we obtain by gluing lie on a sphere and agree outside two disjoint hexagons $A$ and $B$. We orient the sphere so that the points of $Y$ are numbered clockwise around the disk of $Y$. Then the points of $X$ are numbered counterclockwise around the disk of $X$. For $s,t\in\mathbb Z/3$ let $\delta(s,t)$ be $1$ if the curve is connected after $s$ clockwise steps in $A$ and $t$ clockwise steps in $B$, and $0$ otherwise. In~(i) the matchings $Y,Y',Y'',Y'''$ belong to $(0,0),(1,0),(0,1),(1,1)$. In~(ii) we take $A$ in the disk of $X$, where a move is a counterclockwise step, so $(X,Y),(X',Y),(X,Y'),(X',Y')$ belong to $(0,0),(-1,0),(0,1),(-1,1)$. In~(i), and in each direction of~(ii), we know that $\delta=1$ at three of these pairs, and we must prove it at the fourth one. The three pairs have different sums $s+t$, and the four pairs form a set $\{s,s'\}\times\{t,t'\}$. So it suffices to show that $\delta(s,t)=\alpha(s)\beta(t)$ for some functions $\alpha$ and $\beta$ with values in $\{0,1\}$, or that for some $c\in\mathbb Z/3$ we have $\delta(s,t)=0$ whenever $s+t=c$.

If there is a circle outside $A\cup B$, then $\delta=0$. Otherwise the curve consists, outside $A\cup B$, of disjoint arcs in an annulus. The number $r$ of arcs from $A$ to $B$ is even. If $r=0$, then $\delta=0$. If $r=2$, then the arcs in $A$ and the outer arcs from $A$ to $A$ form an arc between the two vertices that are joined to $B$, and possibly circles. The same holds for $B$, so $\delta$ is a product as above. Let $r=4$. The only outer arc from $A$ to $A$ joins two neighboring vertices of $A$, because the other vertices are joined to $B$. Let these be $0$ and $1$. One state of $A$ joins them and gives a circle. The other two states, with the arcs $05,14,23$ and $12,03,45$, both connect $2$ with $3$ and $4$ with $5$. The same holds for $B$, so $\delta$ is a product again. Finally, let $r=6$. As $A$ and $B$ face each other, the outer arcs join the vertex $v$ of $A$ to the vertex $e-v$ of $B$ for some $e\in\mathbb Z/6$, when we number the vertices so that the arcs of the state $(0,0)$ are $05,14,23$ in both hexagons. After $s$ steps, the arcs in $A$ join $v$ to $5+2s-v$, and after $t$ steps, the arcs in $B$ and the outer arcs join the vertex $v$ of $A$ to the vertex $2e-5-2t-v$ of $A$. If $s+t\equiv e-5$ modulo $3$, then these connections agree, the curve has three components, and $\delta(s,t)=0$.
\end{proof}

The lemma lets us use good paths as the nonzero morphisms of a category of reduced matchings.

\begin{proposition}\label{prop:Matchings}
Let $n\ge1$. The following hold for matchings on $2n$ points.
\begin{enumerate}
\item[\textup{(i)}] For a path $X_0\to\cdots\to X_m$ the following conditions are equivalent: \textup{(a)}~the path is good; \textup{(b)}~$\mu(X_i,X_j)=1$ for all $i\le j$; \textup{(c)}~$\mu(X_i,X_m)=1$ for all $i$.
\item[\textup{(ii)}] There is a category $\mathcal M_n$ whose objects are the reduced matchings on $2n$ points and a zero object, with exactly one nonzero morphism $X\to Y$ if $\mu(X,Y)=1$ and none otherwise. Every nonzero morphism is given by a good path. The composite of the morphisms given by two good paths is given by the composed path, where a path that is not good gives the zero morphism.
\item[\textup{(iii)}] If we read a matching with a circle as the zero object, then the operations $\cup_i$ and $\cap_i$ extend to functors $\mathcal M_n\to\mathcal M_{n+1}$ and, for $n\ge2$, $\mathcal M_n\to\mathcal M_{n-1}$, which send the morphism given by a path to the morphism given by the image of the path. The functor $\cup_i$ is fully faithful.
\end{enumerate}
\end{proposition}

\begin{proof}
\emph{Part~\textup{(i)}.} Let the path be good and $m\ge1$. Then $X_1$ is reduced, so $\mu(X_1,X_1)=1$. If $\mu(X_1,X_j)=1$ with $1\le j<m$, then Lemma~\ref{lem:Hexagons}(ii) for the moves $X_0\to X_1$ and $X_j\to X_{j+1}$ gives $\mu(X_1,X_{j+1})=1$. So $X_1\to\cdots\to X_m$ is good, and induction gives \textup{(b)}, which contains~\textup{(c)}. If \textup{(c)} holds, then $X_{m-1}$ is reduced, so $\mu(X_{m-1},X_{m-1})=1$, and the same lemma for the moves $X_i\to X_{i+1}$ and $X_{m-1}\to X_m$ gives $\mu(X_i,X_{m-1})=1$ for $i=m-2,\dots,0$, in this order. By induction the path is good.

\emph{Part~\textup{(ii)}.} Let $\mu(X,Y)=1$. We construct a good path from $X$ to $Y$. If $n=1$, then $X=Y$. If $n\ge2$, let $Y=\cup_iY'$. Then $\mu(\cap_iX,Y')=1$, and by induction there is a good path $\cap_iX=Y_0\to\cdots\to Y_m=Y'$. For every matching $X$ on $2n\ge4$ points there is a move $\eta_X\colon X\to\cup_i\cap_iX$ at a hexagon next to the boundary. It meets $X$ in pieces of the strands that end at $i-1$, $i$ and $i+1$, and its vertices $0$, $1$ and $2$ lie next to these points. The path $X\to\cup_iY_0\to\cdots\to\cup_iY_m$ is good, because $\mu(X,\cup_iY_j)=\mu(\cap_iX,Y_j)=1$. Now let good paths $f$ from $X$ to $Y$ and $g$ from $Y$ to $Z$ be given. By definition, the composed path is good if and only if $\mu(X,-)=1$ at all terms of $g$, and by~(i) if and only if $\mu(-,Z)=1$ at all terms of $f$. So this property does not depend on the choice of $f$ or $g$, and the composite is well defined. By~(i), every part of a good path is good. So, for three nonzero morphisms, each of the two bracketed composites is nonzero if and only if the composed path of the three is good, and the composition is associative. The path with the single term $X$ gives the identity of $X$.

\emph{Part~\textup{(iii)}.} For $\cup_i$ the claims hold by the last equality in~\eqref{eq:CapCup}. For $\cap_i$ let $f$ be a path $X_0\to\cdots\to X_m$ with $X_0$ reduced. By~\eqref{eq:CapCup}, the path $\cap_iX_0\to\cdots\to\cap_iX_m$ is good if and only if $X_0\to\cup_i\cap_iX_0\to\cdots\to\cup_i\cap_iX_m$ is good. The hexagons of the moves of $f$ lie in the interior of the disk, so after isotopies that fix the boundary all $X_j$ agree in a collar of the boundary. We take the hexagon of the first move $\eta_{X_0}$ in this collar, so it is disjoint from the hexagons of $f$. By $m$ applications of Lemma~\ref{lem:Hexagons}(i), the last path is good if and only if $X_0\to\cdots\to X_m\to\cup_i\cap_iX_m$ is good, that is, if and only if $f$ is good and the composite of its morphism with the one given by $\eta_{X_m}$ is not zero. So the image of a morphism is well defined, and the image of a path that is not good is not good. Hence $\cap_i$ is a functor.
\end{proof}

\subsection{Diagrams in a strip}\label{ssec:Strip}

Let $\mathcal A$ be the following category. Its nonzero objects are the crossingless matchings, without circles, of a lower and an upper copy of $\mathbb Z$ in a horizontal strip for which there is an integer $d$ such that the lower point $s$ is joined to the upper point $s$ if $s$ is small enough, and to the upper point $s+d$ if $s$ is large enough. We call them \emph{diagrams}. For two diagrams with the same $d$, let $L$ be small and $R$ large. We cut the strip along two curves between common strands, so that the middle part contains the lower points $L,\dots,R$ and the upper points $L,\dots,R+d$. We call this part a \emph{rectangle}. The two diagrams agree outside it, and inside it they are reduced matchings of a disk, whose points we number clockwise so that the upper point $s$ has the number $s$. The morphisms between the two diagrams are the morphisms between these matchings. A larger rectangle adds arcs by operations $\cup_i$, so by Proposition~\ref{prop:Matchings}(iii) the morphisms and their composites do not depend on the rectangle. There are no nonzero morphisms between diagrams with different $d$. The product $xy$ is the diagram with $x$ above $y$, and it is the zero object if a circle appears. The unit $\unit$ consists of vertical lines.

Let $Z_i$ be the diagram that joins the upper points $i$ and $i+1$ and has no other arc with two upper or two lower ends, and let $W_i$ be its reflection in a horizontal line:
\[
 Z_i=\diag{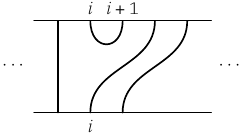}\qquad\qquad W_i=\diag{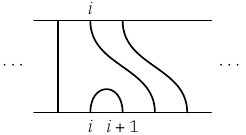}
\]
Then
\[
 W_iZ_i=0,\qquad W_iZ_{i+1}=\unit=W_{i+1}Z_i .
\]
If a diagram $x$ has an arc with two upper ends, then one such arc joins neighboring points $i$ and $i+1$, and $x=Z_ix'$ for a diagram $x'$. If $x$ has an arc with two lower ends, then $x=x'W_i$ for some $i$ and $x'$. If it has neither, then $x=\unit$. So every diagram is a finite product of diagrams $Z_i$ and $W_i$. We have $Z_ix=\cup_{i+1}x$ and $W_ix=\cap_ix$ in the numbering above, and the products $xW_i$ and $xZ_i$ are also given by operations $\cup_j$ and $\cap_j$. By Proposition~\ref{prop:Matchings}(iii), the products with a fixed diagram, from above and from below, are functors, and they are given on paths by the products of diagrams. If $f$ is a path from $x$ to $x'$ and $g$ is a path from $y$ to $y'$, then the paths $xy\to x'y\to x'y'$ and $xy\to xy'\to x'y'$ that $f$ and $g$ give differ by exchanges of moves at disjoint hexagons. By Lemma~\ref{lem:Hexagons}(i), either both are good or neither is. So the product is a bifunctor, and $\mathcal A$ is a strict monoidal category. We pass to the $\kk$-linear category with the same objects in which the nonzero morphisms between two diagrams form a basis, and we denote it by $\mathcal A$ too. It is monoidal, its morphism spaces between diagrams have dimension at most one, and $\End_{\mathcal A}(\unit)=\kk$. The translation $J$ of diagrams by one step to the right is a strict monoidal automorphism of $\mathcal A$.

\begin{lemma}\label{lem:StripDuals}
The category $\mathcal A$ is rigid. If $\bar x$ is the reflection of a diagram $x$ in a horizontal line, then ${}^*x=J\bar x$ and $x^*=J^{-1}\bar x$. In particular ${}^*Z_i=W_{i+1}$ and ${}^*W_i=Z_{i+1}$.
\end{lemma}

\begin{proof}
Every diagram is a product of diagrams $Z_i$ and $W_i$, and the duals and the reflection reverse the order of a product. So it suffices to prove the last two equalities. The definition of a move gives a move
\[
 \eta\colon\unit=\diag{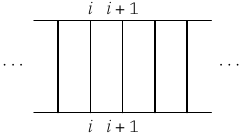}\quad\longrightarrow\quad\diag{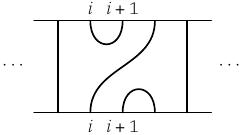}=Z_iW_{i+1}
\]
and a move $\varepsilon\colon Z_{i+1}W_i\to\unit$ at the same three strands. They give nonzero morphisms, because $\mu(\unit,Z_iW_{i+1})=\mu(W_{i+1},W_{i+1})=1$ and $\mu(Z_{i+1}W_i,\unit)=\mu(W_i,W_i)=1$ by~\eqref{eq:CapCup}. We take $\eta$ and the identity of $W_{i+1}Z_i=\unit$ as coevaluation and evaluation for $Z_i$, and the identity of $\unit=W_iZ_{i+1}$ and $\varepsilon$ for $W_i$. Each composite in the four triangle identities is given by one move from a diagram to itself. This path is good, so it gives the identity. The formula for $x^*$ follows from the one for ${}^*x$.
\end{proof}

For $i\in\mathbb Z$ let $\mathcal A_i$ be the full subcategory of $\mathcal A$ on the zero object and the diagrams in which the lower point $s$ is joined to the upper point $s$ for all $s<i$. Then $J\mathcal A_i=\mathcal A_{i+1}\subset\mathcal A_i$, and $\mathcal A$ is the union of these subcategories. Each $\mathcal A_i$ is closed under products, and under left duals by Lemma~\ref{lem:StripDuals}. Put $z_i=Z_{i+1}Z_i$ and $w_i=W_iW_{i+1}$, two diagrams in $\mathcal A_i$ with ${}^*z_i=w_{i+1}$ and ${}^*w_i=z_{i+1}$. The arcs of $z_i$ with two upper ends join $i$ with $i+3$ and $i+1$ with $i+2$. Planar isotopy gives $w_iz_j=\unit$ for $j\in\{i-2,i-1,i+1,i+2\}$, and
\begin{equation}\label{eq:Slide}
 z_i\,x=(J^4x)\,z_i,\qquad x\,w_i=w_i\,(J^4x)
\end{equation}
for all diagrams $x$ in $\mathcal A_i$. These equalities also hold for the morphisms $x$ of $\mathcal A_i$, because each nonzero one is a multiple of one given by a path in a rectangle that contains only points $s\ge i$.

\begin{lemma}\label{lem:StripReflection}
Let $i\in\mathbb Z$, and put $f_i(y)=w_{i+1}(J^4y)z_i$ for $y\in\mathcal A_{i-2}$.
\begin{enumerate}
\item[\textup{(i)}] The functor $f_i\colon\mathcal A_{i-2}\to\mathcal A_i$ is left adjoint to the inclusion, and $f_i(z_{i-2})=z_i$.
\item[\textup{(ii)}] For $e\in\mathcal A_i$ there is an isomorphism $\Hom_{\mathcal A}(e,f_i(y))\cong\Hom_{\mathcal A}(z_{i-2}w_{i-2}e,y)$, natural in $y\in\mathcal A_{i-2}$.
\item[\textup{(iii)}] The functor $z_i\otimes(-)$ is fully faithful on $\mathcal A_i$.
\end{enumerate}
\end{lemma}

\begin{proof}
We may assume that $i=0$.

\emph{Part~\textup{(iii)}.} The functors $P(q)=(J^2q)z_0$ and $Q(q)=w_0(J^2q)$ from $\mathcal A_0$ to itself are inverse to each other, because $QP(q)=w_0(J^4q)z_2=q\,w_0z_2=q$ and $PQ(q)=w_2(J^4q)z_0=w_2z_0\,q=q$ by~\eqref{eq:Slide}. Since $z_0q=P(J^2q)$, this proves the claim.

\emph{Part~\textup{(i)}.} For $y\in\mathcal A_{-2}$ and $b\in\mathcal A_0$ we have $J^2y\in\mathcal A_0$ and ${}^*z_0=w_1$, so
\[
 \Hom_{\mathcal A}(f_0(y),b)\cong\Hom_{\mathcal A}((J^4y)z_0,z_0b)=\Hom_{\mathcal A}(P(J^2y),P(J^2b))\cong\Hom_{\mathcal A}(y,b),
\]
and $f_0(z_{-2})=w_1z_2z_0=z_0$.

\emph{Part~\textup{(ii)}.} We use ${}^*w_1=z_2$ and $w_0z_4=z_0w_0$ and obtain
\[
 \Hom_{\mathcal A}(e,f_0(y))\cong\Hom_{\mathcal A}(z_2e,P(J^2y))\cong\Hom_{\mathcal A}(w_0z_4(J^2e),J^2y)\cong\Hom_{\mathcal A}(z_{-2}w_{-2}e,y).\qedhere
\]
\end{proof}

\subsection{The category and the monad}\label{ssec:CounterMonad}

By Lemma~\ref{lem:StripReflection}(i), the unit of the adjunction at $z_{i-2}$ is a nonzero morphism $z_{i-2}\to z_i$. Let $\eta_i$ be the element of the basis of $\Hom_{\mathcal A}(z_{i-2},z_i)$, which is a nonzero multiple of this unit. Then $J\eta_i=\eta_{i+1}$. The diagrams $z_{i-2}$ and $z_i$ agree outside the rectangle with the upper points $i-2,\dots,i+3$ and the lower points $i-2$ and $i-1$. So $\eta_i$ is given by a path of diagrams in which every lower point $s\ge i$ is joined to the upper point $s+4$, and planar isotopy gives $\eta_iu=(J^4u)\eta_i$ for $u$ in $\mathcal A_i$. For $q,r\in\mathcal A_i$, composition with $\eta_iq$ is a bijection $\Hom_{\mathcal A}(z_iq,r)\to\Hom_{\mathcal A}(z_{i-2}q,r)$, because by duality it is composition with $\eta_i$ on morphisms into $r\,{}^*q\in\mathcal A_i$, which is bijective by the universal property of the unit. For $q,r\in\mathcal A$ we define
\[
 N(q,r)=\operatorname*{colim}_{k\to\infty}\Hom_{\mathcal A}(z_{-2k}q,r),
\]
where the transition maps are the compositions with $\eta_{-2k}q$. So $N(q,r)=\Hom_{\mathcal A}(z_{-2k}q,r)$ if $q,r\in\mathcal A_{-2k}$. Morphisms $u\colon q'\to q$ and $v\colon r\to r'$ act on an element of $N(q,r)$ given by $g\colon z_{-2k}q\to r$, with $k$ large, by $v\circ g\circ(z_{-2k}u)$.

The objects of $\CC$ are a zero object and the pairs $[i,x]$ of an integer $i$, the \emph{weight}, and a diagram $x$. We put
\[
 \Hom_\CC([i,x],[i,y])=\Hom_{\mathcal A}(x,y),\qquad \Hom_\CC([i,x],[i+1,y])=N(x,y),
\]
and all other morphism spaces are zero. We call the elements of $N(x,y)$ \emph{jumps}. The composites with one jump are given by the two actions above, and the composite of two jumps is zero. The tensor product is $[i,x][j,y]=[i+j,(J^{4j}x)y]$ on objects, where $[i,0]$ is the zero object. For morphisms $u\colon x\to x'$ and $v\colon y\to y'$ of $\mathcal A$ and jumps $g\colon z_{-2k}x\to x'$ and $h\colon z_{-2k}y\to y'$, where the source of the second factor has weight $j$, we put
\begin{align*}
 u\otimes v&=(J^{4j}u)v, & g\otimes v&=(J^{4j}g)v\colon z_{4j-2k}(J^{4j}x)y\to(J^{4j}x')y',\\
 g\otimes h&=0, & u\otimes h&=(J^{4j+4}u)h\colon z_{-2k}(J^{4j}x)y=(J^{4j+4}x)z_{-2k}y\to(J^{4j+4}x')y',
\end{align*}
for large $k$. This does not depend on $k$, because $J^{4j}\eta_i=\eta_{i+4j}$ and $\eta_iu=(J^4u)\eta_i$ for $u$ in $\mathcal A_i$. The tensor product is a functor. Indeed, if there is a jump in the second factor, then a morphism that precedes it in the first factor moves past $z_{-2k}$ by~\eqref{eq:Slide}. The other cases with one jump follow from the interchange law in $\mathcal A$, and two jumps compose to zero. The tensor product is strictly associative. This is clear without jumps, and with two or more jumps all products are zero. If the second and third factors have weights $l$ and $j$ at the source, then both bracketings of $u\otimes u'\otimes h$ are $(J^{4(j+l+1)}u)(J^{4j+4}u')h$, those of $u\otimes g\otimes v$ are $(J^{4(j+l+1)}u)(J^{4j}g)v$, and those of $g\otimes u\otimes v$ are $(J^{4(j+l)}g)(J^{4j}u)v$. So $\CC$ is a strict $\kk$-linear monoidal category with unit $[0,\unit]$ and $\End_\CC(\unit)=\kk$, and its morphism spaces between the objects $[i,x]$ have dimension at most one. The object $[1,\unit]$ is invertible, $x\mapsto[0,x]$ is a monoidal functor on $\mathcal A$, and $[i,x]=[i,\unit][0,x]$. Hence $\CC$ is rigid.

\begin{proof}[Proof of Theorem~\ref{thm:Counterexample}]
Let $\mathcal D$ be the full subcategory of $\CC$ on the zero object and the objects $[0,b]$ with $b\in\mathcal A_0$. It is monoidal and closed under left duals.

\emph{Step 1: the monad.} By Lemma~\ref{lem:StripReflection}(i), the inclusion $\mathcal A_0\to\mathcal A$ has a left adjoint $f$, which is $f_0f_{-2}\cdots f_{-2k+2}$ on $\mathcal A_{-2k}$. For $b\in\mathcal A_0$ and $x\in\mathcal A_{-2k}$ we have $\Hom_\CC([0,x],[0,b])=\Hom_{\mathcal A}(x,b)$ and $\Hom_\CC([-1,x],[0,b])=\Hom_{\mathcal A}(z_{-2k}x,b)$, and there are no nonzero morphisms from objects of other weights to $[0,b]$. So the inclusion $\mathcal D\to\CC$ has a left adjoint $F$ with
\[
 F([0,x])=f(x),\qquad F([-1,x])=f(z_{-2k}x),\qquad F([i,x])=0\quad(i\ne0,-1).
\]
The second value does not depend on $k$, because $f_i(z_{i-2}x)=w_{i+1}z_{i+2}(J^4x)z_i=z_ix$ for $x\in\mathcal A_i$. Let $T$ be the idempotent monad on $\CC$ that this reflection defines. The $T$-modules are the objects of $\CC$ that are isomorphic to an object of $\mathcal D$, so we identify $\CC^T$ with $\mathcal D$, and $F$ is the free functor of $T$. As $\mathcal D$ is a full monoidal subcategory of $\CC$, the monad $T$ is a bimonad by~\cite[Thm.~2.3]{BV07}. As $\mathcal D$ is closed under left duals, $T$ is a left Hopf monad by Lemma~\ref{lem:EMRigid}. By Lemma~\ref{lem:StripDuals}, the right dual of $[0,Z_0]\in\mathcal D$ in $\CC$ is $[0,W_{-1}]$. It is not isomorphic to an object of $\mathcal D$, because $W_{-1}Z_{-1}=0$, but $bZ_{-1}\ne0$ for every diagram $b\in\mathcal A_0$. A right dual of $[0,Z_0]$ in $\mathcal D$ would also be a right dual in $\CC$, so $\mathcal D$ is not right rigid, and $T$ is not a Hopf monad by Lemma~\ref{lem:EMRigid}.

\emph{Step 2: the left adjoint of $F$.} Put $M=[-1,w_{-2}]$. Then $F(M)=f_0(z_{-2}w_{-2})=w_1z_2w_2z_0=\unit$. We claim that the map
\begin{equation}\label{eq:CounterM}
 \Hom_\CC(M,X)\longrightarrow\Hom_{\mathcal D}(\unit,F(X)),\qquad g\longmapsto F(g),
\end{equation}
is bijective for every $X\in\CC$. For $Y\in\mathcal D$ the left Hopf operator $F(X\,{}^*Y)\to F(X)\,{}^*Y$ is invertible by Lemma~\ref{lem:HopfFusion} and natural in $X$ and $Y$, so the claim gives natural bijections
\[
 \Hom_\CC(MY,X)\cong\Hom_\CC(M,X\,{}^*Y)\cong\Hom_{\mathcal D}(\unit,F(X)\,{}^*Y)\cong\Hom_{\mathcal D}(Y,F(X)),
\]
and $M\otimes(-)\colon\mathcal D\to\CC$ is left adjoint to $F$. Both sides of~\eqref{eq:CounterM} are zero unless $X=[0,x]$ or $X=[-1,x]$. Let $x\in\mathcal A_{-2k}$ with $k\ge1$. For $q\in\mathcal A_{-2k}$ let $\tau_q\colon[-1,q]\to[0,z_{-2k}q]$ be the jump given by the identity of $z_{-2k}q$. Composition with $\tau_q$ is bijective on morphisms into the objects of $\mathcal D$, so $F(\tau_q)$ is an isomorphism.

Let $X=[0,x]$, and put $m_l=z_{-2l}w_{-2}$ for $l\ge1$. This is a diagram in $\mathcal A_{-2l}$, because $z_{-2l}$ has no arc with two lower ends. We apply Lemma~\ref{lem:StripReflection}(ii) with $i=0$ and $e=\unit$, and then with $i=-2l$ and $e=m_l$ for $l=1,\dots,k-1$, where $z_{-2l-2}w_{-2l-2}m_l=m_{l+1}$. This gives $\Hom_{\mathcal A}(\unit,f(x))\cong\Hom_{\mathcal A}(m_k,x)$, naturally in $x\in\mathcal A_{-2k}$. Moreover $\Hom_\CC(M,[0,x])=\Hom_{\mathcal A}(m_k,x)$. So on $\mathcal A_{-2k}$ the map~\eqref{eq:CounterM} is a natural transformation between two functors that $m_k$ represents, and it is given by an element of $\End_{\mathcal A}(m_k)=\kk$. The map~\eqref{eq:CounterM} sends the identity of $m_k$, which is the jump $\tau_q$ for $q=w_{-2}$, to the isomorphism $F(\tau_q)$ from $F(M)=\unit$. So this element is not zero, and~\eqref{eq:CounterM} is bijective.

Let $X=[-1,x]$. For $g\in\Hom_{\mathcal A}(w_{-2},x)=\Hom_\CC(M,X)$, the composite $\tau_x\circ g$ is the jump $z_{-2k}g$ from $M$ to $[0,z_{-2k}x]$. By Lemma~\ref{lem:StripReflection}(iii), $g\mapsto\tau_x\circ g$ is a bijection from $\Hom_\CC(M,X)$ to $\Hom_\CC(M,[0,z_{-2k}x])$. By the first case, $g\mapsto F(\tau_x)\circ F(g)$ is bijective, and so is~\eqref{eq:CounterM}, because $F(\tau_x)$ is an isomorphism.

\emph{Step 3: direct sums.} Let $\widehat\CC$ and $\widehat{\mathcal D}$ be the completions of $\CC$ and $\mathcal D$ under finite direct sums and split idempotents. The tensor product is $\kk$-linear in each variable, and the duals, the functors and the adjunctions above are $\kk$-linear, so they extend to the completions. So $\widehat\CC$ is rigid, its morphism spaces are finite-dimensional, and it contains $\CC$ as a full subcategory. The extension $\widehat F$ of $F$ is left adjoint to the full inclusion $\widehat{\mathcal D}\to\widehat\CC$, and it has the left adjoint $M\otimes(-)$. Let $\widehat T$ be the idempotent monad that this reflection defines. As in Step~1, its modules are the objects of $\widehat\CC$ that are isomorphic to an object of $\widehat{\mathcal D}$, its free functor is $\widehat F$, and it is a left Hopf monad. It extends $T$, so the right fusion operators of $T$ are among those of $\widehat T$. If $\widehat T$ were a Hopf monad, then these operators would be invertible, and $T$ would be a Hopf monad by Lemma~\ref{lem:HopfFusion}. Hence $\widehat\CC$ and $\widehat T$ have the required properties.
\end{proof}

The category $\mathcal M_n$ comes from contact topology. It is a combinatorial form of the contact category of a disk~\cite[\S2.2, \S3.1 and \S3.2]{HT22}, and the moves correspond to bypass attachments. This category is described in terms of contact structures in~\cite[\S3.3]{Mat10}, with proofs of the equality $\mu(X,X)=1$, of the last equality in~\eqref{eq:CapCup} and of a criterion with paths for a composite to be nonzero. The contact category of an infinite strip, with the product of diagrams used here, is described in~\cite[\S1.2]{Tia15}.

\section*{Declaration of generative AI use}

During the preparation of this work the authors used Claude Opus 5.6 and GPT-6.3 to assist with searching the literature and verifying citations, and with language editing; these tools also helped with exploring proof strategies, with drafting some proofs and examples, and with computations. The authors reviewed and edited the content as needed and take full responsibility for it.

\section*{Acknowledgements}

We are deeply grateful to the late Professor Mikhail Malakhaltsev, to whose memory this paper is dedicated. The initial ideas for this work emerged during a seminar he co-organized at the Universidad de los Andes, Colombia, in late 2024. The first author was partially supported by the Vicerrector\'{\i}a de Investigaci\'{o}n y Extensi\'{o}n of the Universidad Industrial de Santander under project code 4463.


\bibliographystyle{alpha}
\bibliography{ref}

\end{document}